\documentclass[11pt, reqno, a4paper]{amsart}

\makeatletter
\renewcommand{\part}{\@startsection{part}{0}{\z@}%
  {-3.25ex\@plus -1ex \@minus -.2ex}%
  {1.5ex \@plus .2ex}%
  {\normalfont\scshape}}

\renewcommand{\subsection}{\@startsection{subsection}{2}{\z@}%
  {-3.25ex\@plus -1ex \@minus -.2ex}
  {1.5ex \@plus .2ex}
  {\normalfont\scshape}}             

\renewcommand{\subsubsection}{\@startsection{subsubsection}{3}{\z@}%
  {-3.25ex\@plus -1ex \@minus -.2ex}
  {1.5ex \@plus .2ex}
  {\normalfont\scshape}}             
\makeatother

\newcounter{superpart}

\usepackage[dvipsnames]{xcolor}
\usepackage[pagebackref,backref=false,colorlinks=true, linkcolor=Sepia, citecolor=Sepia]{hyperref}
\hypersetup{
    linkcolor = black,
    urlcolor  = black
}
\usepackage{amsmath,amsthm,amssymb,fancyhdr,graphicx,bbm,cancel,mathrsfs,todonotes,pinlabel}
\usepackage{tikz}
\usepackage{extarrows}
\usepackage[safe]{tipa}
\usetikzlibrary{matrix}
\usepackage[all]{xy}
\usepackage{mathtools}
\usepackage{bm}
\usepackage{verbatim}
\usepackage{microtype}
\usepackage{subcaption}
\usepackage{natbib}

\DeclareFontFamily{T1}{cbgreek}{}
\DeclareFontShape{T1}{cbgreek}{m}{n}{<-6>  grmn0500 <6-7> grmn0600 <7-8> grmn0700 <8-9> grmn0800 <9-10> grmn0900 <10-12> grmn1000 <12-17> grmn1200 <17-> grmn1728}{}
\DeclareSymbolFont{quadratics}{T1}{cbgreek}{m}{n}
\DeclareMathSymbol{\qoppa}{\mathord}{quadratics}{19}
\DeclareMathSymbol{\Qoppa}{\mathord}{quadratics}{21}

\usepackage{amsthm}
\newtheorem{theorem}{Theorem}
\newtheorem{lemma}{Lemma}
\newtheorem{proposition}{Proposition}
\newtheorem{corollary}{Corollary}
\newtheorem{definition}{Definition}
\newtheorem{example}{Example}
\newtheorem{remark}{Remark}

\newtheorem{axiom}{Axiom}

\usepackage{mathtools} 

\usepackage{enumerate,pdfpages,stmaryrd} 
\usepackage[left=1in, right=1in,bottom=1.5in,footskip=.5in,marginparwidth=1in]{geometry}

\usepackage{tikz}
\usepackage{dsfont}
\usetikzlibrary{matrix}

\usepackage{centernot}

\usepackage{etoolbox}
\makeatletter
\patchcmd{\@tocline}
    {\hfil}
    {\kern.5em\dotfill}
    {}
    {}
\renewcommand{\l@subsection}{
    \@tocline{2}{0pt}{3pc}{5pc}{}}
\renewcommand{\l@subsubsection}{
    \@tocline{3}{0pt}{5pc}{7pc}{}}
\makeatother
\usepackage{textcase}

\begin{document}

\title{{\Large\NoCaseChange{An Epistemic Logic of Reality, Illusion, and Self-Knowledge\\[0.5em] Inspired by Advaita Vedānta in Hindu Philosophy}}}

\author{\small\NoCaseChange{Benyamin Ghojogh\\
\\Waterloo, ON, Canada\\
{\sc bghojogh@uwaterloo.ca}}}

\maketitle

\hypersetup{
    pdftitle={An Epistemic Logic of Reality, Illusion, and Self-Knowledge Inspired by Advaita Vedanta in Hindu Philosophy},
    pdfauthor={Benyamin Ghojogh},
    pdfsubject={Mathematical Logic and Philomatics},
    pdfkeywords={Epistemic Logic, Mathematical Logic,
    Philomatics, Advaita Vedanta, Hindu Philosophy,
    Non-Duality, Maya, Self-Knowledge}
}

\begin{abstract} 
This paper is a contribution to \textit{philomatics}, which combines philosophy and mathematics. In particular, we propose an epistemic logic inspired by Advaita Ved\={a}nta in Hindu philosophy to investigate the relationship between reality, illusion, and self-knowledge. We introduce a hierarchical ontology using ontological ranks and a dependence relation. Under the proposed axioms, we prove the existence and uniqueness of ultimate reality (Brahman) and the identity of the true Self (\={A}tman) of every individual with Brahman. We develop a possible-world semantics with two modes of cognition to distinguish between conceptual acceptance and direct realization. Using this framework, we provide a mathematical characterization of M\={a}y\={a} and liberation (Mok\d{s}a). We introduce an epistemic revision rule, prove the stability of liberation under truthful revisions, and derive necessary and sufficient conditions for its attainability in finite models. Moreover, we show that finding the minimum number of epistemic revisions required for liberation is an instance of the minimum set cover problem. We investigate the expressive power of the proposed logical languages and prove that the identity of the true Self is inexpressible in the language of ontological ranks and dependence relations over the proposed class of possible ontologies. Consequently, even complete knowledge of the ontological structure of reality may be insufficient for self-realization. Finally, we characterize the attainability of liberation in terms of epistemic distinguishability and establish conditions under which ontological knowledge becomes sufficient for self-realization. 
\end{abstract}


{\footnotesize 
}

{
\small
\tableofcontents
}

\section{Introduction}
\label{sec:introduction}

Suppose that an individual knows the ontological
status of every entity in the universe.
Moreover, suppose that they know which entities
depend on which other entities for their
existence. Does this knowledge necessarily
imply that the individual knows their own
true identity?
Interestingly, as we will show in
Theorem~\ref{thm:impossibility_ontological_knowledge}
and
Corollary~\ref{corollary:insufficiency_complete_knowledge},
the answer to this question is negative
in general.

One of the fundamental questions in philosophy
is the relationship between reality and our
knowledge of reality. The nature of existence,
consciousness, perception, and personal identity
has been investigated from different perspectives
in Eastern and Western philosophies.

For example, the relationship between perception
and existence has been investigated in the
philosophy of Berkeley
\cite{berkeley1710principles}, the nature of
personal identity has been discussed by Hume
\cite{hume1739treatise}, and the relationship
between unity and multiplicity has been studied
in the philosophy of Spinoza
\cite{spinoza2004ethics}.

In Hindu philosophy, these questions play
a fundamental role in Advaita Ved\={a}nta,
a school of philosophy particularly associated
with the Indian philosopher \'{S}a\.{n}kara
\cite{shankara1949thousand,sep-shankara}.
According to Advaita Ved\={a}nta, the ultimate
reality, called Brahman, is non-dual.
Moreover, the true Self of every individual,
called \={A}tman, is identical to Brahman
\cite{subramanian2023introduction}.

Two interesting questions arise here.
If reality is non-dual, how can we explain
the multiplicity of objects and individuals?
Furthermore, if the true Self of every individual
is already identical to Brahman, why do
individuals need to attain liberation?
We address the first question in
Section~\ref{sec:non_duality}, particularly
in Theorem~\ref{thm:identity_atman_brahman}
and Corollary~\ref{corollary:identity_true_selves},
by investigating the mathematical compatibility
of empirical multiplicity and ultimate non-duality.
We investigate the second question in
Section~\ref{sec:maya_liberation} by distinguishing
between the identity of the true Self and
the realization of this identity.

Two important concepts in addressing these
questions are M\={a}y\={a} and ignorance
(Avidy\={a}). An individual may attribute
independent existence to an ontologically
dependent entity or mistakenly identify their
true Self with their body and mind.
According to Advaita Ved\={a}nta, liberation
(Mok\d{s}a) is associated with the elimination
of ignorance and the realization of non-duality.

To better understand the distinction between
reality and the cognition of reality, consider
an individual who mistakenly perceives a rope
as a snake in a dark room. After turning on
the light, the individual recognizes the rope.
An interesting observation is that the correction
of the individual's cognition does not require
any change in the object itself.

Similarly, in Advaita Ved\={a}nta, the identity
of \={A}tman and Brahman holds both before
and after liberation. This motivates us to
distinguish between the ontological structure
of reality and the epistemic state of an
individual.

\subsection{Motivation and Related Work}
\label{sec:motivation_related_work}

The mathematical investigation of knowledge
and belief has a long history in logic.
Epistemic logic studies the logical properties
of knowledge and belief
\cite{hintikka1962knowledge}.
Dynamic epistemic logic investigates how
knowledge and beliefs change upon acquiring
new information
\cite{vanditmarsch2008dynamic}.
Moreover, belief revision theory studies how
an individual can revise their existing beliefs
when confronted with new information
\cite{alchourron1985logic}.

The investigation of logic and knowledge also
has a long history in Indian philosophy.
For example, the Ny\={a}ya school investigates
the means of acquiring correct knowledge,
logical inference, and the validity of
reasoning \cite{dasti2023vatsyayana,dastiNyaya}.

In our previous work
\cite{subramanian2023introduction}, we provided
an introduction to the non-dualistic approach
in Hindu philosophy and investigated its
connections with other religions and
philosophical traditions. In particular,
we discussed different levels of reality,
M\={a}y\={a}, the four paths in Hinduism,
and the relationship between consciousness
and the empirical world.

In an earlier work
\cite{ghojogh2023philomatics}, we introduced
the concept of \textit{philomatics}, which
combines philosophy and mathematics.
In philomatics, either philosophical concepts
are expressed and investigated mathematically
or mathematical concepts are analyzed from
a philosophical perspective.
The present work is an example of the former,
where we use mathematical logic to formalize
and investigate some of the fundamental
concepts of Advaita Ved\={a}nta, including
non-duality, M\={a}y\={a}, self-knowledge,
and liberation.

Our motivation is to develop a mathematical
framework in which we can explicitly state
the philosophical assumptions, investigate
their logical consequences, and distinguish
between statements that follow from these
assumptions and those which require additional
assumptions.

For this purpose, we develop a hierarchical
ontology using ontological ranks and introduce
a relation for representing ontological
dependence. We then develop an epistemic
framework using possible ontologies and
introduce two modes of cognition to distinguish
between conceptual acceptance and direct
realization.

Another motivation of this work is to
investigate the relationship between the
expressive power of a logical language and
the acquisition of self-knowledge. In particular,
we investigate whether a language capable
of describing the entire ontological hierarchy
and all ontological dependence relations
is sufficiently expressive to describe the
identity of the true Self.

The objective of this work is to investigate
the mathematical consequences of philosophical
assumptions inspired by Advaita Ved\={a}nta.
The validity of these philosophical assumptions
themselves is beyond the scope of this work.

Krishnan~\cite{krishnan2023transition} uses
transition systems and modal logic to study
several concepts in Ved\={a}nta, including
Mok\d{s}a. Scherf~\cite{scherfFormalAdvaita}
presents a first-order axiomatization of
Advaita Ved\={a}nta and reports a derivation
of the identity of \={A}tman and Brahman.
In our framework, this identity holds both
before and after liberation. We investigate
how an individual can come to know this
identity while the actual ontology remains
unchanged.

A related question arises in the example of
the two gods given by
Lewis~\cite[pp.~520--521]{lewis1979attitudes}.
Both gods know that one lives on the tallest
mountain and the other on the coldest mountain.
However, neither knows which of the two gods
he is. In
Section~\ref{sec:expressiveness_ontological_knowledge},
we show why knowledge of all ontological ranks
and dependence relations may leave an individual
uncertain about the identity of their true Self.
We also show how knowing that the true Self is
ontologically independent changes this result.

Naumov and Tao~\cite{naumov2021attainable}
study what can be known from finitely many
pieces of evidence. Van Eijck et al.~\cite{vaneijck2017knowing}
study how learning the value of one constant
can reveal the value of another. In
Section~\ref{sec:epistemic_revision_liberation},
we determine when the available evidence
is sufficient for liberation. We also express
the minimum number of revisions required
for liberation as a set cover problem.
The goal is to select the fewest pieces of
evidence that together rule out every possible
ontology inconsistent with non-duality.
A related use of hitting sets arises in finding
explanations in propositional logic
\cite{ignatiev2016propositional}.

\subsection{Research Questions and Contributions}
\label{sec:research_questions_contributions}

The main research questions and contributions
of this work are as follows:

\begin{enumerate}

    \item \textit{How can different levels of
    reality be represented mathematically?}

    We introduce a hierarchical ontology using
    ontological ranks and rank-dependent
    existence predicates.
    In Theorem~\ref{thm:equivalent_ontology},
    we establish an equivalence between the
    functional and set-theoretic representations
    of the ontological hierarchy.

    \item \textit{Under what conditions does
    an ultimate reality exist and is it unique?}

    We establish the existence of ultimate
    reality in
    Theorem~\ref{thm:existence_ultimate_reality}
    and prove the equivalence of ontological
    independence and ultimate reality in
    Theorem~\ref{thm:independence_ultimate_reality}.
    We show in
    Example~\ref{ex:non_uniqueness_ultimate_reality}
    that existence alone does not guarantee
    uniqueness. We establish uniqueness under
    additional assumptions in
    Theorem~\ref{thm:uniqueness_ultimate_reality}.

    \item \textit{How can ignorance and erroneous
    cognition be represented mathematically?}

    We distinguish between the actual ontological
    rank of an entity and the rank attributed
    to it by an individual.
    In Section~\ref{sec:epistemic_logic},
    we provide a mathematical measure of
    ontological error, establish a logical
    characterization of ignorance, and
    investigate the mathematical properties
    of two modes of cognition.

    \item \textit{Does the uniqueness of
    ultimate reality imply the identity of
    \={A}tman and Brahman?}

    We show in
    Example~\ref{ex:true_self_function}
    that the uniqueness of ultimate reality
    alone is insufficient for establishing
    this identity.
    By introducing limiting qualifications,
    we prove the identity of \={A}tman and
    Brahman in
    Theorem~\ref{thm:identity_atman_brahman}.
    Moreover, we provide a necessary and
    sufficient condition for non-duality in
    Theorem~\ref{thm:characterization_non_duality}.

    \item \textit{How can M\={a}y\={a} and
    liberation be characterized mathematically?}

    We represent M\={a}y\={a} using the concepts
    of projection, concealment, and erroneous
    self-identification.
    We establish a mathematical characterization
    of M\={a}y\={a} and liberation in
    Theorems~\ref{thm:characterization_maya}
    and~\ref{thm:characterization_liberation},
    respectively.
    Furthermore, in
    Proposition~\ref{prop:epistemic_dependence_maya},
    we show that M\={a}y\={a} can be eliminated
    without any change in the actual ontology.

    \item \textit{Is conceptual acceptance of
    non-duality sufficient for liberation?}

    We show in
    Proposition~\ref{prop:conceptual_knowledge_liberation}
    that conceptual acceptance of non-duality
    is necessary but not sufficient for
    liberation in our framework.

    \item \textit{Can an individual lose
    their liberation after attaining it?}

    We introduce an epistemic revision rule
    and prove the preservation of previously
    established knowledge in
    Theorem~\ref{thm:preservation_knowledge}.
    Consequently, we establish the stability
    of liberation under truthful epistemic
    revisions in
    Theorem~\ref{thm:stability_liberation}.

    \item \textit{Under what conditions is
    liberation attainable and how many epistemic
    revisions are required to attain it?}

    We establish necessary and sufficient
    conditions for the attainability of
    liberation in
    Theorem~\ref{thm:attainability_liberation}.
    Moreover, in
    Theorem~\ref{thm:minimum_epistemic_revisions},
    we show that finding the minimum number
    of epistemic revisions required for
    liberation is an instance of the minimum
    set cover problem.

    \item \textit{Can the identity of the
    true Self be expressed solely in terms
    of ontological ranks and dependence
    relations?}

    We establish the inexpressibility of
    the identity of \={A}tman and Brahman
    in the restricted ontological language
    over the proposed set of possible
    ontologies in
    Theorem~\ref{thm:inexpressibility_true_self}.
    Furthermore, we characterize epistemic
    indistinguishability in
    Theorem~\ref{thm:epistemic_indistinguishability}.

    \item \textit{Can complete knowledge of
    the ontological structure of reality
    guarantee self-realization?}

    We establish conditions under which
    complete ontological knowledge is
    insufficient for liberation in
    Theorem~\ref{thm:impossibility_ontological_knowledge}.
    We also derive a necessary and sufficient
    condition for the attainability of liberation
    in terms of epistemic distinguishability
    in Theorem~\ref{thm:attainability_distinguishability}.

    Finally, in
    Corollary~\ref{corollary:sufficiency_ontological_knowledge},
    we show that if the individual already
    knows that their true Self is ontologically
    independent, knowledge that Brahman is
    the only ontologically independent entity
    is necessary and sufficient for liberation.

\end{enumerate}

One of the main observations of this work
is that an individual may have complete
knowledge of the ontological structure of
reality while remaining under the influence
of M\={a}y\={a}.
In particular, an individual may know that
Brahman is the only ontologically independent
entity and still fail to realize that their
own true Self is Brahman.
This observation establishes an interesting
connection between the expressive power of
logical languages, the acquisition of knowledge,
and the philosophical concept of self-realization.

Throughout this work, we use relatively
elementary mathematical tools, including
set theory, functions, relations, and
propositional logic. We introduce the required
logical concepts gradually and provide examples
to clarify their mathematical and philosophical
interpretations.

\subsection{Organization of the Paper}
\label{sec:organization_paper}

The remainder of this paper is organized
as follows.
Section~\ref{sec:philosophical_foundations}
provides an introduction to the philosophical
foundations of Advaita Ved\={a}nta and its
connections with other philosophical traditions.
Section~\ref{sec:hierarchical_ontology}
introduces the hierarchical ontology and
rank-dependent existence.
Section~\ref{sec:ontological_dependence_independence}
investigates ontological dependence,
independence, and the existence of ultimate
reality.
Section~\ref{sec:epistemic_logic} develops
the epistemic framework and investigates
the mathematical properties of cognition.
Section~\ref{sec:non_duality} studies
non-duality, the uniqueness of ultimate
reality, and the identity of the true Self.
Section~\ref{sec:maya_liberation} provides
a mathematical representation of M\={a}y\={a}
and liberation.
Section~\ref{sec:epistemic_revision_liberation}
investigates epistemic revision and the
stability and attainability of liberation.
Section~\ref{sec:expressiveness_ontological_knowledge}
studies the expressive power of logical
languages and the limitations of ontological
knowledge.
Section~\ref{sec:discussion_limitations}
discusses the philosophical implications
of our results, their relationship with
existing logical frameworks, and the
limitations and future directions of this
work.
Finally, Section~\ref{sec:conclusion}
concludes the paper.

\section{Philosophical Foundations of Advaita Ved\={a}nta}
\label{sec:philosophical_foundations}

In this section, we briefly introduce the
philosophical concepts which motivate the
mathematical framework developed in this work.
We assume that the reader has no prior knowledge
of Hindu philosophy.

For a more detailed introduction to Hinduism,
its philosophical schools, and its connections
with other religions and philosophies, we refer
the reader to \cite{subramanian2023introduction}.

\subsection{Hindu Philosophy and the Four Paths}
\label{sec:hindu_philosophy_paths}

Hindu philosophy consists of several philosophical
traditions which investigate fundamental questions
about existence, consciousness, knowledge, the
nature of the Self, and liberation.

Some of the important philosophical questions
investigated in Hinduism are the following:
\begin{itemize}
    \item What is the ultimate nature of reality?
    \item Who am I? Am I my body, my mind, or
    something else?
    \item What is the relationship between
    consciousness and the empirical world?
    \item What is the origin of suffering and
    how can one attain liberation from it?
\end{itemize}

One common classification of spiritual practices
in Hinduism, particularly popularized by Swami
Vivekananda, consists of four paths
\cite{adiswarananda2006four,long2020complex}.
These paths are discussed in detail in
\cite[Section~5]{subramanian2023introduction}.

\begin{enumerate}
    \item \textit{Path of Knowledge
    (J\~{n}\={a}na Yoga):}
    This path investigates the nature of
    reality and the Self through philosophical
    inquiry, reasoning, and self-knowledge.
    For example, one may investigate whether
    the true Self is identical to the body
    or the mind.

    \item \textit{Path of Love or Devotion
    (Bhakti Yoga):}
    This path emphasizes love, devotion, and
    surrender to God. Prayer and devotional
    practices are examples of activities
    associated with this path.

    \item \textit{Path of Action (Karma Yoga):}
    This path emphasizes performing one's
    duties without attachment to the rewards
    of one's actions. For example, an individual
    may help another person without expecting
    anything in return.

    \item \textit{Path of Meditation
    (R\={a}ja Yoga):}
    This path emphasizes the discipline of
    the mind, concentration, and meditation.
\end{enumerate}

These paths can also be practiced together.
The emphasis placed on each path and its
relationship with liberation varies among
different Hindu traditions.

As our objective is to investigate the logical
relationship between reality, knowledge, and
self-realization, our framework is particularly
motivated by the path of knowledge.

\subsection{Schools of Hindu Philosophy}
\label{sec:schools_hindu_philosophy}

Throughout its history, Hindu philosophy has
developed several schools of thought with
different interpretations of reality and
consciousness.

Traditionally, six philosophical schools which
accept the authority of the Vedas are referred
to as the orthodox or \textit{\={A}stika}
schools. These are S\={a}\.{n}khya, Yoga,
Ny\={a}ya, Vai\'{s}e\d{s}ika, M\={i}m\={a}\d{m}s\={a},
and Ved\={a}nta
\cite[Section~6]{subramanian2023introduction}.

Among these schools, Ved\={a}nta is particularly
relevant to our work. Its principal philosophical
texts are the Upani\d{s}ads, the Bhagavad
G\={i}t\={a}, and the Brahma S\={u}tras
\cite{medhananda2025karma}.

Different interpretations of these texts have
resulted in several schools of Ved\={a}nta.
Three of the most well-known schools are
\cite[Section~6.7]{subramanian2023introduction}
\cite{medhananda2025karma}:

\begin{enumerate}
    \item \textit{Advaita Ved\={a}nta
    (Non-Dualism):}
    This school, associated with
    \'{S}a\.{n}kara, states that the true Self
    (\={A}tman) is identical to the ultimate
    reality (Brahman).

    \item \textit{Vi\'{s}i\d{s}\d{t}\={a}dvaita
    (Qualified Non-Dualism):}
    This school, associated with
    R\={a}m\={a}nuja, considers individual
    selves and the material world to be real
    and dependent upon Brahman. Their
    relationship with Brahman is often
    explained using the relationship between
    the body and the Self.

    \item \textit{Dvaita (Dualism):}
    This school, associated with Madhva,
    maintains a fundamental distinction
    between individual selves and Brahman.
    Individual selves depend upon Brahman
    while retaining their distinct identities.
\end{enumerate}

An interesting observation is that ontological
dependence and identity are two different
concepts. For example, the dependence of an
individual upon Brahman does not logically
imply the identity of their true Self with
Brahman.

This distinction motivates us to introduce
ontological dependence and the identity of
the true Self separately in our mathematical
framework.

\subsection{Ny\={a}ya and the Logic of Hindu Philosophy}
\label{sec:nyaya}

Ny\={a}ya is one of the principal traditions
of logic and epistemology in Hindu philosophy
\cite[Section~6.4]{subramanian2023introduction},
\cite{dasti2023vatsyayana}.
One of the fundamental questions in Ny\={a}ya
is how an individual can acquire correct
knowledge. A reliable means of acquiring
knowledge is called a \textit{Pram\={a}\d{n}a}.

Ny\={a}ya recognizes four such means of knowledge
\cite{dastiNyaya}:
\begin{enumerate}
    \item Perception (Pratyak\d{s}a),
    \item Inference (Anum\={a}na),
    \item Comparison (Upam\={a}na),
    \item Testimony (\'{S}abda).
\end{enumerate}

\begin{example}[Inference in Ny\={a}ya]
\label{ex:nyaya_inference}
Consider the classical example of inferring
the existence of fire from the observation
of smoke.
Suppose that an individual observes smoke
on a hill. The inference can be presented
in the following five steps
\cite{dastiNyaya}:
\begin{enumerate}
    \item There is a fire on the hill.
    \item The reason is that there is smoke
    on the hill.
    \item Wherever there is smoke, there is
    fire, as in a kitchen with a burning stove.
    \item The hill has smoke of this kind.
    \item Therefore, there is a fire on the hill.
\end{enumerate}

Using modern logical notation, let $S(x)$ and
$F(x)$ denote the presence of smoke and fire
at location $x$, respectively. Let $h$ denote
the hill. The underlying inference can be
represented as:
\begin{align*}
    \forall x\, (S(x) \rightarrow F(x)),
    \qquad S(h)
    \quad \therefore \quad F(h).
\end{align*}
\end{example}

Although Ny\={a}ya and Advaita Ved\={a}nta
have different metaphysical assumptions,
both investigate the relationship between
knowledge and reality.

Our work is motivated by the emphasis of
Ny\={a}ya on logical reasoning and the
investigation of knowledge. The ontological
assumptions of our framework are primarily
motivated by Advaita Ved\={a}nta.

\subsection{Advaita Ved\={a}nta and Non-Duality}
\label{sec:advaita_non_duality}

The Sanskrit word \textit{Advaita} means
non-duality, i.e., the absence of a second
independent reality.
According to Advaita Ved\={a}nta, Brahman
is the ultimate reality and the apparent
multiplicity of the world does not imply
the existence of multiple ultimate realities
\cite[Sections~4 and~6.7.1]
{subramanian2023introduction},
\cite{sep-shankara}.

\begin{example}[Clay and Pots]
\label{ex:clay_pots}
Consider several pots made of clay.
The pots may have different shapes, sizes,
colors, and applications. We may assign a
different name to each pot and distinguish
it from the other pots.
However, if we remove the clay from a clay
pot, nothing remains of the pot.
On the other hand, if we break the pot,
the clay still exists.
Therefore, the existence of the clay pot
depends upon the existence of clay, whereas
the existence of clay does not depend upon
the existence of that particular pot.
\end{example}

The above example, inspired by the discussion
of clay in the Ch\={a}ndogya Upani\d{s}ad
(6.1.4), illustrates the asymmetry of
ontological dependence \cite{sep-shankara}.
Similarly, from the empirical perspective
of Advaita Ved\={a}nta, the existence of the
world depends on Brahman, whereas the
existence of Brahman does not depend upon
the world.

This observation motivates the mathematical
definition of ontological dependence and
independence in
Section~\ref{sec:ontological_dependence_independence}.

\subsection{Brahman, \={A}tman, and the Empirical Individual}
\label{sec:brahman_atman_jiva}

In Advaita Ved\={a}nta, Brahman is the
unlimited and non-dual reality, characterized
as pure existence and consciousness
\cite[Section~4.2.4]{subramanian2023introduction},
\cite{sep-shankara}.

The term \textit{\={A}tman} refers to the
true Self, whereas the term \textit{J\={i}va}
refers to the empirical individual associated
with a particular body and mind.

For example, consider an individual at the
ages of five, twenty, and seventy.
During these years, their body, thoughts,
emotions, memories, and preferences may change
considerably.
Advaita Ved\={a}nta investigates whether the
consciousness through which these changes are
experienced is itself subject to the same
changes.

One of the fundamental teachings of Advaita
Ved\={a}nta is expressed by the following
statement from the Ch\={a}ndogya Upani\d{s}ad
(6.8.7):
\begin{center}
    \textit{Tat Tvam Asi}
    \qquad (You are That).
\end{center}
In the Advaita interpretation, this statement
expresses the identity of \={A}tman and Brahman
\cite[Section~4.6]{subramanian2023introduction},
\cite{sep-shankara}.

An important question is why individuals
appear to be different if their true Self
is identical.

\begin{example}[Space Inside Different Pots]
\label{ex:space_pots}
Consider two empty pots of different sizes.
We may refer to the space inside the first
pot and the space inside the second pot as
two different spaces.
However, if we break both pots, the apparent
separation between the two spaces disappears.
Breaking the pots does not create any new
space.
The apparent distinction between the two
spaces was due to the boundaries of the pots.
\end{example}

In Advaita Ved\={a}nta, a limiting adjunct
is called an \textit{Up\={a}dhi}.
In the above example, the walls of the pots
serve as limiting adjuncts.
Similarly, the body and mind give rise to
the apparent individuality of consciousness
\cite{sep-shankara}.

This example motivates the concepts of the
true Self function and limiting qualifications
introduced in Section~\ref{sec:non_duality}.

\subsection{M\={a}y\={a} and the Four Levels of Reality}
\label{sec:maya_levels_reality}

One of the fundamental concepts in Advaita
Ved\={a}nta is \textit{M\={a}y\={a}}, which
is related to the appearance of multiplicity
in a non-dual reality.
To understand this concept, we first consider
different orders of reality.

Classical Advaita Ved\={a}nta is commonly
explained using three orders of reality,
namely, illusory, empirical, and ultimate
reality \cite{menonAdvaita}.
Absolute nonexistence is distinguished from
these three orders.

Following the four-level representation
discussed in
\cite[Section~4.7]{subramanian2023introduction},
we include absolute nonexistence as a separate
level in our framework.

\begin{enumerate}
    \item \textit{Absolute Nonexistence
    (Asat):}
    This level includes entities which have
    no existence, such as the horn of a
    tortoise in the traditional example.

    \item \textit{Illusory Reality
    (Pr\={a}tibh\={a}sika):}
    This level includes objects experienced
    in dreams, water perceived in a mirage,
    and a snake mistakenly perceived in
    place of a rope.

    \item \textit{Empirical Reality
    (Vy\={a}vah\={a}rika):}
    This level corresponds to the world
    experienced in our waking state.
    Examples include physical objects,
    human bodies, and minds.

    \item \textit{Ultimate Reality
    (P\={a}ram\={a}rthika):}
    This level corresponds to Brahman (or consciousness),
    which is the ultimate and independent
    reality in Advaita Ved\={a}nta.
\end{enumerate}

\begin{example}[Rope and Snake]
\label{ex:philosophical_rope_snake}
Suppose that an individual enters a dark
room and mistakenly perceives a rope as
a snake.
The individual may become frightened and
leave the room. When the light is turned on,
they realize that the object is a rope.

Although there was no empirical snake in
the room, the appearance of the snake
resulted in an actual experience of fear.
Therefore, the illusory snake and a completely
nonexistent entity have different roles in
the individual's experience.
\end{example}

Table~\ref{table:philosophical_levels_reality}
summarizes these four levels and the
corresponding ontological ranks used in
this work.

\begin{table}[ht]
    \centering
    \caption{The four levels of reality and
    their corresponding ontological ranks.}
    \label{table:philosophical_levels_reality}
    \renewcommand{\arraystretch}{1.3}
    \begin{tabular}{c|l|l|l}
        \hline
        Rank & Level & Sanskrit term & Example \\
        \hline
        $0$ & Nonexistence
        & Asat & Tortoise's horn \\
        $1$ & Illusory
        & Pr\={a}tibh\={a}sika & Illusory snake \\
        $2$ & Empirical
        & Vy\={a}vah\={a}rika & Rope \\
        $3$ & Ultimate
        & P\={a}ram\={a}rthika & Brahman \\
        \hline
    \end{tabular}
\end{table}

The empirical world has a higher order of
reality than a dream or a perceptual illusion.
However, from the perspective of Advaita
Ved\={a}nta, it does not possess an existence
independent of Brahman.

The concept of M\={a}y\={a} is used in
\cite[Section~4.7]{subramanian2023introduction}
in a broad sense to discuss the distinction
between appearances and ultimate reality.

In our mathematical framework, we focus on
the epistemic aspect of M\={a}y\={a}, including
the misapprehension of dependent reality as
independent reality and the failure to recognize
one's true identity.

The above hierarchy motivates the introduction
of the ontological rank function in
Section~\ref{sec:hierarchical_ontology}.
Although this particular example contains four
levels, we develop our mathematical framework
for an arbitrary finite number of ontological
ranks.

\subsection{Ignorance, Superimposition, and Sublation}
\label{sec:philosophical_ignorance}

In Advaita Ved\={a}nta, ignorance is referred
to as \textit{Avidy\={a}}.
Ignorance may involve both a lack of knowledge
and an erroneous understanding of reality.

In later Advaita literature, two functions
of ignorance are often distinguished
\cite{sadananda1931vedantasara,menonAdvaita}:
\begin{enumerate}
    \item \textit{Concealment
    (\={A}vara\d{n}a):}
    The true nature of something is concealed
    from the individual.

    \item \textit{Projection
    (Vik\d{s}epa):}
    Something appears to the individual as
    different from what it actually is.
\end{enumerate}

In Example~\ref{ex:philosophical_rope_snake},
the failure to recognize the rope corresponds
to concealment, whereas the appearance of
the snake corresponds to projection.

Another important concept is
\textit{superimposition} (Adhy\={a}sa), which
involves attributing the properties of one
entity to another entity \cite{sep-shankara}.
For example, an individual may consider
the limitations of their body and mind to
be the limitations of their true Self.

The correction of a previous erroneous
cognition by subsequent knowledge is referred
to as \textit{sublation} (B\={a}dha).
For example, the perception of the snake is
sublated by the subsequent recognition of
the rope.

These concepts motivate our mathematical
representations of ontological error,
erroneous self-identification, and epistemic
revision in Sections~\ref{sec:epistemic_logic},
\ref{sec:superimposition}, and
\ref{sec:epistemic_revision_sublation},
respectively.

\subsection{Liberation and Self-Realization}
\label{sec:philosophical_liberation}

Liberation, called \textit{Mok\d{s}a}, is
one of the fundamental goals of Hindu
philosophy. In Advaita Ved\={a}nta, liberation
is associated with the elimination of ignorance
and the realization of the identity of
\={A}tman and Brahman\footnote{An interesting comparison can be made between
Mok\d{s}a in Hinduism and Nirv\={a}\d{n}a
in Buddhism
\cite[Section~7.1.3]{subramanian2023introduction},
\cite{harvey2012introduction}.
Both concepts are associated with liberation
from suffering and the cycle of birth and
death (\textit{Sa\d{m}s\={a}ra}) through
the elimination of ignorance.

However, an important philosophical difference
between Advaita Ved\={a}nta and Buddhism
concerns the nature of the Self.
Advaita Ved\={a}nta emphasizes the realization
of the true Self (\={A}tman), whereas Buddhism
emphasizes the principle of non-self
(\textit{An\={a}tman}), according to which
the components of an individual do not
constitute a permanent and independent Self.

Interestingly, although these two philosophies
have different interpretations of the Self,
both consider erroneous self-identification
to be closely related to suffering and ignorance.}
\cite{subramanian2023introduction,sep-shankara}.
An interesting aspect of this philosophy is
that the individual already possesses the
true nature which they seek to realize.
The following classical example, used by
\'{S}a\.{n}kara in his
\textit{Upade\'{s}as\={a}hasr\={i}}
(A Thousand Teachings), illustrates this
concept \cite[p.~123]{shankara1949thousand},
\cite{sep-shankara}.

\begin{example}[The Tenth Person]
\label{ex:tenth_person}
Consider ten individuals who cross a river.
After crossing the river, they decide to count
the members of the group to make sure that
everyone has crossed safely.
Each individual counts the other members
of the group and obtains nine. Therefore,
they conclude that one person is missing.
A passerby observes that each individual
has forgotten to count themselves.
After including themselves in the counting,
they realize that all ten individuals are
present.
\end{example}

In this classical example, the tenth person was
present throughout the entire process.
The acquisition of knowledge did not bring
the missing person into existence.
Similarly, according to Advaita Ved\={a}nta,
the identity of \={A}tman and Brahman holds
both before and after liberation.
The difference concerns the realization
of this identity.

This example motivates the distinction between
the actual ontology and the epistemic state
of an individual introduced in
Section~\ref{sec:epistemic_logic}.
It also motivates our investigation of whether
knowledge of reality necessarily implies
self-knowledge in
Section~\ref{sec:expressiveness_ontological_knowledge}.

\subsection{Connections with Other Philosophical Traditions}
\label{sec:connections_philosophical_traditions}

Several concepts in Advaita Ved\={a}nta have
interesting connections with other philosophical
traditions. Some of these connections are
discussed in
\cite[Sections~8 and~9]{subramanian2023introduction}.

In the following, we briefly discuss some of
these similarities and differences which are
particularly relevant to our mathematical
framework.

\subsubsection{Realism and Idealism}

One of the fundamental questions in metaphysics
is whether the objects that we perceive exist
independently of any mind.
For example, can a table exist independently
of any mind perceiving it?
Two important philosophical positions regarding
this question are \textit{realism} and
\textit{idealism} \cite{guyer2026idealism}.

According to metaphysical realism about physical
objects, the table can exist independently
of any perceiving mind. On the other hand,
according to metaphysical idealism, reality
is fundamentally mental or dependent upon mind.

One of the well-known forms of idealism is
the subjective idealism of George Berkeley
\cite{berkeley1710principles}.
According to Berkeley, sensible objects
consist of ideas perceived by minds.
His philosophy is often summarized by the
Latin phrase \textit{esse est percipi},
meaning ``to be is to be perceived.''

One may ask whether a table in a room ceases
to exist when everyone leaves the room.
According to Berkeley, the table can continue
to exist because it is perceived by God
\cite[Sections~3 and~6]{berkeley1710principles}.
However, it cannot exist independently of
all perceiving minds.

The position of Advaita Ved\={a}nta has some
similarities with both approaches.
From the empirical perspective,
\'{S}a\.{n}kara accepts the existence of
external objects independently of the
perception of a particular individual.
From the ultimate perspective, these objects
do not possess an existence independent of
Brahman \cite{sep-shankara}.
Therefore, the concept of M\={a}y\={a} does
not imply that every individual creates the
entire empirical world through their own
imagination.

This distinction motivates us to define the
actual ontological rank of an entity and the
rank attributed to it by an individual
separately in Sections~\ref{sec:hierarchical_ontology}
and~\ref{sec:epistemic_logic}, respectively.

\subsubsection{Hume's Philosophy and the Nature
of the Self}

David Hume investigated whether our belief
in the continued existence of objects can
be justified solely through our perceptions
\cite[Book~I, Part~IV, Section~II]{hume1739treatise}.

He also investigated the nature of personal
identity. Hume argued that when he examined
his own experience, he encountered particular
perceptions, such as sensations and emotions,
without encountering a separate and unchanging
Self \cite[Book~I, Part~IV, Section~VI]
{hume1739treatise}.

Advaita Ved\={a}nta also distinguishes the
true Self from changing thoughts, sensations,
and emotions. However, it considers consciousness
to be the underlying reality through which
these experiences are known.

Therefore, although both philosophies question
our ordinary understanding of personal identity,
they arrive at different conclusions regarding
the existence and nature of the Self.

\subsubsection{Monism and Spinoza's Philosophy}

Monism is a family of philosophical views
according to which reality is fundamentally
one in some respect.
An interesting example is the substance
monism of Baruch Spinoza, whose philosophy
has similarities with non-duality in Advaita
Ved\={a}nta
\cite[Section~9.2.1]{subramanian2023introduction}.

In his book \textit{Ethics}, Spinoza argues
that there exists only one substance, which
he identifies with God or Nature
\cite[Part~I, Propositions~14 and~15]
{spinoza2004ethics}.
Particular things are modes of this substance.

An interesting similarity between Spinoza's
philosophy and Advaita Ved\={a}nta is that
the multiplicity of particular things is
compatible with the uniqueness of an underlying
independent reality.

However, Spinoza's concept of substance and
its modes differs from the Advaita account
of Brahman and M\={a}y\={a}.
In particular, the distinction between
empirical and ultimate reality in Advaita
Ved\={a}nta plays a central role in its
explanation of apparent multiplicity.

This comparison motivates the distinction
between the number of entities in an ontology
and the number of ontologically independent
entities, as discussed in
Sections~\ref{sec:ontological_dependence_independence}
and~\ref{sec:uniqueness_ultimate_reality}.

\subsubsection{Islamic Mysticism and Sufism}

Advaita Ved\={a}nta also has interesting
connections with some traditions of Islamic
mysticism, commonly referred to as Sufism
\cite[Section~8.4]{subramanian2023introduction}.
For example, in the philosophical tradition
associated with Ibn `Arab\={i}, an important
topic is the relationship between the unity
of existence and the multiplicity of its
manifestations \cite{chittick1989sufi}.
This idea is often discussed in later Sufi
literature using the term
\textit{Wa\d{h}dat al-Wuj\={u}d}, meaning
the unity of existence.

An interesting similarity with Advaita
Ved\={a}nta is the distinction between
unlimited reality and its apparently limited
manifestations.
Moreover, both traditions emphasize the
significance of self-knowledge and the
limitations of purely intellectual knowledge
in spiritual realization.

Despite these similarities, there are important
differences between their theological and
metaphysical assumptions. In particular,
different Sufi traditions have different
interpretations of the relationship between
God and creation.

The above comparisons illustrate how questions
about unity, multiplicity, dependence, and
self-knowledge arise in different philosophical
traditions. In the following sections, we
investigate some of these questions using
a mathematical framework primarily motivated
by Advaita Ved\={a}nta.

\section{Hierarchical Ontology}
\label{sec:hierarchical_ontology}

In this section, we define the hierarchy of reality.
As explained in Section~\ref{sec:maya_levels_reality},
three orders of reality are commonly considered
in Advaita Ved\={a}nta \cite{menonAdvaita}.
Following our previous work
\cite[Section~4.7]{subramanian2023introduction},
we also consider absolute nonexistence as
a separate level.
In the following, we first consider an arbitrary
finite number of levels of reality and then
consider the four levels of reality as a
special case.

\subsection{Ontological Ranks}
\label{sec:ontological_ranks}

Ontology is the study of existence and reality. 
We refer to the level of reality of an entity as its 
\textit{ontological rank}.

\begin{definition}[Ontological hierarchy]
\label{def:ontological_hierarchy}
Let $n \geq 1$ be an integer. We define the 
\textit{ontological hierarchy} as the ordered set:
\begin{align}
    \mathcal{R}_n := \{0,1,\ldots,n\},
    \label{eq:ontological_hierarchy}
\end{align}
where $0 < 1 < \cdots < n$. 
The ranks $0$ and $n$ correspond to absolute nonexistence 
and ultimate reality, respectively. The ranks between 
$0$ and $n$ correspond to relative levels of reality.
\end{definition}

Let $\mathcal{X}$ denote the set of all entities under 
consideration. Note that an entity in $\mathcal{X}$ 
does not necessarily exist. For example, we can think 
of a tortoise having a horn although a tortoise does 
not have a horn. Therefore, we can include the horn of 
a tortoise in the set $\mathcal{X}$ and assign the 
ontological rank zero to it.

\begin{definition}[Ontological rank function]
\label{def:ontological_rank_function}
Let $\mathcal{X}$ be a nonempty set of entities and 
$\mathcal{R}_n$ be the ontological hierarchy. We define 
the \textit{ontological rank function} as:
\begin{align}
    \rho: \mathcal{X} \longrightarrow \mathcal{R}_n,
    \label{eq:ontological_rank_function}
\end{align}
where $\rho(x)$ denotes the ontological rank of the 
entity $x \in \mathcal{X}$.
\end{definition}

For two entities $x,y \in \mathcal{X}$, if
\begin{align}
    \rho(x) < \rho(y),
\end{align}
the ontological rank of $y$ is higher than that of $x$.
Note that the ontological ranks are ordinal. 
In other words, if $\rho(x)=1$ and $\rho(y)=2$, 
it does not mean that $y$ is twice as real as $x$.

\begin{example}[Four levels of reality]
\label{ex:four_levels_reality}
Consider the four levels of reality explained in 
\cite[Section~4.7]{subramanian2023introduction}. 
In this case, we have $n=3$ and:
\begin{align}
    \mathcal{R}_3 = \{0,1,2,3\},
\end{align}
where the four ontological ranks are:
\begin{itemize}
    \item Rank $0$: Absolute nonexistence 
    (\textit{asat}).
    \item Rank $1$: Apparent reality 
    (\textit{pr\={a}tibh\={a}sika}).
    \item Rank $2$: Empirical reality 
    (\textit{vy\={a}vah\={a}rika}).
    \item Rank $3$: Ultimate reality 
    (\textit{p\={a}ram\={a}rthika}).
\end{itemize}

Consider a rope in a dark room. Someone may mistakenly 
see the rope as a snake because of darkness. 
Let $h$, $s$, $r$, and $b$ denote the horn of a 
tortoise, the illusory snake, the rope, and Brahman, 
respectively. Hence, we have:
\begin{align}
    \mathcal{X} = \{h,s,r,b\}.
\end{align}
The ontological ranks of these entities are
\begin{align}
    \rho(h) = 0, \quad
    \rho(s) = 1, \quad
    \rho(r) = 2, \quad
    \rho(b) = 3.
    \label{eq:four_rank_example}
\end{align}

Neither the horn of a tortoise nor the
illusory snake exists in empirical reality. 
However, there is a difference between these two. 
The snake appears to the person who sees the rope 
in darkness, while the horn of a tortoise has no such 
appearance in this example. Therefore, the illusory 
snake and the horn of a tortoise have different 
ontological ranks.
\end{example}

Note that the ontological rank function is not 
necessarily injective or surjective. In other words, 
different entities may have the same ontological rank 
and there may exist an ontological rank to which no 
entity is assigned. Particularly, we have not assumed 
the existence or uniqueness of an entity with the 
highest ontological rank. We will investigate the 
existence and uniqueness of ultimate reality in the 
following sections.

\subsection{Rank-Dependent Existence}
\label{sec:rank_dependent_existence}

Consider again Example~\ref{ex:four_levels_reality}. 
Does the illusory snake exist? The answer to this question
depends on the level of reality under consideration. 
The snake exists as an appearance but it does not exist 
in empirical reality. Similarly, according to Advaita 
Ved\={a}nta, the empirical world exists in empirical 
reality but it does not have absolute reality \cite{menonAdvaita,sep-shankara}. 
Therefore, it is useful to define existence with respect 
to the ontological ranks.

\begin{definition}[Rank-dependent existence]
\label{def:rank_dependent_existence}
Let $\rho: \mathcal{X} \rightarrow \mathcal{R}_n$ be an 
ontological rank function. For every $x \in \mathcal{X}$ 
and $i \in \{1,\ldots,n\}$, we define the 
\textit{rank-dependent existence predicate} as:
\begin{align}
    E_i(x) \iff \rho(x) \geq i,
    \label{eq:rank_dependent_existence}
\end{align}
where $\iff$ denotes if and only if. In other words, 
$E_i(x)$ is true if and only if the ontological rank 
of $x$ is at least $i$.
\end{definition}

A predicate is a statement whose truth value depends on
its arguments. For example, $E_2(x)$ may be true for one
entity and false for another entity.

Although the ontological rank function takes 
$n+1$ possible values, every existence predicate takes 
only two truth values, i.e., true or false. Hence, we 
can use classical two-valued logic throughout this paper.

Also, note that we have excluded rank zero from the 
definition of the existence predicate. The reason is 
that if we considered $i=0$ in 
Eq.~(\ref{eq:rank_dependent_existence}), we would have:
\begin{align*}
    E_0(x) \iff \rho(x) \geq 0,
\end{align*}
which is true for every $x \in \mathcal{X}$, including 
the entities with absolute nonexistence.

\begin{example}[Rank-dependent existence of the illusory snake]
\label{ex:rank_dependent_existence}
Consider Example~\ref{ex:four_levels_reality}. 
As the ontological rank of the illusory snake is 
$\rho(s)=1$, we have:
\begin{align*}
    E_1(s) = \text{True}, \quad
    E_2(s) = \text{False}, \quad
    E_3(s) = \text{False}.
\end{align*}
In other words, the illusory snake has apparent reality
but it does not have empirical or ultimate reality.
On the other hand, as the ontological rank of the rope 
is $\rho(r)=2$, we have:
\begin{align*}
    E_1(r) = \text{True}, \quad
    E_2(r) = \text{True}, \quad
    E_3(r) = \text{False}.
\end{align*}
Table~\ref{table:rank_dependent_existence} reports the 
truth values of the existence predicates for all the 
entities considered in Example~\ref{ex:four_levels_reality}.
\end{example}

\begin{table}[!h]
    \centering
    \caption{The ontological ranks and the truth values 
    of the rank-dependent existence predicates for the 
    entities in Example~\ref{ex:four_levels_reality}.}
    \label{table:rank_dependent_existence}
    \begin{tabular}{lcccc}
        \hline
        Entity $x$ & $\rho(x)$ & $E_1(x)$ & $E_2(x)$ & $E_3(x)$ \\
        \hline
        Horn of a tortoise & 0 & False & False & False \\
        Illusory snake     & 1 & True  & False & False \\
        Rope               & 2 & True  & True  & False \\
        Brahman            & 3 & True  & True  & True  \\
        \hline
    \end{tabular}
\end{table}

Note that $E_i(x)$ does not necessarily mean that the 
ontological rank of $x$ is equal to $i$. For example, 
as Table~\ref{table:rank_dependent_existence} shows, 
$E_1(r)$ is true although $\rho(r)=2$. 
Also, $E_i(x)$ does not specify whether an individual 
is aware of the existence of $x$. We will discuss the 
knowledge of individuals about the levels of reality 
in the subsequent sections.

\begin{proposition}[Monotonicity of existence]
\label{prop:monotonicity_existence}
For every $x \in \mathcal{X}$ and 
$i,j \in \{1,\ldots,n\}$ where $i \leq j$, we have:
\begin{align}
    E_j(x) \implies E_i(x).
    \label{eq:monotonicity_existence}
\end{align}
\end{proposition}

\begin{proof}
According to Definition~\ref{def:rank_dependent_existence},
if $E_j(x)$ is true, we have $\rho(x) \geq j$. 
As $i \leq j$, we have:
\begin{align*}
    \rho(x) \geq j \geq i.
\end{align*}
Hence, $\rho(x) \geq i$ which, according to 
Eq.~(\ref{eq:rank_dependent_existence}), results in 
$E_i(x)$.
\end{proof}

According to Proposition~\ref{prop:monotonicity_existence},
for every $x \in \mathcal{X}$, we have:
\begin{align}
    E_n(x) \implies E_{n-1}(x) \implies
    \cdots \implies E_1(x).
    \label{eq:hierarchy_existence}
\end{align}
Note that the converse of 
Eq.~(\ref{eq:monotonicity_existence}) does not hold 
in general for $i<j$. For example, for the illusory 
snake, $E_1(s)$ is true while $E_2(s)$ is false.

\subsection{Set-Theoretic Representation of the Ontological Hierarchy}
\label{sec:set_theoretic_ontology}

So far, we have used the ontological rank function to 
represent the hierarchy of reality. We can also represent 
this hierarchy using set theory.

\begin{definition}[Reality sets]
\label{def:reality_sets}
Let $\rho: \mathcal{X} \rightarrow \mathcal{R}_n$ be an 
ontological rank function. For every 
$i \in \{1,\ldots,n\}$, we define the \textit{reality set} 
$\mathcal{X}_i$ as:
\begin{align}
    \mathcal{X}_i 
    &:= \{x \in \mathcal{X} \mid E_i(x)\} \nonumber\\
    &= \{x \in \mathcal{X} \mid \rho(x) \geq i\}.
    \label{eq:reality_sets}
\end{align}
For convenience, we also define $\mathcal{X}_0 :=
\mathcal{X}$.
\end{definition}

The set $\mathcal{X}_i$ includes all the entities whose 
ontological ranks are at least $i$. Particularly, 
$\mathcal{X}_1$ includes all the entities except those 
with absolute nonexistence, while $\mathcal{X}_n$ includes 
only the entities with ultimate reality.

\begin{example}[Reality sets]
\label{ex:reality_sets}
Consider Example~\ref{ex:four_levels_reality}. According 
to Eq.~(\ref{eq:four_rank_example}), we have:
\begin{align}
    \mathcal{X}_0 = \{h,s,r,b\}, \quad
    \mathcal{X}_1 = \{s,r,b\}, \quad
    \mathcal{X}_2 = \{r,b\}, \quad
    \mathcal{X}_3 = \{b\}.
    \label{eq:example_reality_sets}
\end{align}
As can be seen, these sets are nested, i.e.:
\begin{align*}
    \mathcal{X}_3 \subseteq \mathcal{X}_2
    \subseteq \mathcal{X}_1 \subseteq \mathcal{X}_0.
\end{align*}
\end{example}

The following proposition shows that the reality sets 
are always nested, regardless of the assignment of 
ontological ranks.

\begin{proposition}[Nestedness of reality sets]
\label{prop:nested_reality_sets}
The reality sets defined in Definition~\ref{def:reality_sets}
satisfy:
\begin{align}
    \mathcal{X}_n \subseteq \mathcal{X}_{n-1}
    \subseteq \cdots \subseteq \mathcal{X}_1
    \subseteq \mathcal{X}_0 = \mathcal{X}.
    \label{eq:nested_reality_sets}
\end{align}
\end{proposition}

\begin{proof}
Let $i,j \in \{1,\ldots,n\}$ where $i \leq j$. 
Assume that $x \in \mathcal{X}_j$. According to 
Eq.~(\ref{eq:reality_sets}), we have:
\begin{align*}
    \rho(x) \geq j \geq i.
\end{align*}
Hence, $\rho(x) \geq i$ which results in 
$x \in \mathcal{X}_i$. Therefore, we have:
\begin{align*}
    \mathcal{X}_j \subseteq \mathcal{X}_i,
    \qquad \forall i \leq j.
\end{align*}
Moreover, $\mathcal{X}_1 \subseteq \mathcal{X}_0$ 
as $\mathcal{X}_0=\mathcal{X}$.
\end{proof}

An interesting question is whether we can obtain the 
ontological rank function from the reality sets. 
For example, consider Eq.~(\ref{eq:example_reality_sets}).
The rope $r$ belongs to $\mathcal{X}_0$, $\mathcal{X}_1$, 
and $\mathcal{X}_2$, but it does not belong to 
$\mathcal{X}_3$. The largest index of a reality set 
containing $r$ is two which is the ontological rank of 
the rope. The following theorem generalizes this observation.

\begin{theorem}[Equivalent representations of the 
ontological hierarchy]
\label{thm:equivalent_ontology}
There is a one-to-one correspondence between the 
ontological rank functions 
$\rho: \mathcal{X} \rightarrow \mathcal{R}_n$ and the 
sequences of nested sets satisfying 
Eq.~(\ref{eq:nested_reality_sets}). 
The reality sets can be obtained from the ontological 
rank function using Eq.~(\ref{eq:reality_sets}) and the 
ontological rank function can be obtained from the 
reality sets as:
\begin{align}
    \rho(x) = \max\{i \in \mathcal{R}_n 
    \mid x \in \mathcal{X}_i\}.
    \label{eq:rank_from_reality_sets}
\end{align}
\end{theorem}

\begin{proof}
Given an ontological rank function $\rho$, we can obtain
the reality sets using Eq.~(\ref{eq:reality_sets}). 
According to Proposition~\ref{prop:nested_reality_sets},
these sets are nested. Recovering the rank function from 
these sets using Eq.~(\ref{eq:rank_from_reality_sets}) 
results in:
\begin{align*}
    \max\{i \in \mathcal{R}_n \mid x \in \mathcal{X}_i\}
    &= \max\{i \in \mathcal{R}_n \mid \rho(x) \geq i\}
    = \rho(x).
\end{align*}

Conversely, assume that we are given a sequence of nested 
sets satisfying Eq.~(\ref{eq:nested_reality_sets}). 
We define $\rho(x)$ using 
Eq.~(\ref{eq:rank_from_reality_sets}). The maximum in 
this equation always exists because $\mathcal{R}_n$ is 
finite and every $x \in \mathcal{X}$ belongs to 
$\mathcal{X}_0$.

If $x \in \mathcal{X}_i$, according to the definition 
of maximum, we have $\rho(x) \geq i$. On the other hand,
if $\rho(x) \geq i$, as the sets are nested, we have:
\begin{align*}
    x \in \mathcal{X}_{\rho(x)}
    \subseteq \mathcal{X}_i.
\end{align*}
Hence, we have:
\begin{align}
    x \in \mathcal{X}_i \iff \rho(x) \geq i.
\end{align}
Therefore, we recover the original reality sets. As each
of the two representations can be uniquely obtained from
the other one, there is a one-to-one correspondence 
between them.
\end{proof}

According to Theorem~\ref{thm:equivalent_ontology}, we 
can use either the ontological rank function or the 
nested reality sets to represent the hierarchy of reality.
We will use both representations throughout this paper.

\section{Ontological Dependence and Independence}
\label{sec:ontological_dependence_independence}

In Section~\ref{sec:hierarchical_ontology}, we defined 
the ontological rank of an entity and explained how to 
represent the hierarchy of reality. However, we have not 
yet discussed how the existence of an entity may depend 
on the existence of another entity. In this section, we 
define ontological dependence and independence. We also 
investigate the relationship between ontological dependence 
and the levels of reality and show under what conditions 
an ultimate reality exists.

\subsection{Ontological Dependence}
\label{sec:ontological_dependence}

Consider again the example of a rope and an illusory 
snake, explained in Example~\ref{ex:four_levels_reality}. 
The appearance of the snake depends on the existence of 
the rope. Had there been no rope in this example, the 
person would not have mistaken the rope for a snake. 
However, the existence of the rope does not depend on 
the appearance of the snake. We refer to this dependence 
as \textit{ontological dependence}.

\begin{definition}[Ontological dependence]
\label{def:ontological_dependence}
Let $\mathcal{X}$ be a set of entities. We define the 
\textit{ontological dependence} as a binary relation:
\begin{align}
    D \subseteq \mathcal{X} \times \mathcal{X},
    \label{eq:ontological_dependence}
\end{align}
where $D(x,y)$, or equivalently $(x,y) \in D$, means 
that the existence of $x$ is ontologically dependent 
on $y$. We also say that $y$ is an 
\textit{ontological ground} of $x$.
\end{definition}

A binary relation on a set is a collection of ordered 
pairs of elements of that set. For example, if 
$\mathcal{X}=\{s,r\}$, where $s$ and $r$ denote the 
illusory snake and the rope, respectively, we can 
represent their ontological dependence as:
\begin{align*}
    D = \{(s,r)\}.
\end{align*}
Hence, $D(s,r)$ is true while $D(r,s)$ is false.

Ontological dependence is different from causal 
dependence. For example, a carpenter may make a table 
out of wood. The carpenter is a cause of the production 
of the table, while the wood is the material on which 
the existence of the table depends. In this paper, we 
are interested in ontological dependence between 
different levels of reality. We do not consider causal 
dependence or the dependence of entities on one another 
within the same ontological rank.

In the following, we introduce four axioms for our 
ontological framework. An \textit{axiom} is a statement 
which we assume to be true and use for proving other 
statements. Throughout this section, the entities 
$x,y,z$ belong to $\mathcal{X}$.

\begin{axiom}[Existence of positive reality]
\label{axiom:positive_reality}
There exists at least one entity whose ontological 
rank is greater than zero, i.e.:
\begin{align}
    \exists x \in \mathcal{X}: \rho(x)>0.
    \label{eq:axiom_positive_reality}
\end{align}
\end{axiom}

Here, $\exists$ denotes ``there exists''. According to 
Definition~\ref{def:reality_sets}, 
Axiom~\ref{axiom:positive_reality} can also be written as:
\begin{align*}
    \mathcal{X}_1 \neq \varnothing,
\end{align*}
where $\varnothing$ denotes the empty set. This axiom 
simply states that at least one entity has some level 
of reality. We have not assumed the existence of an 
entity with ultimate reality, i.e., 
$\mathcal{X}_n \neq \varnothing$.

\begin{axiom}[Ontological dependence and rank]
\label{axiom:dependence_rank}
If $x$ is ontologically dependent on $y$, the ontological 
rank of $x$ is positive and smaller than that of $y$, 
i.e.:
\begin{align}
    D(x,y) \implies 0 < \rho(x) < \rho(y).
    \label{eq:axiom_dependence_rank}
\end{align}
\end{axiom}

For example, the illusory snake is ontologically 
dependent on the rope and we have:
\begin{align*}
    0 < \rho(s) = 1 < 2 = \rho(r).
\end{align*}
According to Axiom~\ref{axiom:dependence_rank}, an 
entity with absolute nonexistence cannot be ontologically 
dependent on another entity. Moreover, it cannot be an 
ontological ground of any entity.

The converse of Eq.~(\ref{eq:axiom_dependence_rank}) 
does not necessarily hold. For example, both a rope 
and a chair have empirical reality. Although the 
ontological rank of the illusory snake is smaller 
than that of the chair, the appearance of the snake 
in our example depends on the rope and has nothing 
to do with the chair.

\begin{axiom}[Transitivity of ontological dependence]
\label{axiom:transitivity_dependence}
If $x$ is ontologically dependent on $y$ and $y$ is 
ontologically dependent on $z$, then $x$ is ontologically 
dependent on $z$, i.e.:
\begin{align}
    D(x,y) \land D(y,z) \implies D(x,z),
    \label{eq:axiom_transitivity_dependence}
\end{align}
where $\land$ denotes the logical conjunction (and).
\end{axiom}

For example, assume that the illusory snake $s$ is 
ontologically dependent on the rope $r$ and the rope 
is ontologically dependent on Brahman $b$. According 
to Axiom~\ref{axiom:transitivity_dependence}, the 
illusory snake is also ontologically dependent on 
Brahman, i.e.:
\begin{align*}
    D(s,r) \land D(r,b) \implies D(s,b).
\end{align*}

\begin{axiom}[Existence of an ontological ground]
\label{axiom:existence_ground}
Every entity with a positive ontological rank smaller 
than $n$ is ontologically dependent on at least one 
entity, i.e.:
\begin{align}
    0 < \rho(x) < n
    \implies \exists y \in \mathcal{X}: D(x,y).
    \label{eq:axiom_existence_ground}
\end{align}
\end{axiom}

According to Axioms~\ref{axiom:dependence_rank} 
and~\ref{axiom:existence_ground}, every entity with 
relative reality is ontologically dependent on at least 
one entity with a higher ontological rank.

It is worth mentioning that none of the above axioms 
assumes that all the entities with relative reality 
are dependent on the same entity. Also, we have not 
assumed the existence or uniqueness of ultimate reality. 
We will investigate these properties in the following 
subsections.

\subsection{Properties of Ontological Dependence}
\label{sec:properties_ontological_dependence}

In this subsection, we investigate some properties of
ontological dependence. We first show that an entity
cannot be ontologically dependent on itself. Moreover,
two entities cannot be ontologically dependent on each
other.

\begin{proposition}[Irreflexivity and asymmetry of
ontological dependence]
\label{prop:irreflexivity_asymmetry}
For every $x,y \in \mathcal{X}$, the ontological
dependence relation $D$ satisfies the following
properties:
\begin{itemize}
    \item \textit{Irreflexivity:}
    \begin{align}
        \neg D(x,x).
        \label{eq:irreflexivity_dependence}
    \end{align}
    \item \textit{Asymmetry:}
    \begin{align}
        D(x,y) \implies \neg D(y,x),
        \label{eq:asymmetry_dependence}
    \end{align}
\end{itemize}
where $\neg$ denotes the logical negation (not).
\end{proposition}

\begin{proof}
We prove both properties by contradiction.

\textit{Irreflexivity:}
Assume that an entity $x$ is ontologically dependent
on itself, i.e., $D(x,x)$. According to
Axiom~\ref{axiom:dependence_rank}, we have:
\begin{align*}
    \rho(x) < \rho(x),
\end{align*}
which is a contradiction.

\textit{Asymmetry:}
Assume that $D(x,y)$ and $D(y,x)$ both hold.
According to Axiom~\ref{axiom:dependence_rank}, we have:
\begin{align*}
    D(x,y) &\implies \rho(x) < \rho(y),\\
    D(y,x) &\implies \rho(y) < \rho(x).
\end{align*}
Combining the above two inequalities results in:
\begin{align*}
    \rho(x) < \rho(y) < \rho(x),
\end{align*}
which is a contradiction.
\end{proof}

A binary relation which is irreflexive and transitive
is called a \textit{strict partial order}. Therefore,
according to Proposition~\ref{prop:irreflexivity_asymmetry}
and Axiom~\ref{axiom:transitivity_dependence}, the
ontological dependence relation $D$ is a strict partial
order on $\mathcal{X}$.

We now investigate whether an entity can depend on
another entity which, in turn, depends on another
entity and so on indefinitely.

\begin{definition}[Chain of ontological dependence]
\label{def:dependence_chain}
A sequence of entities $x_0,x_1,\ldots,x_k$ is called
a \textit{chain of ontological dependence} of length
$k$ if:
\begin{align}
    D(x_i,x_{i+1}), \qquad \forall i \in \{0,\ldots,k-1\}.
    \label{eq:dependence_chain}
\end{align}
\end{definition}

For example, assume that the illusory snake $s$ is
ontologically dependent on the rope $r$ and the rope
is ontologically dependent on Brahman $b$. We can
represent this chain of ontological dependence as:
\begin{align*}
    s \longrightarrow r \longrightarrow b,
\end{align*}
where $x \longrightarrow y$ denotes $D(x,y)$.
The length of this chain is two.

\begin{proposition}[Upper bound on the length of a
chain of ontological dependence]
\label{prop:bound_dependence_chain}
Let $x_0,x_1,\ldots,x_k$ be a chain of ontological
dependence. The length of this chain is upper bounded
as:
\begin{align}
    k \leq n-\rho(x_0).
    \label{eq:bound_dependence_chain}
\end{align}
\end{proposition}

\begin{proof}
According to Axiom~\ref{axiom:dependence_rank} and
Definition~\ref{def:dependence_chain}, we have:
\begin{align*}
    \rho(x_0) < \rho(x_1) < \cdots < \rho(x_k).
\end{align*}
As the ontological ranks are integers, the ontological
rank increases by at least one in every step of the
chain. Hence, we have:
\begin{align*}
    \rho(x_1) &\geq \rho(x_0)+1,\\
    \rho(x_2) &\geq \rho(x_1)+1
    \geq \rho(x_0)+2,\\
    &\,\,\vdots\\
    \rho(x_k) &\geq \rho(x_0)+k.
\end{align*}
On the other hand, as $n$ is the highest ontological
rank, we have $\rho(x_k) \leq n$. Therefore:
\begin{align*}
    \rho(x_0)+k \leq \rho(x_k) \leq n.
\end{align*}
Rearranging the above inequality results in
Eq.~(\ref{eq:bound_dependence_chain}).
\end{proof}

For example, consider the four levels of reality where
$n=3$. If the first entity in a chain has an ontological
rank of one, according to
Proposition~\ref{prop:bound_dependence_chain}, the
maximum possible length of the chain is $3-1=2$.
The chain of the illusory snake, the rope, and Brahman
achieves this upper bound.

\begin{corollary}[Impossibility of infinite ontological
dependence chains]
\label{corollary:finite_dependence_chain}
There does not exist an infinite chain of ontological
dependence.
\end{corollary}

\begin{proof}
If there existed an infinite chain starting from $x_0$,
we could obtain a finite chain of length greater than
$n-\rho(x_0)$ by taking a sufficiently long initial
part of the chain. This contradicts
Proposition~\ref{prop:bound_dependence_chain}.
\end{proof}

An interesting point is that the set of entities
$\mathcal{X}$ can be infinite while the length of every
chain of ontological dependence is finite. This is
because we have assumed a finite number of ontological
ranks and have not imposed any restriction on the
number of entities.

\subsection{Existence of Ultimate Reality}
\label{sec:existence_ultimate_reality}

So far, we have assumed the existence of at least one
entity with a positive ontological rank, according to
Axiom~\ref{axiom:positive_reality}. However, we have
not assumed the existence of an entity with the highest
ontological rank. An interesting question is whether
we can prove the existence of such an entity using
the axioms introduced in
Section~\ref{sec:ontological_dependence}.

\begin{theorem}[Existence of ultimate reality]
\label{thm:existence_ultimate_reality}
There exists at least one entity with the highest
ontological rank, i.e.:
\begin{align}
    \exists b \in \mathcal{X}: \rho(b)=n.
    \label{eq:existence_ultimate_reality}
\end{align}
Equivalently, we have:
\begin{align*}
    \mathcal{X}_n \neq \varnothing.
\end{align*}
\end{theorem}

\begin{proof}
According to Axiom~\ref{axiom:positive_reality}, there
exists an entity $x_0 \in \mathcal{X}$ where
$\rho(x_0)>0$. If $\rho(x_0)=n$, the theorem is
proved. Otherwise, we have:
\begin{align*}
    0 < \rho(x_0) < n.
\end{align*}
According to Axiom~\ref{axiom:existence_ground}, there
exists an entity $x_1 \in \mathcal{X}$ such that
$D(x_0,x_1)$. Hence, according to
Axiom~\ref{axiom:dependence_rank}, we have:
\begin{align*}
    0 < \rho(x_0) < \rho(x_1) \leq n.
\end{align*}
If $\rho(x_1)=n$, the theorem is proved. Otherwise,
according to Axiom~\ref{axiom:existence_ground}, there
exists another entity $x_2$ such that $D(x_1,x_2)$.

Continuing this procedure, we obtain a chain of
ontological dependence:
\begin{align*}
    x_0 \longrightarrow x_1 \longrightarrow
    x_2 \longrightarrow \cdots,
\end{align*}
where the corresponding ontological ranks satisfy:
\begin{align*}
    \rho(x_0) < \rho(x_1) < \rho(x_2) < \cdots.
\end{align*}
According to
Proposition~\ref{prop:bound_dependence_chain}, the
length of this chain cannot be greater than
$n-\rho(x_0)$. Therefore, the above procedure must
terminate after a finite number of steps.

Let $x_k$ be the last entity in the chain. Assume,
by contradiction, that $\rho(x_k)<n$. As
$\rho(x_k)>0$, according to
Axiom~\ref{axiom:existence_ground}, there exists an
entity $x_{k+1}$ such that $D(x_k,x_{k+1})$. This
contradicts the termination of the procedure at $x_k$.
Hence, we have:
\begin{align*}
    \rho(x_k)=n.
\end{align*}
Letting $b:=x_k$ completes the proof.
\end{proof}

Theorem~\ref{thm:existence_ultimate_reality} shows that
the existence of positive reality, the existence of
higher ontological grounds, and the finiteness of the
ontological hierarchy, together with the strict increase
of ranks along a chain of dependence, result in the
existence of ultimate reality.

We can also show that every entity with relative reality
is ontologically dependent on at least one entity with
ultimate reality.

\begin{corollary}[Existence of an ultimate ontological ground]
\label{corollary:ultimate_ground}
For every $x \in \mathcal{X}$ with a positive ontological
rank smaller than $n$, there exists an entity
$b \in \mathcal{X}_n$ such that $x$ is ontologically
dependent on $b$, i.e.:
\begin{align}
    0 < \rho(x) < n
    \implies \exists b \in \mathcal{X}_n: D(x,b).
    \label{eq:existence_ultimate_ground}
\end{align}
\end{corollary}

\begin{proof}
Let $x \in \mathcal{X}$ where $0 < \rho(x) < n$.
Following the same procedure as in the proof of
Theorem~\ref{thm:existence_ultimate_reality}, starting
from $x$, we obtain a finite chain of ontological
dependence:
\begin{align*}
    x=x_0 \longrightarrow x_1 \longrightarrow
    \cdots \longrightarrow x_k=b,
\end{align*}
where $\rho(b)=n$. We have:
\begin{align*}
    D(x_0,x_1) \land D(x_1,x_2)
    \land \cdots \land D(x_{k-1},x_k).
\end{align*}
By repeatedly applying the transitivity of ontological
dependence (see Axiom~\ref{axiom:transitivity_dependence}),
we obtain $D(x_0,x_k)$. As $x_0=x$ and $x_k=b$, we
have $D(x,b)$.
\end{proof}

The existence of ultimate reality does not necessarily
imply its uniqueness. The following example shows that
the four axioms introduced so far allow the existence
of multiple entities with ultimate reality.

\begin{example}[Non-uniqueness of ultimate reality]
\label{ex:non_uniqueness_ultimate_reality}
Let $n=3$ and consider the following set of entities:
\begin{align*}
    \mathcal{X}=\{x_1,x_2,b_1,b_2\},
\end{align*}
where the four entities are distinct. Assume that
their ontological ranks are:
\begin{align*}
    \rho(x_1) &= \rho(x_2)=2,\\
    \rho(b_1) &= \rho(b_2)=3.
\end{align*}
We define the ontological dependence relation as:
\begin{align*}
    D=\{(x_1,b_1),(x_2,b_2)\}.
\end{align*}
It can be verified that all four axioms of
Section~\ref{sec:ontological_dependence} are satisfied.
However, we have:
\begin{align*}
    \mathcal{X}_3=\{b_1,b_2\}.
\end{align*}
Hence, there exist two distinct entities with ultimate
reality.
\end{example}

According to Theorem~\ref{thm:existence_ultimate_reality}
and Example~\ref{ex:non_uniqueness_ultimate_reality},
we can conclude that:
\begin{align}
    |\mathcal{X}_n| \geq 1, \label{eq:cardinality_ultimate_reality_lower_bound}
\end{align}
where $|\mathcal{X}_n|$ denotes the cardinality (number
of elements) of the set $\mathcal{X}_n$. We will
investigate the additional conditions under which
$|\mathcal{X}_n|=1$ in Section~\ref{sec:non_duality}.

\subsection{Ontological Independence}
\label{sec:ontological_independence}

So far, we have discussed the ontological dependence
of entities on one another. An interesting question
is whether there exists an entity which does not
depend on any other entity. In the following, we
define ontological independence and investigate its
relationship with ultimate reality.

\begin{definition}[Ontological independence]
\label{def:ontological_independence}
An entity $x \in \mathcal{X}$ is \textit{ontologically
independent} if it has a positive ontological rank and
is not ontologically dependent on any entity. We denote
the ontological independence of $x$ by $J(x)$ and
define it as:
\begin{align}
    J(x) \iff E_1(x) \land
    \neg \exists y \in \mathcal{X}: D(x,y).
    \label{eq:ontological_independence}
\end{align}
\end{definition}

One may ask why we have included $E_1(x)$ in
Eq.~(\ref{eq:ontological_independence}). Consider an
entity $x$ with absolute nonexistence, i.e., $\rho(x)=0$.
According to Axiom~\ref{axiom:dependence_rank}, this
entity cannot be ontologically dependent on any entity.
Hence, if we excluded $E_1(x)$ from the definition of
ontological independence, every entity with absolute
nonexistence would be considered ontologically independent.
For example, the horn of a tortoise would be considered
an independently real entity.

The following theorem shows the relationship between
ontological independence and ultimate reality.

\begin{theorem}[Ontological independence and ultimate reality]
\label{thm:independence_ultimate_reality}
An entity is ontologically independent if and only if
it has the highest ontological rank, i.e.:
\begin{align}
    J(x) \iff E_n(x), \qquad \forall x \in \mathcal{X}.
    \label{eq:independence_ultimate_reality}
\end{align}
\end{theorem}

\begin{proof}
We prove both directions of
Eq.~(\ref{eq:independence_ultimate_reality}).

\textit{First direction ($\implies$):}
Assume that $J(x)$ holds. According to
Definition~\ref{def:ontological_independence}, we have:
\begin{align*}
    \rho(x) \geq 1,
    \qquad
    \neg \exists y \in \mathcal{X}: D(x,y).
\end{align*}
Assume, by contradiction, that $\rho(x)<n$. Hence:
\begin{align*}
    0 < \rho(x) < n.
\end{align*}
According to Axiom~\ref{axiom:existence_ground}, there
exists an entity $y \in \mathcal{X}$ such that
$D(x,y)$. This contradicts the assumption that $x$
is ontologically independent. Therefore, $\rho(x)=n$
which results in $E_n(x)$.

\textit{Second direction ($\impliedby$):}
Assume that $E_n(x)$ holds. According to
Definition~\ref{def:rank_dependent_existence}, we have
$\rho(x)=n$ as $n$ is the highest ontological rank.
Assume, by contradiction, that there exists an entity
$y \in \mathcal{X}$ such that $D(x,y)$. According to
Axiom~\ref{axiom:dependence_rank}, we have:
\begin{align*}
    \rho(y) > \rho(x) = n,
\end{align*}
which contradicts the fact that $n$ is the highest
ontological rank. Hence, we have:
\begin{align*}
    \neg \exists y \in \mathcal{X}: D(x,y).
\end{align*}
Moreover, as $\rho(x)=n \geq 1$, we have $E_1(x)$.
Therefore, according to
Eq.~(\ref{eq:ontological_independence}), $J(x)$ holds.
\end{proof}

Let $\mathcal{X}_J$ denote the set of all ontologically
independent entities, i.e.:
\begin{align}
    \mathcal{X}_J :=
    \{x \in \mathcal{X} \mid J(x)\}.
    \label{eq:set_independent_entities}
\end{align}
According to Theorem~\ref{thm:independence_ultimate_reality}
and Definition~\ref{def:reality_sets}, we have:
\begin{align}
    \mathcal{X}_J = \mathcal{X}_n.
    \label{eq:independent_ultimate_sets}
\end{align}
Hence, the set of all ontologically independent entities
is the same as the set of all entities with ultimate
reality.

\begin{corollary}[Existence of an ontologically
independent entity]
\label{corollary:existence_independent_entity}
There exists at least one ontologically independent
entity, i.e.:
\begin{align}
    \exists b \in \mathcal{X}: J(b).
    \label{eq:existence_independent_entity}
\end{align}
\end{corollary}

\begin{proof}
According to Theorem~\ref{thm:existence_ultimate_reality},
we have $\mathcal{X}_n \neq \varnothing$. Hence, using
Eq.~(\ref{eq:independent_ultimate_sets}), we have:
\begin{align*}
    \mathcal{X}_J = \mathcal{X}_n \neq \varnothing.
\end{align*}
\end{proof}

Another consequence of
Eq.~(\ref{eq:independent_ultimate_sets}) is that:
\begin{align}
    |\mathcal{X}_J|=1 \iff |\mathcal{X}_n|=1.
    \label{eq:uniqueness_independence_ultimate}
\end{align}
In other words, proving the uniqueness of ultimate
reality is equivalent to proving the uniqueness of
ontologically independent reality. We will use this
result in Section~\ref{sec:non_duality} to investigate
the non-duality of ultimate reality.

\section{Epistemic Logic and Cognition}
\label{sec:epistemic_logic}

In the previous sections, we discussed the ontological
ranks of entities and their ontological dependence and
independence. However, we have not yet discussed how
an individual perceives these entities. For example,
the ontological rank of an entity may be different
from what an individual thinks it is.

Epistemology is the study of knowledge. The branch of
mathematical logic which deals with knowledge and
reasoning about knowledge is called \textit{epistemic
logic}. In this section, we first introduce epistemic
states and explain how an individual may make a mistake
in determining the ontological rank of an entity.
Then, we develop an epistemic logic for the hierarchy
of reality introduced in
Section~\ref{sec:hierarchical_ontology}.

\subsection{Epistemic States and Attributed Ontological Ranks}
\label{sec:epistemic_states}

Consider again the example of a rope and an illusory
snake. Assume that someone enters a dark room and
mistakenly sees a rope as a snake. After turning on
the light, the person finds out that it was a rope.
What has changed after turning on the light?
The rope itself has remained unchanged. What has
changed is the person's knowledge about what they
have seen. We say that the \textit{epistemic state}
of the person has changed.

\begin{definition}[Epistemic state]
\label{def:epistemic_state}
Let $\mathcal{S}$ denote a nonempty set of possible
states of knowledge and belief of an individual.
We refer to every $s \in \mathcal{S}$ as an
\textit{epistemic state} and to $\mathcal{S}$ as
the \textit{epistemic state space}.
\end{definition}

For example, in the example of the rope and the
illusory snake, we can consider the following three
epistemic states of the individual:
\begin{itemize}
    \item $s_1$: The individual believes that there
    is a snake in the room.
    \item $s_2$: The individual is not sure whether
    what they see is a snake or a rope.
    \item $s_3$: The individual finds out that what
    they see is a rope.
\end{itemize}
In this example, we have
$\mathcal{S}=\{s_1,s_2,s_3\}$.

An epistemic state should not be confused with an
ontological rank. An ontological rank is associated
with an entity, whereas an epistemic state is
associated with an individual. Moreover, we do not
assume any ordering on the set of epistemic states.
For example, two individuals may have different
beliefs about an entity while neither of them knows
its actual ontological rank.

Recall that $\rho(x)$ denotes the ontological rank
of an entity $x$. An individual may attribute a
different ontological rank to $x$. Similar to the
hat notation used for estimation in statistics, we
use $\widehat{\rho}(s,x)$ to denote the ontological
rank attributed to $x$ by an individual in the
epistemic state $s$.

\begin{definition}[Attributed ontological rank function]
\label{def:attributed_rank_function}
Let $\mathcal{S}$, $\mathcal{X}$, and $\mathcal{R}_n$
denote the epistemic state space, the set of entities,
and the ontological hierarchy, respectively. We define
the \textit{attributed ontological rank function} as:
\begin{align}
    \widehat{\rho}: \mathcal{S} \times \mathcal{X}
    \longrightarrow \mathcal{R}_n,
    \label{eq:attributed_rank_function}
\end{align}
where $\widehat{\rho}(s,x)$ denotes the ontological
rank attributed to the entity $x$ by an individual
in the epistemic state $s$.
\end{definition}

For the time being, we assume that the individual
attributes a single ontological rank to every entity.
In the subsequent subsections, we will relax this
assumption to also consider uncertainty in determining
the ontological ranks.

\begin{example}[Attributed ontological rank of an
illusory snake]
\label{ex:attributed_rank_snake}
Let $x$ denote the illusory snake in
Example~\ref{ex:four_levels_reality}. As the snake
has apparent reality, its ontological rank is:
\begin{align*}
    \rho(x)=1.
\end{align*}
Consider the epistemic states $s_1$ and $s_3$
introduced earlier in this subsection. In the
epistemic state $s_1$, the individual thinks that
the snake has empirical reality. Hence, we have:
\begin{align*}
    \widehat{\rho}(s_1,x)=2.
\end{align*}
In the epistemic state $s_3$, the individual realizes
that the snake was merely an appearance. Therefore:
\begin{align*}
    \widehat{\rho}(s_3,x)=1.
\end{align*}
Consequently, we have:
\begin{align*}
    \widehat{\rho}(s_1,x) &\neq \rho(x),\\
    \widehat{\rho}(s_3,x) &= \rho(x).
\end{align*}
\end{example}

Comparing Eqs.~(\ref{eq:ontological_rank_function})
and~(\ref{eq:attributed_rank_function}), we have:
\begin{align*}
    \rho &: \mathcal{X} \longrightarrow \mathcal{R}_n,\\
    \widehat{\rho} &: \mathcal{S} \times \mathcal{X}
    \longrightarrow \mathcal{R}_n.
\end{align*}
As can be seen, the actual ontological rank of an
entity is independent of the epistemic state of the
individual, while its attributed ontological rank
may depend on the epistemic state. In this paper,
we assume that acquiring knowledge may change
$\widehat{\rho}(s,x)$ through a change in $s$,
while $\rho(x)$ remains unchanged.

\subsection{Ontological Error and Ignorance}
\label{sec:ontological_error}

If an individual correctly determines the ontological
rank of an entity $x$ in the epistemic state $s$, we
have $\widehat{\rho}(s,x)=\rho(x)$. Otherwise, the
individual either overestimates or underestimates the
ontological rank of $x$. We can use the difference
between the attributed and actual ontological ranks
to define the error in determining the ontological
rank of an entity.

\begin{definition}[Ontological error]
\label{def:ontological_error}
For every $s \in \mathcal{S}$ and $x \in \mathcal{X}$,
we define the \textit{ontological error} as:
\begin{align}
    \delta(s,x) := \widehat{\rho}(s,x)-\rho(x).
    \label{eq:ontological_error}
\end{align}
\end{definition}

As both $\rho(x)$ and $\widehat{\rho}(s,x)$ belong to
$\mathcal{R}_n$, we have:
\begin{align}
    \delta(s,x) \in \{-n,-n+1,\ldots,0,\ldots,n-1,n\}.
\end{align}
Depending on the sign of the ontological error, we
have three possible cases:
\begin{itemize}
    \item If $\delta(s,x)>0$, the individual
    \textit{overestimates} the ontological rank of $x$.
    \item If $\delta(s,x)<0$, the individual
    \textit{underestimates} the ontological rank of $x$.
    \item If $\delta(s,x)=0$, the individual correctly
    determines the ontological rank of $x$.
\end{itemize}

\begin{example}[Ontological error]
\label{ex:ontological_error}
Consider Example~\ref{ex:attributed_rank_snake}.
Before turning on the light, the individual thinks
that the snake has empirical reality. Hence, the
ontological error is:
\begin{align*}
    \delta(s_1,x)
    &= \widehat{\rho}(s_1,x)-\rho(x) = 2-1=1.
\end{align*}
After turning on the light, the individual realizes
that the snake was an appearance. Therefore:
\begin{align*}
    \delta(s_3,x)
    &= \widehat{\rho}(s_3,x)-\rho(x) = 1-1=0.
\end{align*}
As an example of underestimation, assume that someone
thinks that an actual rope is merely an illusion.
In this case, denoting the rope and the epistemic
state of the person by $r$ and $s$, respectively,
we have:
\begin{align*}
    \delta(s,r)
    &= \widehat{\rho}(s,r)-\rho(r)= 1-2=-1.
\end{align*}
\end{example}

\begin{definition}[Ontological ignorance]
\label{def:ontological_ignorance}
An individual in the epistemic state $s$ has
\textit{ontological ignorance} if the ontological
rank of at least one entity is incorrectly determined.
We denote ontological ignorance by $I(s)$ and
define it as:
\begin{align}
    I(s) \iff \exists x \in \mathcal{X}:
    \delta(s,x) \neq 0.
    \label{eq:ontological_ignorance}
\end{align}
\end{definition}

According to Definition~\ref{def:ontological_ignorance},
both overestimation and underestimation of ontological
ranks result in ontological ignorance. Moreover, the
absence of ontological ignorance can be expressed as:
\begin{align}
    \neg I(s) \iff
    \forall x \in \mathcal{X}:
    \widehat{\rho}(s,x)=\rho(x),
    \label{eq:absence_ontological_ignorance}
\end{align}
where $\forall$ denotes ``for every''.

Here, ontological ignorance refers to the error in
determining the ontological ranks of entities. As we
will see later, an individual may correctly determine
the ontological ranks of all entities and still have
ignorance about the true nature of the self.

Recall the rank-dependent existence predicate
introduced in
Definition~\ref{def:rank_dependent_existence}.
Similarly, we can define an existence predicate
according to the ontological rank attributed to an
entity by an individual.

\begin{definition}[Attributed existence predicate]
\label{def:attributed_existence}
For every $s \in \mathcal{S}$, $x \in \mathcal{X}$,
and $i \in \{1,\ldots,n\}$, we define the
\textit{attributed existence predicate} as:
\begin{align}
    \widehat{E}_i(s,x)
    \iff \widehat{\rho}(s,x) \geq i.
    \label{eq:attributed_existence}
\end{align}
\end{definition}

For example, consider the illusory snake $x$ in
Example~\ref{ex:attributed_rank_snake}. In the
epistemic state $s_1$, the individual believes that
the snake exists in empirical reality. However, there
is no actual snake in the room. Therefore, we have:
\begin{align*}
    \widehat{E}_2(s_1,x) \land \neg E_2(x).
\end{align*}
There is no logical contradiction in the above
expression because $\widehat{E}_2(s_1,x)$ and
$E_2(x)$ are two different predicates. A logical
contradiction would be $E_2(x) \land \neg E_2(x)$.

We now investigate the relationship between the
ontological error and the existence predicates.

\begin{proposition}[Characterization of ontological error]
\label{prop:characterization_ontological_error}
For every $s \in \mathcal{S}$ and $x \in \mathcal{X}$,
we have:
\begin{align}
    \delta(s,x)>0
    &\iff \exists i:
    \widehat{E}_i(s,x) \land \neg E_i(x),
    \label{eq:overestimation_logic}\\
    \delta(s,x)<0
    &\iff \exists i:
    E_i(x) \land \neg\widehat{E}_i(s,x),
    \label{eq:underestimation_logic}\\
    \delta(s,x)=0
    &\iff \forall i:
    \big(E_i(x) \iff \widehat{E}_i(s,x)\big),
    \label{eq:correct_estimation_logic}
\end{align}
where $i \in \{1,\ldots,n\}$.
\end{proposition}

\begin{proof}
According to Eq.~(\ref{eq:ontological_error}), we have:
\begin{align*}
    \delta(s,x)>0
    &\iff \widehat{\rho}(s,x)>\rho(x)\\
    &\iff \exists i:
    \rho(x)<i\leq\widehat{\rho}(s,x)\\
    &\iff \exists i:
    \widehat{E}_i(s,x)\land\neg E_i(x).
\end{align*}
The second equivalence holds because the ontological
ranks are integers. Similarly, we have:
\begin{align*}
    \delta(s,x)<0
    &\iff \widehat{\rho}(s,x)<\rho(x)\\
    &\iff \exists i:
    \widehat{\rho}(s,x)<i\leq\rho(x)\\
    &\iff \exists i:
    E_i(x)\land\neg\widehat{E}_i(s,x).
\end{align*}
Finally, $\delta(s,x)=0$ if and only if neither
overestimation nor underestimation occurs. Hence,
$E_i(x)$ and $\widehat{E}_i(s,x)$ have the same
truth value for every $i \in \{1,\ldots,n\}$.
\end{proof}

So far, we have used the sign of the ontological
error to distinguish overestimation from underestimation.
One may ask what the magnitude of this error represents.
The following theorem answers this question.

\begin{theorem}[Magnitude of ontological error]
\label{thm:magnitude_ontological_error}
The absolute value of the ontological error is equal
to the number of ontological ranks at which the actual
and attributed existence predicates have different
truth values, i.e.:
\begin{align}
    |\delta(s,x)| =
    \sum_{i=1}^{n}
    \mathbb{I}\big[
    \neg(E_i(x)\iff\widehat{E}_i(s,x))
    \big],
    \label{eq:magnitude_ontological_error}
\end{align}
where $\mathbb{I}[\cdot]$ denotes the indicator
function defined for a proposition $\varphi$ as:
\begin{align}
    \mathbb{I}[\varphi] :=
    \begin{cases}
        1, & \text{if } \varphi \text{ is true},\\
        0, & \text{if } \varphi \text{ is false}.
    \end{cases}
\end{align}
\end{theorem}

\begin{proof}
For simplicity of notation, let $k:=\rho(x)$ and
$\widehat{k}:=\widehat{\rho}(s,x)$.

Assume first that $\widehat{k}>k$. According to
Definitions~\ref{def:rank_dependent_existence}
and~\ref{def:attributed_existence}, the predicates
$E_i(x)$ and $\widehat{E}_i(s,x)$ have different
truth values if and only if:
\begin{align*}
    k < i \leq \widehat{k}.
\end{align*}
Therefore, the number of ranks at which the two
predicates have different truth values is:
\begin{align*}
    \widehat{k}-k
    = \widehat{\rho}(s,x)-\rho(x)
    = |\delta(s,x)|.
\end{align*}

Similarly, if $\widehat{k}<k$, the two predicates
have different truth values if and only if:
\begin{align*}
    \widehat{k}<i\leq k.
\end{align*}
In this case, the number of such ranks is:
\begin{align*}
    k-\widehat{k}=|\delta(s,x)|.
\end{align*}

Finally, if $\widehat{k}=k$, the two predicates have
the same truth value for every $i$ and both sides of
Eq.~(\ref{eq:magnitude_ontological_error}) are zero.
\end{proof}

\begin{example}[Magnitude of ontological error]
\label{ex:magnitude_ontological_error}
Assume that $n=3$, $\rho(x)=1$, and
$\widehat{\rho}(s,x)=3$. The actual and attributed
existence predicates are compared in
Table~\ref{table:magnitude_ontological_error}.
As can be seen, the predicates have different truth
values for $i=2$ and $i=3$. Hence, we have:
\begin{align*}
    |\delta(s,x)|=|3-1|=0+1+1=2.
\end{align*}
\end{example}

\begin{table}[!h]
    \centering
    \caption{Comparison of the actual and attributed
    existence predicates for $\rho(x)=1$ and
    $\widehat{\rho}(s,x)=3$.}
    \label{table:magnitude_ontological_error}
    \begin{tabular}{cccc}
        \hline
        $i$ & $E_i(x)$ & $\widehat{E}_i(s,x)$
        & Disagreement \\
        \hline
        1 & True  & True & 0 \\
        2 & False & True & 1 \\
        3 & False & True & 1 \\
        \hline
    \end{tabular}
\end{table}

As was explained in Section~\ref{sec:ontological_ranks},
the ontological ranks are ordinal. According to
Theorem~\ref{thm:magnitude_ontological_error}, the
absolute difference between two ontological ranks
has a simple interpretation in terms of the number
of disagreements between the existence predicates.
Therefore, the magnitude of the ontological error
does not require assuming equal distances between
the levels of reality in a metaphysical sense.

\subsection{Logical Language and Truth Valuation}
\label{sec:logical_language}

So far, we have used logical propositions such as
$E_i(x)$ and $\neg E_i(x)$. We can also combine
several propositions to construct more complicated
propositions. For example, consider the following
proposition:
\begin{align*}
    E_2(x) \land \neg E_3(x).
\end{align*}
In the four-rank hierarchy, this proposition states
that $x$ has empirical reality but does not have
ultimate reality.

In mathematical logic, we distinguish between
\textit{syntax} and \textit{semantics}. Syntax specifies
how we can construct a logical formula, while semantics
specifies under what conditions the formula is true
or false.

\subsubsection{Syntax}
\label{sec:syntax}

A proposition which is not constructed by combining
other propositions using logical connectives is
called an \textit{atomic proposition}. For example,
$E_i(x)$ is an atomic proposition, while
$E_2(x) \land \neg E_3(x)$ is a
\textit{compound proposition}.

We first consider a logical language whose atomic
propositions are the rank-dependent existence
predicates. We will extend this language later to
include other propositions such as ontological
dependence.

\begin{definition}[Ontological language]
\label{def:ontological_language}
Let $\mathcal{A}_{\rho}$ denote the set of atomic
propositions defined as:
\begin{align}
    \mathcal{A}_{\rho} :=
    \{E_i(x) \mid x \in \mathcal{X},
    \, i \in \{1,\ldots,n\}\}.
    \label{eq:atomic_propositions}
\end{align}
We define the \textit{ontological language}
$\mathcal{L}_{\rho}$ as the smallest set satisfying
the following conditions:
\begin{enumerate}
    \item Every atomic proposition belongs to the
    language, i.e.,
    $\mathcal{A}_{\rho} \subseteq \mathcal{L}_{\rho}$.
    \item If $\varphi \in \mathcal{L}_{\rho}$, then
    $\neg\varphi \in \mathcal{L}_{\rho}$.
    \item If $\varphi,\psi \in \mathcal{L}_{\rho}$,
    then $(\varphi \land \psi) \in \mathcal{L}_{\rho}$.
\end{enumerate}
\end{definition}

In the above definition, $\varphi$ and $\psi$ denote
arbitrary formulas in our logical language. The
second and third conditions allow us to construct
compound formulas from atomic propositions by
applying negation and conjunction as many times
as needed.

One may ask why we have only considered negation
and conjunction in Definition~\ref{def:ontological_language}.
The reason is that the other usual logical connectives
can be expressed in terms of these two connectives.
For example, for disjunction (or), implication, and
equivalence, respectively, we have:
\begin{align*}
    \varphi \lor \psi
    &:= \neg(\neg\varphi \land \neg\psi),\\
    \varphi \rightarrow \psi
    &:= \neg(\varphi \land \neg\psi),\\
    \varphi \leftrightarrow \psi
    &:= (\varphi \rightarrow \psi)
    \land (\psi \rightarrow \varphi).
\end{align*}

\subsubsection{Semantics}
\label{sec:semantics}

After constructing a logical formula, we would like
to determine whether it is true or false. For this
purpose, we use a function called a
\textit{truth valuation} which assigns a truth value
to every formula in the logical language. We use
$1$ and $0$ to represent true and false, respectively.

\begin{definition}[Ontological valuation]
\label{def:ontological_valuation}
Let $\rho$ be the ontological rank function. We
define the \textit{ontological valuation} as:
\begin{align}
    v: \mathcal{L}_{\rho} \longrightarrow \{0,1\},
    \label{eq:ontological_valuation}
\end{align}
where the truth value of an atomic proposition is:
\begin{align}
    v(E_i(x)) :=
    \mathbb{I}[\rho(x) \geq i].
    \label{eq:valuation_atomic}
\end{align}
For every $\varphi,\psi \in \mathcal{L}_{\rho}$,
the truth values of negation and conjunction are
defined as:
\begin{align}
    v(\neg\varphi)
    &:= 1-v(\varphi),
    \label{eq:valuation_negation}\\
    v(\varphi \land \psi)
    &:= v(\varphi)v(\psi).
    \label{eq:valuation_conjunction}
\end{align}
\end{definition}

As $v(\varphi)$ and $v(\psi)$ take values in
$\{0,1\}$, Eq.~(\ref{eq:valuation_conjunction})
is equal to one if and only if both $\varphi$ and
$\psi$ are true. Using
Eqs.~(\ref{eq:valuation_atomic}),
(\ref{eq:valuation_negation}), and
(\ref{eq:valuation_conjunction}), we can determine
the truth value of every formula in
$\mathcal{L}_{\rho}$.

\begin{example}[Truth valuation of a compound formula]
\label{ex:truth_valuation}
Consider the rope $r$ in
Example~\ref{ex:four_levels_reality}. Let $\varphi$
denote the proposition that the rope has empirical
reality but does not have ultimate reality, i.e.:
\begin{align*}
    \varphi := E_2(r) \land \neg E_3(r).
\end{align*}
As $\rho(r)=2$, according to
Eq.~(\ref{eq:valuation_atomic}), we have:
\begin{align*}
    v(E_2(r)) &= \mathbb{I}[2 \geq 2] = 1,\\
    v(E_3(r)) &= \mathbb{I}[2 \geq 3] = 0.
\end{align*}
Hence:
\begin{align*}
    v(\varphi)
    &= v(E_2(r) \land \neg E_3(r))\\
    &= v(E_2(r))\,v(\neg E_3(r))\\
    &= v(E_2(r))\big(1-v(E_3(r))\big)\\
    &= 1 \times (1-0) = 1.
\end{align*}
Therefore, the proposition $\varphi$ is true.
\end{example}

\subsubsection{Actual and Attributed Truth}
\label{sec:actual_attributed_truth}

Similar to the distinction between the actual and
attributed ontological ranks, we can distinguish
between the actual truth value of a proposition
and the truth value attributed to it by an
individual.

\begin{definition}[Attributed truth valuation]
\label{def:attributed_valuation}
For every epistemic state $s \in \mathcal{S}$,
we define the \textit{attributed truth valuation} as:
\begin{align}
    \widehat{v}_s:
    \mathcal{L}_{\rho} \longrightarrow \{0,1\},
    \label{eq:attributed_valuation}
\end{align}
where the attributed truth value of an atomic
proposition is:
\begin{align}
    \widehat{v}_s(E_i(x)) :=
    \mathbb{I}[\widehat{\rho}(s,x) \geq i].
    \label{eq:attributed_valuation_atomic}
\end{align}
The attributed truth values of negation and
conjunction are defined similarly as:
\begin{align}
    \widehat{v}_s(\neg\varphi)
    &:= 1-\widehat{v}_s(\varphi),\\
    \widehat{v}_s(\varphi \land \psi)
    &:= \widehat{v}_s(\varphi)\widehat{v}_s(\psi).
\end{align}
\end{definition}

For example, let $x$ denote the illusory snake and
$s_1$ denote the epistemic state of the individual
before turning on the light in
Example~\ref{ex:attributed_rank_snake}. Consider
the following proposition:
\begin{align*}
    \varphi := E_2(x).
\end{align*}
As $\rho(x)=1$ and $\widehat{\rho}(s_1,x)=2$, we
have:
\begin{align*}
    v(\varphi)
    &= \mathbb{I}[1 \geq 2] = 0,\\
    \widehat{v}_{s_1}(\varphi)
    &= \mathbb{I}[2 \geq 2] = 1.
\end{align*}
Therefore, the proposition that the snake has
empirical reality is false although the individual
believes it to be true.

Comparing Definitions~\ref{def:ontological_valuation}
and~\ref{def:attributed_valuation}, we see that the
same rules of classical logic are used for evaluating
compound formulas. The difference is in the evaluation
of atomic propositions where we use $\rho(x)$ and
$\widehat{\rho}(s,x)$ for the actual and attributed
truth valuations, respectively.

\subsection{Logical Characterization of Ontological Ignorance}
\label{sec:logical_characterization_ignorance}

According to Eq.~(\ref{eq:absence_ontological_ignorance}),
an individual has no ontological ignorance if the
attributed and actual ontological ranks are equal for
every entity. An interesting question is whether
correctly determining the ontological ranks of all
entities guarantees that the individual also correctly
determines the truth values of all compound formulas
in $\mathcal{L}_{\rho}$. We answer this question
in the following theorem.

\begin{theorem}[Equivalence of ontological and logical
correctness]
\label{thm:ontological_logical_correctness}
For every epistemic state $s \in \mathcal{S}$, the
following two statements are equivalent:
\begin{enumerate}
    \item The attributed and actual ontological ranks
    are equal for every entity, i.e.:
    \begin{align}
        \widehat{\rho}(s,x)=\rho(x),
        \qquad \forall x \in \mathcal{X}.
        \label{eq:ontological_correctness}
    \end{align}
    \item The attributed and actual truth values are
    equal for every formula in $\mathcal{L}_{\rho}$,
    i.e.:
    \begin{align}
        \widehat{v}_s(\varphi)=v(\varphi),
        \qquad \forall \varphi \in \mathcal{L}_{\rho}.
        \label{eq:logical_correctness}
    \end{align}
\end{enumerate}
\end{theorem}

For proving this theorem, we use \textit{structural
induction}. In mathematical induction, we usually
prove that a statement holds for a natural number,
e.g., $n=1$, and then show that if it holds for $n$,
it also holds for $n+1$. In structural induction, we
perform induction on the structure of a mathematical
object. In our case, this object is a logical formula.

Recall from Definition~\ref{def:ontological_language}
that every formula in $\mathcal{L}_{\rho}$ is either
an atomic proposition or is constructed from other
formulas using negation and conjunction. Therefore,
it suffices to first prove the statement for atomic
propositions and then show that the statement is
preserved under negation and conjunction.

\begin{proof}
We first show that Eq.~(\ref{eq:ontological_correctness})
implies Eq.~(\ref{eq:logical_correctness}) and then
prove its converse.

\textit{First direction ($\implies$):}
Assume that $\widehat{\rho}(s,x)=\rho(x)$ for every
$x \in \mathcal{X}$. We use structural induction on
$\varphi$.

\textit{Base case:}
Let $\varphi=E_i(x)$ be an atomic proposition.
According to Eqs.~(\ref{eq:valuation_atomic}) and
(\ref{eq:attributed_valuation_atomic}), we have:
\begin{align*}
    \widehat{v}_s(\varphi)
    &= \widehat{v}_s(E_i(x))
    = \mathbb{I}[\widehat{\rho}(s,x) \geq i]
    = \mathbb{I}[\rho(x) \geq i]
    = v(E_i(x))
    = v(\varphi).
\end{align*}
Hence, Eq.~(\ref{eq:logical_correctness}) holds for
all atomic propositions.

\textit{Induction step for negation:}
Assume that the statement holds for a formula
$\psi \in \mathcal{L}_{\rho}$, i.e.,
$\widehat{v}_s(\psi)=v(\psi)$. Let
$\varphi=\neg\psi$. We have:
\begin{align*}
    \widehat{v}_s(\varphi)
    &= \widehat{v}_s(\neg\psi)
    = 1-\widehat{v}_s(\psi)
    = 1-v(\psi)
    = v(\neg\psi)
    = v(\varphi).
\end{align*}

\textit{Induction step for conjunction:}
Assume that the statement holds for two formulas
$\psi_1,\psi_2 \in \mathcal{L}_{\rho}$, i.e.:
\begin{align*}
    \widehat{v}_s(\psi_1) &= v(\psi_1),\\
    \widehat{v}_s(\psi_2) &= v(\psi_2).
\end{align*}
Let $\varphi=\psi_1 \land \psi_2$. Hence:
\begin{align*}
    \widehat{v}_s(\varphi)
    &= \widehat{v}_s(\psi_1 \land \psi_2)
    = \widehat{v}_s(\psi_1)\widehat{v}_s(\psi_2)
    = v(\psi_1)v(\psi_2)
    = v(\psi_1 \land \psi_2)
    = v(\varphi).
\end{align*}
Therefore, by structural induction,
Eq.~(\ref{eq:logical_correctness}) holds for every
formula $\varphi \in \mathcal{L}_{\rho}$.

\textit{Second direction ($\impliedby$):}
Assume that $\widehat{v}_s(\varphi)=v(\varphi)$ for
every $\varphi \in \mathcal{L}_{\rho}$. As every
atomic proposition also belongs to $\mathcal{L}_{\rho}$,
we have:
\begin{align*}
    \widehat{v}_s(E_i(x)) = v(E_i(x)),
\end{align*}
for every $x \in \mathcal{X}$ and
$i \in \{1,\ldots,n\}$. Hence:
\begin{align*}
    \widehat{E}_i(s,x) \iff E_i(x).
\end{align*}
According to
Proposition~\ref{prop:characterization_ontological_error},
we obtain:
\begin{align*}
    \delta(s,x)=0, \qquad \forall x \in \mathcal{X}.
\end{align*}
Using Definition~\ref{def:ontological_error}, we have:
\begin{align*}
    \widehat{\rho}(s,x)=\rho(x),
    \qquad \forall x \in \mathcal{X}.
\end{align*}
This completes the proof.
\end{proof}

\begin{corollary}[Logical characterization of ontological
ignorance]
\label{corollary:logical_characterization_ignorance}
An individual has ontological ignorance if and only if
there exists at least one formula in $\mathcal{L}_{\rho}$
whose attributed truth value is different from its
actual truth value, i.e.:
\begin{align}
    I(s) \iff \exists \varphi \in \mathcal{L}_{\rho}:
    \widehat{v}_s(\varphi) \neq v(\varphi).
    \label{eq:logical_characterization_ignorance}
\end{align}
\end{corollary}

\begin{proof}
According to Eq.~(\ref{eq:absence_ontological_ignorance})
and Theorem~\ref{thm:ontological_logical_correctness},
we have:
\begin{align*}
    \neg I(s)
    &\iff \forall x \in \mathcal{X}:
    \widehat{\rho}(s,x)=\rho(x)\\
    &\iff \forall \varphi \in \mathcal{L}_{\rho}:
    \widehat{v}_s(\varphi)=v(\varphi).
\end{align*}
Negating both sides and using the fact that the
negation of a universal quantifier is an existential
quantifier, we obtain
Eq.~(\ref{eq:logical_characterization_ignorance}).
\end{proof}

An advantage of
Corollary~\ref{corollary:logical_characterization_ignorance}
is that it provides two equivalent ways of determining
ontological ignorance. We can either compare the
attributed and actual ontological ranks of entities
or compare the attributed and actual truth values of
logical formulas.

Theorem~\ref{thm:ontological_logical_correctness} is
restricted to the language $\mathcal{L}_{\rho}$ whose
atomic propositions are the rank-dependent existence
predicates. As we will see later, correctly determining
the ontological ranks of all entities does not
necessarily imply correct knowledge of their ontological
dependence or the true nature of the self.

\subsection{Possible Ontologies and Epistemic Uncertainty}
\label{sec:possible_ontologies}

Recall the attributed ontological rank function
introduced in Definition~\ref{def:attributed_rank_function}.
For every epistemic state $s$ and entity $x$, this
function assigns a single ontological rank to $x$.
However, an individual may not be certain about the
ontological rank of an entity.

For example, consider the epistemic state $s_2$ in
Section~\ref{sec:epistemic_states}, where the individual
is not sure whether what they see is a snake or a
rope. Denoting the perceived snake by $x$, the
individual may consider two possibilities. The snake
may merely be an appearance or it may be an actual
snake. Hence, the possible ontological ranks of $x$
are one and two. We cannot represent this uncertainty
using the attributed ontological rank function
$\widehat{\rho}$ as it assigns only one value to
$\widehat{\rho}(s_2,x)$.

In the following, we generalize our previous
representation of epistemic states to also take
uncertainty into account.

\subsubsection{Possible Ontologies}
\label{sec:possible_ontology_definition}

So far, we have described the ontology using the
ontological rank function $\rho$ and the ontological
dependence relation $D$. An individual may have an
incorrect understanding of either the ontological
ranks of entities or their dependence on one another.
Therefore, we consider different possible assignments
of both ontological ranks and dependence relations.

\begin{definition}[Possible ontology]
\label{def:possible_ontology}
Given the set of entities $\mathcal{X}$ and the
ontological hierarchy $\mathcal{R}_n$, we define a
\textit{possible ontology} as an ordered pair:
\begin{align}
    \omega := (f,d),
    \label{eq:possible_ontology}
\end{align}
where $f$ is a possible ontological rank function
and $d$ is a possible ontological dependence relation,
i.e.:
\begin{align*}
    f &: \mathcal{X} \longrightarrow \mathcal{R}_n,\\
    d &\subseteq \mathcal{X} \times \mathcal{X}.
\end{align*}
\end{definition}

We denote the set of all possible ontologies by
$\Omega$. Hence:
\begin{align}
    \Omega :=
    \mathcal{R}_n^{\mathcal{X}} \times
    2^{\mathcal{X}\times\mathcal{X}},
    \label{eq:space_possible_ontologies}
\end{align}
where $\mathcal{R}_n^{\mathcal{X}}$ denotes the set
of all functions from $\mathcal{X}$ to $\mathcal{R}_n$
and $2^{\mathcal{X}\times\mathcal{X}}$ denotes the
power set of $\mathcal{X}\times\mathcal{X}$. The power
set of a set is the set of all its subsets. As a
binary relation on $\mathcal{X}$ is a subset of
$\mathcal{X}\times\mathcal{X}$, the set
$2^{\mathcal{X}\times\mathcal{X}}$ includes all
possible binary relations on $\mathcal{X}$.

The actual ontology is a particular member of
$\Omega$ which we denote by $\omega_*$, i.e.:
\begin{align}
    \omega_* := (\rho,D) \in \Omega.
    \label{eq:actual_ontology}
\end{align}

Although the actual ontology satisfies the axioms
introduced in Section~\ref{sec:ontological_dependence},
we do not require every possible ontology to satisfy
these axioms. The reason is that an individual may
have an incorrect understanding of reality. For
example, an individual may think that an entity with
empirical reality is ontologically independent, which
contradicts Axiom~\ref{axiom:existence_ground}. We
should be able to represent such a misunderstanding
in our mathematical framework.

\subsubsection{Truth Valuation in a Possible Ontology}
\label{sec:valuation_possible_ontology}

As a possible ontology includes both an ontological
rank function and a dependence relation, we extend
the logical language introduced in
Definition~\ref{def:ontological_language} by including
the ontological dependence predicates.

\begin{definition}[Extended ontological language]
\label{def:extended_ontological_language}
Let $\mathcal{A}_{\rho,D}$ denote the set of atomic
propositions defined as:
\begin{align}
    \mathcal{A}_{\rho,D}
    := \mathcal{A}_{\rho} \cup
    \{D(x,y) \mid x,y \in \mathcal{X}\}.
    \label{eq:extended_atomic_propositions}
\end{align}
We define $\mathcal{L}_{\rho,D}$ as the smallest
set containing $\mathcal{A}_{\rho,D}$ and closed
under negation and conjunction.
\end{definition}

By being closed under negation and conjunction, we
mean that applying these logical connectives to
formulas in the language results in formulas which
also belong to the language. As the extended language
includes all the atomic propositions of the previous
language, we have:
\begin{align*}
    \mathcal{L}_{\rho} \subseteq \mathcal{L}_{\rho,D}.
\end{align*}

Every possible ontology $\omega \in \Omega$ determines
a truth valuation for the formulas in
$\mathcal{L}_{\rho,D}$.

\begin{definition}[Truth valuation in a possible ontology]
\label{def:valuation_possible_ontology}
For a possible ontology $\omega=(f,d)$, we define
the truth valuation as:
\begin{align}
    v_{\omega}: \mathcal{L}_{\rho,D}
    \longrightarrow \{0,1\},
    \label{eq:valuation_possible_ontology}
\end{align}
where the truth values of the atomic propositions
are:
\begin{align}
    v_{\omega}(E_i(x))
    &:= \mathbb{I}[f(x) \geq i],
    \label{eq:possible_valuation_existence}\\
    v_{\omega}(D(x,y))
    &:= \mathbb{I}[(x,y) \in d].
    \label{eq:possible_valuation_dependence}
\end{align}
The truth values of compound formulas are obtained
similarly to Eqs.~(\ref{eq:valuation_negation}) and
(\ref{eq:valuation_conjunction}).
\end{definition}

The actual truth value of a formula $\varphi$ is
its truth value in the actual ontology, i.e.:
\begin{align}
    v(\varphi)=v_{\omega_*}(\varphi).
    \label{eq:actual_truth_valuation}
\end{align}
Here, we have extended the domain of the valuation
$v$ from $\mathcal{L}_{\rho}$ to
$\mathcal{L}_{\rho,D}$.

\subsubsection{Epistemic Possibility Sets}
\label{sec:epistemic_possibility_sets}

An individual may consider several ontologies to
be possible according to their current knowledge
and beliefs. Moreover, the ontologies which the
individual considers possible may change after
acquiring new information.

\begin{definition}[Epistemic possibility set]
\label{def:epistemic_possibility_set}
Let $\mathcal{S}$ and $\Omega$ denote the epistemic
state space and the set of possible ontologies,
respectively. We define the following mapping:
\begin{align}
    \mathcal{P}: \mathcal{S}
    \longrightarrow 2^{\Omega}\setminus\{\varnothing\},
    \label{eq:epistemic_possibility_mapping}
\end{align}
where $\mathcal{P}(s)$ is the set of all ontologies
which an individual in the epistemic state $s$
considers possible. We refer to $\mathcal{P}(s)$
as the \textit{epistemic possibility set}.
\end{definition}

According to Definition~\ref{def:epistemic_possibility_set},
for every $s \in \mathcal{S}$, we have:
\begin{align*}
    \varnothing \neq \mathcal{P}(s) \subseteq \Omega.
\end{align*}
The actual ontology $\omega_*$ does not necessarily
belong to $\mathcal{P}(s)$ as an individual may be
certain about something which is wrong.

\begin{example}[Epistemic uncertainty]
\label{ex:epistemic_uncertainty}
Consider the three epistemic states $s_1$, $s_2$,
and $s_3$ introduced in
Section~\ref{sec:epistemic_states}. Let $x$, $r$,
and $b$ denote the perceived snake, the rope, and
an ultimate reality, respectively. Let $n=3$ and
$\mathcal{X}=\{x,r,b\}$. Consider the following
two possible ontologies:
\begin{align*}
    \omega_1 &= (f_1,d_1),\\
    \omega_2 &= (f_2,d_2),
\end{align*}
where:
\begin{align*}
    f_1(x)&=1, \quad f_1(r)=2, \quad f_1(b)=3,\\
    f_2(x)&=2, \quad f_2(r)=0, \quad f_2(b)=3,
\end{align*}
and:
\begin{align*}
    d_1 &= \{(x,r),(r,b),(x,b)\},\\
    d_2 &= \{(x,b)\}.
\end{align*}
In the first ontology, there is a rope which is
mistakenly seen as a snake. In the second ontology,
there is an actual snake and there is no rope.

Assume that $\omega_1$ is the actual ontology in
this example, i.e., $\omega_*=\omega_1$. 
The epistemic possibility
sets corresponding to the three epistemic states
can be represented as:
\begin{align}
    \mathcal{P}(s_1)&=\{\omega_2\}, \nonumber\\
    \mathcal{P}(s_2)&=\{\omega_1,\omega_2\}, \nonumber\\
    \mathcal{P}(s_3)&=\{\omega_1\}.
    \label{eq:example_epistemic_possibilities}
\end{align}

In the epistemic state $s_1$, the individual is
certain that there is a snake. In the epistemic
state $s_2$, the individual is uncertain whether
there is a snake or a rope. Finally, in the epistemic
state $s_3$, the individual realizes that there is
a rope rather than a snake.
\end{example}

The above example also shows that certainty does
not necessarily imply correctness. In both $s_1$
and $s_3$, the individual considers only one ontology
to be possible. However, only in $s_3$ is that
ontology the actual ontology.

For an entity $x$, the set of possible ontological
ranks according to an individual in the epistemic
state $s$ can be obtained as:
\begin{align}
    \widehat{\mathcal{R}}(s,x)
    := \{f(x) \mid (f,d) \in \mathcal{P}(s)\}.
    \label{eq:possible_ontological_ranks}
\end{align}
For example, according to
Example~\ref{ex:epistemic_uncertainty}, we have:
\begin{align*}
    \widehat{\mathcal{R}}(s_1,x)&=\{2\},\\
    \widehat{\mathcal{R}}(s_2,x)&=\{1,2\},\\
    \widehat{\mathcal{R}}(s_3,x)&=\{1\}.
\end{align*}

If all the ontologies in $\mathcal{P}(s)$ assign
the same ontological rank to $x$, the set
$\widehat{\mathcal{R}}(s,x)$ has only one element.
In this case, we can recover the attributed
ontological rank introduced in
Definition~\ref{def:attributed_rank_function} as:
\begin{align}
    \widehat{\rho}(s,x)=k
    \iff \widehat{\mathcal{R}}(s,x)=\{k\}.
    \label{eq:recover_attributed_rank}
\end{align}

Hence, our previous representation using the
attributed ontological rank function is a special
case of the representation using epistemic
possibility sets, where the individual is certain
about the ontological rank of every entity.

\subsection{Modes of Cognition and the Knowledge Operator}
\label{sec:modes_cognition}

Consider again the example of someone who mistakenly
sees a rope as a snake in a dark room. Assume that
a friend tells the person that it is a rope and
the person believes their friend. After turning on
the light, the person sees that it is indeed a rope.
The person believes that it is a rope both before
and after turning on the light. However, there is
a difference between how this belief is obtained
in these two cases.

Similarly, an individual may study Advaita Ved\={a}nta
and intellectually accept that Brahman is the ultimate
reality without having realized it \cite[Section~4.3]{sep-shankara}. Therefore, in
addition to what an individual knows or believes,
we would also like to distinguish how a proposition
is accepted or established by the individual.

\subsubsection{Modes of Cognition}
\label{sec:cognition_modes}

In this paper, we use the term \textit{cognition}
to include both the acceptance of a proposition
and the direct realization of its truth. We consider
two modes of cognition denoted by $\ell$, where
$\ell \in \{0,1\}$:
\begin{itemize}
    \item $\ell=0$ corresponds to \textit{conceptual
    acceptance}. An individual accepts a proposition
    which may or may not be true.
    \item $\ell=1$ corresponds to \textit{direct
    realization}. An individual directly establishes
    the truth of a proposition.
\end{itemize}

The cognition mode $\ell$ is different from the
ontological rank $i$. The ontological rank specifies
the level of reality of an entity, while the
cognition mode specifies how an individual accepts
or establishes a proposition about that entity.

Moreover, the attributed ontological rank
$\widehat{\rho}(s,x)$ specifies what ontological
rank an individual attributes to $x$. It does not
specify how the individual has obtained this
understanding. For example, in the rope and snake
example, the individual may attribute the correct
ontological rank to the rope both before and after
turning on the light, although the modes of
cognition are different.

\begin{definition}[Mode-dependent epistemic
possibility sets]
\label{def:mode_possibility_sets}
For every cognition mode $\ell \in \{0,1\}$, we
define the following mapping:
\begin{align}
    \mathcal{P}_{\ell}: \mathcal{S}
    \longrightarrow 2^{\Omega}\setminus\{\varnothing\},
    \label{eq:mode_possibility_mapping}
\end{align}
where $\mathcal{P}_{\ell}(s)$ denotes the epistemic
possibility set corresponding to the cognition
mode $\ell$ in the epistemic state $s$.
\end{definition}

The set $\mathcal{P}_0(s)$ includes all the ontologies
compatible with what the individual conceptually
accepts, while $\mathcal{P}_1(s)$ includes all the
ontologies compatible with what the individual has
directly established. The epistemic possibility set
$\mathcal{P}(s)$ introduced in
Definition~\ref{def:epistemic_possibility_set}
corresponds to $\mathcal{P}_0(s)$.

We consider the following two assumptions for the
relationship between these possibility sets and the
actual ontology.

\begin{axiom}[Reliability of direct realization]
\label{axiom:reliability_realization}
For every epistemic state $s \in \mathcal{S}$, the
actual ontology belongs to the epistemic possibility
set corresponding to direct realization, i.e.:
\begin{align}
    \omega_* \in \mathcal{P}_1(s).
    \label{eq:reliability_realization}
\end{align}
\end{axiom}

The reason for the above assumption is that if an
individual has genuinely established the truth of
a proposition, the actual ontology should be
compatible with that proposition. However, we do
not necessarily have $\omega_* \in \mathcal{P}_0(s)$
as the individual may conceptually accept a false
proposition.

\begin{axiom}[Inclusion of epistemic possibility sets]
\label{axiom:inclusion_possibility_sets}
For every epistemic state $s \in \mathcal{S}$,
we assume that:
\begin{align}
    \mathcal{P}_0(s) \subseteq \mathcal{P}_1(s).
    \label{eq:inclusion_possibility_sets}
\end{align}
\end{axiom}

At first, one may expect the direction of inclusion
in Eq.~(\ref{eq:inclusion_possibility_sets}) to be
the other way around. To see why we have considered
this direction, assume that an individual accepts
a proposition without having directly established
it. By accepting this proposition, the individual
rules out the ontologies in which the proposition
is false. However, these ontologies may still be
compatible with what the individual has directly
established. Hence, the set $\mathcal{P}_0(s)$
may be smaller than $\mathcal{P}_1(s)$.

The above axiom also assumes that the individual
conceptually accepts whatever they have directly
established. We will prove this property in
Section~\ref{sec:properties_cognition}.

\subsubsection{Knowledge Operator}
\label{sec:knowledge_operator}

We now introduce an operator for representing the
cognition of an individual about a proposition.
We use a single operator with a parameter specifying
the mode of cognition.

\begin{definition}[Knowledge operator]
\label{def:knowledge_operator}
Let $\varphi \in \mathcal{L}_{\rho,D}$ be a logical
formula, $s \in \mathcal{S}$ be an epistemic state,
and $\ell \in \{0,1\}$ be a cognition mode. We
define the \textit{knowledge operator} $K$ as:
\begin{align}
    s \models K(\varphi;\ell)
    \iff
    \forall \omega \in \mathcal{P}_{\ell}(s):
    v_{\omega}(\varphi)=1.
    \label{eq:knowledge_operator}
\end{align}
\end{definition}

The symbol $\models$ denotes satisfaction. For
example, $s \models K(\varphi;\ell)$ means that
$K(\varphi;\ell)$ holds in the epistemic state $s$.
Similarly, $s \not\models K(\varphi;\ell)$ means
that $K(\varphi;\ell)$ does not hold in $s$.

According to Definition~\ref{def:knowledge_operator},
an individual accepts or realizes a proposition
at cognition mode $\ell$ if and only if the
proposition is true in all the ontologies belonging
to $\mathcal{P}_{\ell}(s)$. Particularly, we have:
\begin{align*}
    s \models K(\varphi;0)
    &\iff
    \forall \omega \in \mathcal{P}_0(s):
    v_{\omega}(\varphi)=1,\\
    s \models K(\varphi;1)
    &\iff
    \forall \omega \in \mathcal{P}_1(s):
    v_{\omega}(\varphi)=1.
\end{align*}

Although we use the term knowledge operator for
both modes of cognition, $K(\varphi;0)$ includes
beliefs which may be incorrect. We will investigate
the relationship between cognition and truth in
Section~\ref{sec:properties_cognition}.

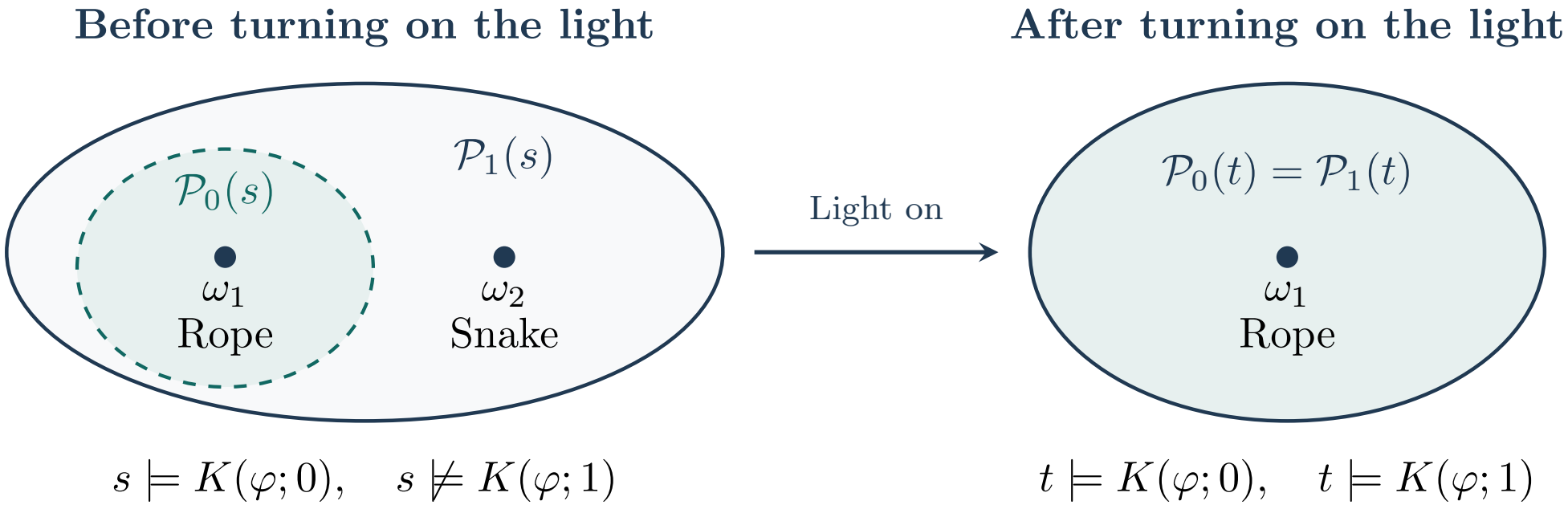
\begin{figure}[htbp]
\centering
\begingroup
\definecolor{epink}{HTML}{203952}
\definecolor{epteal}{HTML}{116862}
\begin{tikzpicture}[x=1cm,y=1cm,font=\small,
    direct/.style={draw=epink,line width=.85pt,fill=epink!3},
    accepted/.style={draw=epteal,line width=.8pt,fill=epteal!10,dashed},
    point/.style={circle,fill=epink,inner sep=1.8pt},
    heading/.style={font=\small\bfseries,text=epink}]
  \node[heading] at (-3.8,1.85) {Before turning on the light};
  \node[heading] at (3.8,1.85) {After turning on the light};
  \draw[direct] (-3.8,0) ellipse (2.95 and 1.39);
  \draw[accepted] (-4.95,-.13) ellipse (1.22 and .98);
  \node[point] at (-4.95,-.04) {};
  \node[above,text=epteal] at (-4.95,.18) {$\mathcal P_0(s)$};
  \node[below,align=center] at (-4.95,-.11) {$\omega_1$\\[-1pt]Rope};
  \node[text=epink] at (-2.65,.78) {$\mathcal P_1(s)$};
  \node[point] at (-2.65,-.04) {};
  \node[below,align=center] at (-2.65,-.11) {$\omega_2$\\[-1pt]Snake};
  \draw[->,>=stealth,epink,line width=1pt] (-.59,0) -- (1.42,0)
    node[midway,above=2pt,font=\scriptsize] {Light on};
  \draw[direct,fill=epteal!10] (3.8,0) ellipse (2.12 and 1.39);
  \node[text=epink] at (3.8,.65) {$\mathcal P_0(t)=\mathcal P_1(t)$};
  \node[point] at (3.8,-.04) {};
  \node[below,align=center] at (3.8,-.11) {$\omega_1$\\[-1pt]Rope};
  \node at (-3.8,-1.88) {$s\models K(\varphi;0),\quad s\not\models K(\varphi;1)$};
  \node at (3.8,-1.88) {$t\models K(\varphi;0),\quad t\models K(\varphi;1)$};
\end{tikzpicture}
\endgroup
\caption{Conceptual acceptance and direct realization of $\varphi=E_2(r)$.
The individual accepts that the object is a rope in both states.
Turning on the light rules out $\omega_2$ and leaves the actual
ontology $\omega_1$ unchanged.}
\label{fig:rope_and_snake}
\end{figure}

\begin{example}[Conceptual acceptance and direct
realization]
\label{ex:conceptual_direct_realization}
Consider the two possible ontologies $\omega_1$
and $\omega_2$ in
Example~\ref{ex:epistemic_uncertainty}, where
$\omega_*=\omega_1$. Recall that in $\omega_1$,
there is a rope which is mistakenly seen as a snake,
while in $\omega_2$, there is an actual snake.
Consider the following proposition:
\begin{align*}
    \varphi := E_2(r),
\end{align*}
where $r$ denotes the rope. Hence, we have:
\begin{align*}
    v_{\omega_1}(\varphi) &= 1, \quad
    v_{\omega_2}(\varphi) = 0.
\end{align*}

Let $s$ denote the epistemic state of the individual
after believing their friend that there is a rope,
but before turning on the light. We can represent
this epistemic state using the following possibility
sets:
\begin{align*}
    \mathcal{P}_0(s) &= \{\omega_1\}, \quad
    \mathcal{P}_1(s) = \{\omega_1,\omega_2\}.
\end{align*}
As $\varphi$ is true in every ontology belonging to
$\mathcal{P}_0(s)$, we have:
\begin{align*}
    s \models K(\varphi;0).
\end{align*}
However, as $v_{\omega_2}(\varphi)=0$ and
$\omega_2 \in \mathcal{P}_1(s)$, we have:
\begin{align*}
    s \not\models K(\varphi;1).
\end{align*}
Therefore, the individual conceptually accepts the
proposition without having directly established it.

Now, let $t$ denote the epistemic state of the
individual after turning on the light and seeing
the rope. In this case, we have:
\begin{align*}
    \mathcal{P}_0(t)=\mathcal{P}_1(t)=\{\omega_1\}.
\end{align*}
Consequently:
\begin{align*}
    t &\models K(\varphi;0), \quad
    t \models K(\varphi;1).
\end{align*}
In both epistemic states, the individual attributes
the same ontological rank to the rope, i.e.:
\begin{align*}
    \widehat{\rho}(s,r)
    =\widehat{\rho}(t,r)
    =\rho(r)=2.
\end{align*}
However, the individual has directly established
the empirical existence of the rope only in the
epistemic state $t$.

Figure~\ref{fig:rope_and_snake} illustrates
the epistemic possibility sets before and
after turning on the light.
As can be seen, before turning on the light,
we have:
\begin{align*}
    \mathcal{P}_0(s) \subsetneq \mathcal{P}_1(s),
\end{align*}
whereas after turning on the light, we have:
\begin{align*}
    \mathcal{P}_0(t) = \mathcal{P}_1(t).
\end{align*}
Although the actual ontology remains
unchanged, the individual eliminates the
possibility of the existence of an actual
snake upon turning on the light.
\end{example}

\subsubsection{Relationship Between Attributed Ontological
Ranks and Conceptual Acceptance}
\label{sec:attributed_rank_conceptual_acceptance}

We now investigate the relationship between the
attributed ontological rank function introduced in
Definition~\ref{def:attributed_rank_function} and
the knowledge operator introduced in
Definition~\ref{def:knowledge_operator}.

\begin{proposition}[Attributed existence and conceptual
acceptance]
\label{prop:attributed_existence_acceptance}
Let $x \in \mathcal{X}$ and $s \in \mathcal{S}$.
Assume that all the ontologies in $\mathcal{P}_0(s)$
assign the same ontological rank to $x$, i.e.:
\begin{align*}
    \widehat{\mathcal{R}}(s,x)
    =\{\widehat{\rho}(s,x)\}.
\end{align*}
Then, for every $i \in \{1,\ldots,n\}$, we have:
\begin{align}
    s \models K(E_i(x);0)
    \iff \widehat{E}_i(s,x).
    \label{eq:attributed_existence_acceptance}
\end{align}
\end{proposition}

\begin{proof}
According to Definition~\ref{def:knowledge_operator},
we have:
\begin{align*}
    &s \models K(E_i(x);0)\\
    &\iff \forall \omega \in \mathcal{P}_0(s):
    v_{\omega}(E_i(x))=1\\
    &\iff \forall (f,d) \in \mathcal{P}_0(s):
    f(x) \geq i\\
    &\iff \widehat{\rho}(s,x) \geq i\\
    &\iff \widehat{E}_i(s,x),
\end{align*}
where the third equivalence follows from the
assumption that all the ontologies in
$\mathcal{P}_0(s)$ assign the same rank to $x$.
The last equivalence follows from
Definition~\ref{def:attributed_existence}.
\end{proof}

Using Proposition~\ref{prop:attributed_existence_acceptance},
we can recover the attributed ontological rank from
the knowledge operator when the individual is
\textit{certain} about the rank of $x$:
\begin{align}
    \widehat{\rho}(s,x)
    = \sum_{i=1}^{n}
    \mathbb{I}[s \models K(E_i(x);0)].
    \label{eq:recover_rank_knowledge}
\end{align}
For example, if an individual attributes empirical
reality to an entity $x$ in the four-rank hierarchy,
we have:
\begin{align*}
    s &\models K(E_1(x);0),\quad
    s \models K(E_2(x);0),\quad
    s \not\models K(E_3(x);0).
\end{align*}
Hence, according to Eq.~(\ref{eq:recover_rank_knowledge}),
we obtain:
\begin{align*}
    \widehat{\rho}(s,x)=1+1+0=2.
\end{align*}

\subsection{Mathematical Properties of Cognition}
\label{sec:properties_cognition}

In this section, we investigate some mathematical
properties of the knowledge operator introduced in
Definition~\ref{def:knowledge_operator}. We first
investigate whether knowing a proposition implies
that the proposition is true.

\subsubsection{Factivity of Cognition}
\label{sec:factivity_cognition}

In epistemic logic, a knowledge operator is called
\textit{factive} if knowing a proposition implies
the truth of that proposition. 
For example, if someone knows that there
is a rope in a room, there must actually
be a rope in the room.
However, if someone believes that there is a rope in the room,
there may or may not be a rope in the room.

\begin{definition}[Factivity]
\label{def:factivity}
The knowledge operator $K(\cdot;\ell)$ is factive
in an epistemic state $s$ if for every
$\varphi \in \mathcal{L}_{\rho,D}$, we have:
\begin{align}
    s \models K(\varphi;\ell)
    \implies v_{\omega_*}(\varphi)=1.
    \label{eq:factivity}
\end{align}
The knowledge operator is called factive if it is
factive in every epistemic state.
\end{definition}

\begin{proposition}[Factivity of the two modes of cognition]
\label{prop:factivity_modes}
The knowledge operator corresponding to direct
realization, i.e., $K(\cdot;1)$, is factive, while
the knowledge operator corresponding to conceptual
acceptance, i.e., $K(\cdot;0)$, is not necessarily
factive.
\end{proposition}

\begin{proof}
First, we prove the factivity of direct realization.
Assume that $s \models K(\varphi;1)$. According to
Definition~\ref{def:knowledge_operator}, we have:
\begin{align*}
    v_{\omega}(\varphi)=1,
    \qquad \forall \omega \in \mathcal{P}_1(s).
\end{align*}
According to Axiom~\ref{axiom:reliability_realization},
we have $\omega_* \in \mathcal{P}_1(s)$. Hence:
\begin{align*}
    v_{\omega_*}(\varphi)=1.
\end{align*}
Therefore, $K(\cdot;1)$ is factive.

For showing that $K(\cdot;0)$ is not necessarily
factive, we provide a counterexample. Consider
Example~\ref{ex:epistemic_uncertainty}, where the
actual ontology is $\omega_*=\omega_1$. Assume that:
\begin{align*}
    \mathcal{P}_0(s)&=\{\omega_2\},\\
    \mathcal{P}_1(s)&=\{\omega_1,\omega_2\}.
\end{align*}
Let $\varphi:=E_2(x)$, where $x$ denotes the
perceived snake. As $f_1(x)=1$ and $f_2(x)=2$, we
have:
\begin{align*}
    v_{\omega_1}(\varphi)
    &=\mathbb{I}[1 \geq 2]=0,\\
    v_{\omega_2}(\varphi)
    &=\mathbb{I}[2 \geq 2]=1.
\end{align*}
As $\omega_2$ is the only member of
$\mathcal{P}_0(s)$, we have:
\begin{align*}
    s \models K(\varphi;0).
\end{align*}
However, $v_{\omega_*}(\varphi)=0$. Therefore,
$K(\cdot;0)$ is not necessarily factive.
\end{proof}

\subsubsection{Inclusion and Consistency of Cognition}
\label{sec:inclusion_consistency_cognition}

Before investigating some other properties of the
knowledge operator, we define the logical validity
of a proposition in our framework.

\begin{definition}[Validity]
\label{def:validity}
A formula $\varphi \in \mathcal{L}_{\rho,D}$ is
called \textit{valid} if it is true in every possible
ontology. We denote the validity of $\varphi$ by
$\models\varphi$, i.e.:
\begin{align}
    \models\varphi
    \iff
    \forall\omega\in\Omega:
    v_{\omega}(\varphi)=1.
    \label{eq:validity}
\end{align}
\end{definition}

For example, for every $i \leq j$ where
$i,j \in \{1,\ldots,n\}$, the following implication
is valid:
\begin{align*}
    \models E_j(x)\rightarrow E_i(x).
\end{align*}
This is because, for any possible ontological rank
function $f$, if $f(x)\geq j$, we also have
$f(x)\geq i$.

\begin{proposition}[Properties of cognition]
\label{prop:properties_cognition}
For every $s \in \mathcal{S}$,
$\varphi,\psi \in \mathcal{L}_{\rho,D}$, and
$\ell \in \{0,1\}$, the following properties hold:
\begin{enumerate}
    \item \textit{Inclusion:} If an individual has
    directly realized a proposition, the individual
    also conceptually accepts it, i.e.:
    \begin{align}
        s \models K(\varphi;1)
        \implies s \models K(\varphi;0).
        \label{eq:cognition_inclusion}
    \end{align}

    \item \textit{Consistency:} An individual cannot
    simultaneously accept a proposition and its
    negation in the same mode of cognition, i.e.:
    \begin{align}
        s \models K(\varphi;\ell)
        \implies s \not\models K(\neg\varphi;\ell).
        \label{eq:cognition_consistency}
    \end{align}

    \item \textit{Preservation of logical implication:}
    If $\models\varphi\rightarrow\psi$, then:
    \begin{align}
        s \models K(\varphi;\ell)
        \implies s \models K(\psi;\ell).
        \label{eq:cognition_implication}
    \end{align}

    \item \textit{Distribution over conjunction:}
    \begin{align}
        &s \models K(\varphi\land\psi;\ell)
        \nonumber\\
        &\iff
        \big(s \models K(\varphi;\ell)\big)
        \land
        \big(s \models K(\psi;\ell)\big).
        \label{eq:cognition_conjunction}
    \end{align}
\end{enumerate}
\end{proposition}

\begin{proof}
We prove the four properties separately.

\textit{Inclusion:}
Assume that $s \models K(\varphi;1)$. Hence:
\begin{align*}
    v_{\omega}(\varphi)=1,
    \qquad \forall\omega\in\mathcal{P}_1(s).
\end{align*}
According to
Axiom~\ref{axiom:inclusion_possibility_sets},
$\mathcal{P}_0(s)\subseteq\mathcal{P}_1(s)$.
Therefore:
\begin{align*}
    v_{\omega}(\varphi)=1,
    \qquad \forall\omega\in\mathcal{P}_0(s),
\end{align*}
which results in $s \models K(\varphi;0)$.

\textit{Consistency:}
Assume, by contradiction, that both
$s \models K(\varphi;\ell)$ and
$s \models K(\neg\varphi;\ell)$ hold. As
$\mathcal{P}_{\ell}(s)\neq\varnothing$, we can
choose an ontology $\omega\in\mathcal{P}_{\ell}(s)$.
According to Definition~\ref{def:knowledge_operator},
we have:
\begin{align*}
    v_{\omega}(\varphi)&=1,\\
    v_{\omega}(\neg\varphi)&=1.
\end{align*}
On the other hand, according to the definition
of negation, we have:
\begin{align*}
    v_{\omega}(\neg\varphi)
    =1-v_{\omega}(\varphi)=1-1=0,
\end{align*}
which is a contradiction.

\textit{Preservation of logical implication:}
Assume that $s \models K(\varphi;\ell)$. Hence:
\begin{align*}
    v_{\omega}(\varphi)=1,
    \qquad \forall\omega\in\mathcal{P}_{\ell}(s).
\end{align*}
As $\models\varphi\rightarrow\psi$, in every
ontology in which $\varphi$ is true, $\psi$ is
also true. Therefore:
\begin{align*}
    v_{\omega}(\psi)=1,
    \qquad \forall\omega\in\mathcal{P}_{\ell}(s),
\end{align*}
which results in $s \models K(\psi;\ell)$.

\textit{Distribution over conjunction:}
According to Definition~\ref{def:knowledge_operator},
we have:
\begin{align*}
    &s \models K(\varphi\land\psi;\ell)\\
    &\iff \forall\omega\in\mathcal{P}_{\ell}(s):
    v_{\omega}(\varphi\land\psi)=1\\
    &\iff \forall\omega\in\mathcal{P}_{\ell}(s):
    \big(v_{\omega}(\varphi)=1
    \land v_{\omega}(\psi)=1\big)\\
    &\iff
    \big(\forall\omega\in\mathcal{P}_{\ell}(s):
    v_{\omega}(\varphi)=1\big)\\
    &\qquad \land
    \big(\forall\omega\in\mathcal{P}_{\ell}(s):
    v_{\omega}(\psi)=1\big)\\
    &\iff
    \big(s \models K(\varphi;\ell)\big)
    \land
    \big(s \models K(\psi;\ell)\big).
\end{align*}
This completes the proof.
\end{proof}

An interesting point is that consistency does not
imply factivity. For example, an individual may
mistakenly believe that there is a snake in a room
without simultaneously believing that there is no
snake in the room. In this case, the belief of the
individual is incorrect but consistent.

Moreover, the converse of
Eq.~(\ref{eq:cognition_inclusion}) does not hold
in general. As was shown in
Example~\ref{ex:conceptual_direct_realization},
an individual may conceptually accept a proposition
without having directly established it.

\subsubsection{Necessary and Sufficient Conditions
for Factivity}
\label{sec:necessary_sufficient_factivity}

In the proof of Proposition~\ref{prop:factivity_modes},
we used $\omega_*\in\mathcal{P}_1(s)$ to prove the
factivity of direct realization. Hence, the inclusion
of the actual ontology in the epistemic possibility
set is a sufficient condition for factivity. One
may ask whether it is also a necessary condition.
The following theorem answers this question for a
finite set of entities.

\begin{theorem}[Characterization of factivity]
\label{thm:characterization_factivity}
Let $\mathcal{X}$ be a finite nonempty set of entities.
For every epistemic state $s\in\mathcal{S}$ and
cognition mode $\ell\in\{0,1\}$, the knowledge
operator $K(\cdot;\ell)$ is factive in $s$ if and
only if:
\begin{align}
    \omega_*\in\mathcal{P}_{\ell}(s).
    \label{eq:characterization_factivity}
\end{align}
\end{theorem}

Before proving this theorem, we introduce a formula
which uniquely describes an ontology. For an atomic
proposition $p\in\mathcal{A}_{\rho,D}$ and an
ontology $\omega\in\Omega$, let:
\begin{align}
    p^{\omega}:=
    \begin{cases}
        p, & \text{if } v_{\omega}(p)=1,\\
        \neg p, & \text{if } v_{\omega}(p)=0.
    \end{cases}
    \label{eq:atomic_characteristic_formula}
\end{align}
We define the \textit{characteristic formula} of
$\omega$ as:
\begin{align}
    \chi_{\omega}:=
    \bigwedge_{p\in\mathcal{A}_{\rho,D}}p^{\omega},
    \label{eq:characteristic_formula}
\end{align}
where $\bigwedge$ denotes the conjunction of all
the indicated formulas. As $\mathcal{X}$ and the
set of ontological ranks are finite, the number of
atomic propositions is also finite. Hence,
$\chi_{\omega}$ is a formula in
$\mathcal{L}_{\rho,D}$.

For example, if the set of atomic propositions
consists of three propositions $p_1$, $p_2$, and
$p_3$, where $p_1$ and $p_3$ are true and $p_2$
is false in an ontology $\omega$, we have:
\begin{align*}
    \chi_{\omega}=p_1\land\neg p_2\land p_3.
\end{align*}

The characteristic formula specifies the truth
values of all the atomic propositions. As the truth
values of all the existence predicates uniquely
determine the ontological rank function and the
truth values of all the dependence predicates
uniquely determine the dependence relation, we have:
\begin{align}
    v_{\omega'}(\chi_{\omega})=1
    \iff \omega'=\omega.
    \label{eq:uniqueness_characteristic_formula}
\end{align}

\begin{proof}[Proof of
Theorem~\ref{thm:characterization_factivity}]
\textit{Sufficiency:}
Assume that $\omega_*\in\mathcal{P}_{\ell}(s)$.
If $s\models K(\varphi;\ell)$, we have:
\begin{align*}
    v_{\omega}(\varphi)=1,
    \qquad \forall\omega\in\mathcal{P}_{\ell}(s).
\end{align*}
As $\omega_*\in\mathcal{P}_{\ell}(s)$, we obtain
$v_{\omega_*}(\varphi)=1$. Hence, the knowledge
operator is factive in $s$.

\textit{Necessity:}
Assume that the knowledge operator is factive in
$s$. Assume, by contradiction, that:
\begin{align*}
    \omega_*\notin\mathcal{P}_{\ell}(s).
\end{align*}
Therefore, every ontology in $\mathcal{P}_{\ell}(s)$
is different from the actual ontology. According to
Eq.~(\ref{eq:uniqueness_characteristic_formula}),
we have:
\begin{align*}
    v_{\omega}(\chi_{\omega_*})=0,
    \qquad \forall\omega\in\mathcal{P}_{\ell}(s).
\end{align*}
Consequently:
\begin{align*}
    v_{\omega}(\neg\chi_{\omega_*})=1,
    \qquad \forall\omega\in\mathcal{P}_{\ell}(s).
\end{align*}
According to Definition~\ref{def:knowledge_operator},
we obtain:
\begin{align*}
    s\models K(\neg\chi_{\omega_*};\ell).
\end{align*}
As we have assumed that the knowledge operator is
factive, we should have:
\begin{align*}
    v_{\omega_*}(\neg\chi_{\omega_*})=1.
\end{align*}
However, by the definition of the characteristic
formula, we have:
\begin{align*}
    v_{\omega_*}(\neg\chi_{\omega_*})
    &=1-v_{\omega_*}(\chi_{\omega_*})\\
    &=1-1=0,
\end{align*}
which is a contradiction. Therefore,
$\omega_*\in\mathcal{P}_{\ell}(s)$.
\end{proof}

According to Theorem~\ref{thm:characterization_factivity},
for a finite set of entities, if an individual excludes
the actual ontology from their epistemic possibility
set, there exists at least one false proposition which
the individual accepts. Conversely, if the actual
ontology belongs to their epistemic possibility set,
every proposition accepted according to that
possibility set is true.

\section{Non-Duality and the Identity of the Self}
\label{sec:non_duality}

In Section~\ref{sec:ontological_dependence_independence},
we proved the existence of at least one ultimate reality.
However, as shown in
Example~\ref{ex:non_uniqueness_ultimate_reality},
the ontological axioms introduced so far do not guarantee
the uniqueness of ultimate reality.

In this section, we address two fundamental questions
inspired by Advaita Ved\={a}nta:
\begin{enumerate}
    \item Is the ultimate reality unique?
    \item Is the true Self (\={A}tman) of every individual
    identical to the ultimate reality (Brahman)?
\end{enumerate}
We introduce additional mathematical structures and axioms
motivated by Advaita Ved\={a}nta and investigate under
what conditions these two statements can be proved.

\subsection{Empirical Individual and the True Self}
\label{sec:empirical_individual_true_self}

As discussed in Section~\ref{sec:philosophical_foundations},
Advaita Ved\={a}nta distinguishes between the empirical
individual (\textit{J\={i}va}) and the true Self
(\textit{\={A}tman}) \cite{subramanian2023introduction,sep-shankara}.
For example, two individuals may have different bodies,
thoughts, memories, and experiences.
An important question is whether these differences
necessarily imply that their true Selves are different.

\begin{definition}[Empirical Individual]
\label{def:empirical_individual}
Let $n \geq 2$ and let $\mathcal{A}$ denote a nonempty
set of empirical individuals such that:
\begin{align}
    \varnothing \neq \mathcal{A}
    \subseteq \mathcal{X}_1 \setminus \mathcal{X}_n.
    \label{eq:empirical_individuals}
\end{align}
Every $a \in \mathcal{A}$ is called an
\textit{empirical individual}.
\end{definition}

According to Eq.~(\ref{eq:empirical_individuals}),
every empirical individual has a positive ontological
rank smaller than the ultimate ontological rank:
\begin{align*}
    \forall a \in \mathcal{A} \qquad
    0 < \rho(a) < n.
\end{align*}
Therefore, according to
Theorem~\ref{thm:independence_ultimate_reality},
every empirical individual is ontologically dependent:
\begin{align*}
    \forall a \in \mathcal{A} \qquad
    \neg J(a).
\end{align*}
For example, in the four-level hierarchy discussed in
Example~\ref{ex:four_levels_reality}, an empirical
individual belongs to the empirical level of reality,
i.e., $\rho(a)=2$.

\begin{definition}[True Self Function]
\label{def:true_self_function}
We define the \textit{true Self function} as:
\begin{align}
    \alpha: \mathcal{A} \longrightarrow \mathcal{X}_1,
    \label{eq:true_self_function}
\end{align}
where $\alpha(a)$ denotes the true Self (\={A}tman)
of the empirical individual $a \in \mathcal{A}$.
\end{definition}

The distinction between $a$ and $\alpha(a)$ allows us
to study the relationship between an individual and
their true nature mathematically.
At this stage, we have not imposed any condition on
the ontological rank of $\alpha(a)$ other than its
positivity. 
Moreover, we have not yet specified whether
different empirical individuals have the
same true Self or different true Selves.

\begin{example}
\label{ex:true_self_function}
Consider the following set of entities and empirical
individuals:
\begin{align*}
    \mathcal{X} &= \{a_1,a_2,b\}, \\
    \mathcal{A} &= \{a_1,a_2\},
\end{align*}
where $n=3$ and:
\begin{align*}
    \rho(a_1) = \rho(a_2) = 2, \qquad \rho(b)=3.
\end{align*}
Let the ontological dependence relation be:
\begin{align*}
    D = \{(a_1,b),(a_2,b)\}.
\end{align*}
In this example, $b$ is the unique ultimate reality
and both empirical individuals are ontologically
dependent upon it.

Consider the following two possible true Self functions:
\begin{align*}
    \alpha_1(a_1) &= b, &
    \alpha_1(a_2) &= b, \\
    \alpha_2(a_1) &= a_1, &
    \alpha_2(a_2) &= a_2.
\end{align*}
For the first function, the two empirical individuals
have the same true Self, which is identical to the
ultimate reality. 
For the second function, the true Self of
each individual is identical to the empirical
individual themselves.

Both functions satisfy
Definition~\ref{def:true_self_function} and are
compatible with the ontological axioms introduced so far.
\end{example}

Example~\ref{ex:true_self_function} shows that even
the uniqueness of ultimate reality does not, by itself,
imply the identity of \={A}tman and Brahman.
Therefore, we need additional conditions to establish
this identity.

\subsection{Limiting Qualifications}
\label{sec:limiting_qualifications}

Consider two empirical individuals $a_1$ and $a_2$.
One of the reasons that we can distinguish between
these two individuals is that each of them is associated
with a particular body and mind.
Moreover, their bodies are limited in space and time.
For example, the body of an individual occupies a
particular region of space and exists for a particular
period of time.

In Advaita Ved\={a}nta, the concept of a limiting
adjunct (\textit{Up\={a}dhi}) is used to explain
how the same underlying reality appears to be
different in different individuals \cite[Sections~3.3 and~3.4]{sep-shankara}.
Motivated by this concept, we introduce the following
definition.

\begin{definition}[Limiting Qualifications]
\label{def:limiting_qualifications}
Let $\mathcal{Q}$ denote a nonempty set of possible
limiting qualifications.
We define the \textit{limiting qualification function}
as:
\begin{align}
    L: \mathcal{X}_1 \longrightarrow 2^{\mathcal{Q}},
    \label{eq:limiting_qualification_function}
\end{align}
where $2^{\mathcal{Q}}$ denotes the power set of
$\mathcal{Q}$ and $L(x)$ is the set of limiting
qualifications of entity $x$.
\end{definition}

For example, a limiting qualification can be a
restriction to a particular region of space, a
particular period of time, or a particular body.

\begin{definition}[Unlimited Entity]
\label{def:unlimited_entity}
An entity $x \in \mathcal{X}_1$ is called
\textit{unlimited} if and only if:
\begin{align}
    L(x) = \varnothing.
    \label{eq:unlimited_entity}
\end{align}
Otherwise, it is called \textit{limited}.
\end{definition}

An unlimited entity is free from all the limiting
qualifications considered in $\mathcal{Q}$.
This does not necessarily mean that the entity
has no properties.

According to Advaita Ved\={a}nta, Brahman
is unlimited and the apparent limitations
of the true Self arise from its association
with limiting adjuncts
\cite{sep-shankara,menonAdvaita}.
Motivated by these philosophical concepts,
we introduce the following two axioms.
The first axiom relates ontological independence
to the absence of limiting qualifications.

\begin{axiom}[Absence of Limitations in Ontologically
Independent Entities]
\label{axiom:independence_unlimited}
Every ontologically independent entity is unlimited:
\begin{align}
    \forall x \in \mathcal{X}_1 \qquad
    J(x) \implies L(x) = \varnothing.
    \label{eq:independence_unlimited}
\end{align}
\end{axiom}

The motivation behind this axiom is that a limitation
is imposed by some condition upon which the entity
depends. For example, if an entity is confined to
a particular physical body, its confinement depends
upon that body.

According to
Theorem~\ref{thm:independence_ultimate_reality},
Eq.~(\ref{eq:independence_unlimited}) can equivalently
be written as:
\begin{align}
    \forall x \in \mathcal{X}_1 \qquad
    \rho(x) = n \implies L(x) = \varnothing.
    \label{eq:ultimate_reality_unlimited}
\end{align}
In other words, every ultimate reality is unlimited.

The second axiom concerns the true Self of an
empirical individual.

\begin{axiom}[Absence of Limitations in the True Self]
\label{axiom:true_self_unlimited}
The true Self of every empirical individual is
unlimited:
\begin{align}
    \forall a \in \mathcal{A} \qquad
    L(\alpha(a)) = \varnothing.
    \label{eq:true_self_unlimited}
\end{align}
\end{axiom}

The motivation behind this axiom is that the
limitations associated with the body and mind of
an empirical individual do not belong to their
true Self.

\begin{example}
\label{ex:limiting_qualifications}
Consider Example~\ref{ex:true_self_function} again.
Let $\mathcal{Q} = \{q_1,q_2\}$, where $q_1$ and
$q_2$ denote confinement to the bodies of $a_1$
and $a_2$, respectively.
Suppose that:
\begin{align*}
    L(a_1) &= \{q_1\}, \\
    L(a_2) &= \{q_2\}, \\
    L(b) &= \varnothing.
\end{align*}
For the true Self function $\alpha_1$, we have:
\begin{align*}
    L(\alpha_1(a_1))
    = L(\alpha_1(a_2))
    = L(b)
    = \varnothing.
\end{align*}
Therefore, $\alpha_1$ satisfies
Axiom~\ref{axiom:true_self_unlimited}.
However, for the true Self function $\alpha_2$,
we have:
\begin{align*}
    L(\alpha_2(a_1)) &= \{q_1\}, \\
    L(\alpha_2(a_2)) &= \{q_2\}.
\end{align*}
Hence, $\alpha_2$ violates
Axiom~\ref{axiom:true_self_unlimited}.
\end{example}

According to Eqs.~(\ref{eq:ultimate_reality_unlimited})
and (\ref{eq:true_self_unlimited}), both the ultimate
reality and the true Self of every empirical individual
are unlimited.
However, an important question still remains.
If two entities have no limiting qualifications,
can they be distinct entities?
We investigate this question in the following
subsection.

\subsection{Indiscernibility and Identity}
\label{sec:indiscernibility_identity}

Two entities may be different while having the same
limiting qualifications. For example, two individuals
may be subject to the same temporal limitation.
Therefore, having the same limiting qualifications
does not necessarily imply that two entities are
identical.

\begin{definition}[Indiscernibility with Respect to
Limiting Qualifications]
\label{def:indiscernibility}
Two entities $x,y \in \mathcal{X}_1$ are said to be
\textit{indiscernible with respect to limiting
qualifications}, denoted by $x \sim_L y$, if and
only if:
\begin{align}
    x \sim_L y
    \iff
    L(x) = L(y).
    \label{eq:indiscernibility}
\end{align}
\end{definition}

\begin{proposition}
\label{prop:indiscernibility_equivalence}
The relation $\sim_L$ is an equivalence relation
on $\mathcal{X}_1$.
\end{proposition}

\begin{proof}
We show that the relation $\sim_L$ satisfies the
following three properties:
\begin{itemize}
    \item \textit{Reflexivity:}
    For every $x \in \mathcal{X}_1$, we have
    $L(x)=L(x)$. Hence, $x \sim_L x$.

    \item \textit{Symmetry:}
    If $x \sim_L y$, then $L(x)=L(y)$.
    Therefore, $L(y)=L(x)$ and $y \sim_L x$.

    \item \textit{Transitivity:}
    If $x \sim_L y$ and $y \sim_L z$, then:
    \begin{align*}
        L(x) = L(y) = L(z).
    \end{align*}
    Hence, $x \sim_L z$.
\end{itemize}
Therefore, $\sim_L$ is an equivalence relation.
\end{proof}

According to Definition~\ref{def:indiscernibility},
we always have:
\begin{align*}
    x = y \implies x \sim_L y.
\end{align*}
However, the converse does not necessarily hold:
\begin{align*}
    x \sim_L y \centernot\implies x = y.
\end{align*}

Now, consider the special case where both entities
are unlimited. If $L(x)=L(y)=\varnothing$, there
is no limiting qualification by which we can
distinguish between $x$ and $y$.

In Advaita Ved\={a}nta, the apparent
multiplicity of individuals is explained
using limiting adjuncts
\cite[Section~3.3]{sep-shankara}.
Motivated by this observation, we assume
that the distinction between two entities
requires at least one of them to have
a limiting qualification.

\begin{axiom}[Distinction Requires Limitation]
\label{axiom:distinction_limitation}
For every $x,y \in \mathcal{X}_1$, if $x$ and $y$
are distinct, then at least one of them is limited:
\begin{align}
    x \neq y
    \implies
    L(x) \cup L(y) \neq \varnothing.
    \label{eq:distinction_limitation}
\end{align}
\end{axiom}

By taking the contrapositive of
Eq.~(\ref{eq:distinction_limitation}), we have:
\begin{align}
    L(x) = L(y) = \varnothing
    \implies
    x = y.
    \label{eq:identity_unlimited_entities}
\end{align}

\begin{remark}
Axiom~\ref{axiom:distinction_limitation} does not
require two entities with identical nonempty sets
of limiting qualifications to be identical.
For example, the following situation is allowed:
\begin{align*}
    x \neq y, \qquad L(x) = L(y) = \{q_1\}.
\end{align*}
The axiom only rules out the existence of two
distinct unlimited entities.
\end{remark}

\begin{remark}[Uniqueness of Unlimited Entities
and Ultimate Reality]
One may ask whether
Axiom~\ref{axiom:distinction_limitation}
implicitly assumes the uniqueness of ultimate
reality, which we intend to prove in the
following subsection.

It is important to distinguish between the
following two statements:
\begin{enumerate}
    \item There exists at most one unlimited entity.
    \item There exists exactly one entity with
    the highest ontological rank.
\end{enumerate}

Axiom~\ref{axiom:distinction_limitation}
is equivalent to the first statement.
However, the two statements are not logically
equivalent in the absence of additional
assumptions relating ontological ranks to
limiting qualifications.

For example, consider the ontology introduced
in Example~\ref{ex:non_uniqueness_ultimate_reality}, where $b_1$ and $b_2$ are two
distinct entities with the highest ontological
rank. Let $\mathcal{Q}=\{q_1,q_2,q_3\}$ and
suppose that:
\begin{align*}
    L(x_1) &= \{q_1\},\\
    L(x_2) &= \{q_2\},\\
    L(b_1) &= \varnothing,\\
    L(b_2) &= \{q_3\}.
\end{align*}
In this example,
Axiom~\ref{axiom:distinction_limitation}
is satisfied although there exist two
distinct ultimate realities.
However, Axiom~\ref{axiom:independence_unlimited}
is violated because $b_2$ is ontologically
independent but limited.

Conversely, if we replace $L(b_2)$ with the
empty set,
Axiom~\ref{axiom:independence_unlimited}
is satisfied while
Axiom~\ref{axiom:distinction_limitation}
is violated. There still exist two distinct
ultimate realities.

Therefore, neither of these two axioms,
together with the ontological axioms of
Section~\ref{sec:ontological_dependence_independence},
is sufficient by itself to establish
the uniqueness of ultimate reality.
As we will see in the following subsection,
their combination allows us to establish
this uniqueness.
\end{remark}

It is important to clarify that
Axiom~\ref{axiom:distinction_limitation} is a
philosophical assumption of our framework.
It cannot be deduced from the mathematical
definition of indiscernibility alone.

In the following subsections, we show how this
axiom, together with the previous axioms, allows
us to prove the uniqueness of ultimate reality
and the identity of \={A}tman and Brahman.

\subsection{Uniqueness of Ultimate Reality}
\label{sec:uniqueness_ultimate_reality}

We are now ready to address the first fundamental
question raised at the beginning of this section.
In Theorem~\ref{thm:existence_ultimate_reality},
we proved that there exists at least one ultimate
reality. In the following theorem, we prove that
there exists exactly one ultimate reality.

\begin{theorem}[Uniqueness of Ultimate Reality]
\label{thm:uniqueness_ultimate_reality}
There exists a unique entity $b \in \mathcal{X}$
whose ontological rank is $n$, i.e.:
\begin{align}
    \exists! \, b \in \mathcal{X}
    \qquad \rho(b) = n,
    \label{eq:uniqueness_ultimate_reality}
\end{align}
where $\exists!$ denotes unique existence.
Equivalently, we have:
\begin{align}
    |\mathcal{X}_n| = 1.
    \label{eq:cardinality_ultimate_reality}
\end{align}
\end{theorem}

\begin{proof}
According to
Theorem~\ref{thm:existence_ultimate_reality},
we have $\mathcal{X}_n \neq \varnothing$.
Therefore, it remains to prove the uniqueness
of ultimate reality.

Suppose, by contradiction, that there exist two
distinct ultimate realities $b_1,b_2 \in \mathcal{X}$
such that:
\begin{align*}
    \rho(b_1) = \rho(b_2) = n,
    \qquad b_1 \neq b_2.
\end{align*}
According to
Theorem~\ref{thm:independence_ultimate_reality},
both entities are ontologically independent:
\begin{align*}
    J(b_1) \land J(b_2).
\end{align*}
Therefore, according to
Axiom~\ref{axiom:independence_unlimited}, we have:
\begin{align*}
    L(b_1) = L(b_2) = \varnothing.
\end{align*}
On the other hand, as $b_1 \neq b_2$,
Axiom~\ref{axiom:distinction_limitation} implies:
\begin{align*}
    L(b_1) \cup L(b_2) \neq \varnothing.
\end{align*}
This contradicts the fact that both sets of limiting
qualifications are empty. Hence, $b_1=b_2$,
completing the proof.
\end{proof}

In the terminology of Advaita Ved\={a}nta, we refer
to the unique ultimate reality $b$ as
\textit{Brahman}.
Henceforth, we use $b$ to denote Brahman.

An immediate consequence of
Theorem~\ref{thm:uniqueness_ultimate_reality} is
the uniqueness of the ontologically independent
entity.

\begin{corollary}[Uniqueness of Ontological Independence]
\label{corollary:uniqueness_independence}
Brahman is the only ontologically independent entity:
\begin{align}
    \forall x \in \mathcal{X} \qquad
    J(x) \iff x=b.
    \label{eq:uniqueness_independence}
\end{align}
\end{corollary}

\begin{proof}
According to
Theorems~\ref{thm:independence_ultimate_reality}
and~\ref{thm:uniqueness_ultimate_reality}, we have:
\begin{align*}
    J(x)
    \iff \rho(x)=n
    \iff x=b.
\end{align*}
\end{proof}

We can now establish the ontological dependence
of every entity with a positive non-ultimate
ontological rank upon Brahman.

\begin{corollary}[Ontological Dependence upon Brahman]
\label{corollary:dependence_brahman}
For every $x \in \mathcal{X}$, we have:
\begin{align}
    D(x,b)
    \iff
    0 < \rho(x) < n.
    \label{eq:dependence_brahman}
\end{align}
\end{corollary}

\begin{proof}
We prove both directions of the equivalence.

$(\Rightarrow)$:
Suppose that $D(x,b)$.
According to Axiom~\ref{axiom:dependence_rank},
we have:
\begin{align*}
    0 < \rho(x) < \rho(b) = n.
\end{align*}

$(\Leftarrow)$:
Suppose that $0 < \rho(x) < n$.
According to Corollary~\ref{corollary:ultimate_ground},
there exists an entity $y \in \mathcal{X}_n$
such that $D(x,y)$.
However, according to
Theorem~\ref{thm:uniqueness_ultimate_reality},
we have $\mathcal{X}_n = \{b\}$.
Therefore, $y=b$ and, consequently, $D(x,b)$.
\end{proof}

According to Eq.~(\ref{eq:dependence_brahman}),
although there may exist many entities at different
ontological ranks, all entities with positive
non-ultimate ontological ranks depend upon the
same ultimate reality.

In particular, every empirical individual is
ontologically dependent upon Brahman:
\begin{align}
    \forall a \in \mathcal{A} \qquad D(a,b).
    \label{eq:individual_dependence_brahman}
\end{align}

An interesting question is whether the true Self
of an empirical individual also depends upon Brahman
or is identical to Brahman.
We address this question in the following subsection.

\subsection{Identity of \={A}tman and Brahman}
\label{sec:identity_atman_brahman}

In the previous subsection, we proved that every
empirical individual is ontologically dependent upon
Brahman. We now investigate the relationship between
the true Self of an empirical individual and Brahman.

\begin{theorem}[Identity of \={A}tman and Brahman]
\label{thm:identity_atman_brahman}
The true Self of every empirical individual is
identical to Brahman:
\begin{align}
    \forall a \in \mathcal{A} \qquad
    \alpha(a) = b.
    \label{eq:identity_atman_brahman}
\end{align}
\end{theorem}

\begin{proof}
Consider an arbitrary empirical individual
$a \in \mathcal{A}$.
According to Axiom~\ref{axiom:true_self_unlimited},
we have:
\begin{align*}
    L(\alpha(a)) = \varnothing.
\end{align*}
On the other hand, as $\rho(b)=n$, according to
Eq.~(\ref{eq:ultimate_reality_unlimited}), we have:
\begin{align*}
    L(b) = \varnothing.
\end{align*}
Therefore:
\begin{align*}
    L(\alpha(a)) = L(b) = \varnothing.
\end{align*}
According to Eq.~(\ref{eq:identity_unlimited_entities}),
we conclude that:
\begin{align*}
    \alpha(a) = b.
\end{align*}
As $a$ was chosen arbitrarily, the result holds
for every $a \in \mathcal{A}$.
\end{proof}

According to Theorem~\ref{thm:identity_atman_brahman},
the true Self function is a constant function.
In other words, regardless of the number of empirical
individuals, the image of the true Self function
contains exactly one entity:
\begin{align}
    \alpha(\mathcal{A})
    := \{\alpha(a) \mid a \in \mathcal{A}\}
    = \{b\}.
    \label{eq:image_true_self_function}
\end{align}

An immediate consequence of this theorem is that
all empirical individuals have the same true Self.

\begin{corollary}[Identity of the True Selves]
\label{corollary:identity_true_selves}
For every two empirical individuals
$a_1,a_2 \in \mathcal{A}$, we have:
\begin{align}
    \alpha(a_1) = \alpha(a_2),
    \label{eq:identity_true_selves}
\end{align}
even if $a_1 \neq a_2$.
\end{corollary}

\begin{proof}
According to Theorem~\ref{thm:identity_atman_brahman},
we have:
\begin{align*}
    \alpha(a_1) = b = \alpha(a_2).
\end{align*}
\end{proof}

We can also investigate the ontological relationship
between an empirical individual and their own true
Self.

\begin{corollary}[Ontological Dependence of the
Empirical Individual upon the True Self]
\label{corollary:dependence_individual_true_self}
Every empirical individual is ontologically dependent
upon their own true Self:
\begin{align}
    \forall a \in \mathcal{A} \qquad
    D(a,\alpha(a)).
    \label{eq:dependence_individual_true_self}
\end{align}
Moreover, we have:
\begin{align}
    \forall a \in \mathcal{A} \qquad
    \rho(a) < \rho(\alpha(a)) = n.
    \label{eq:rank_individual_true_self}
\end{align}
\end{corollary}

\begin{proof}
According to Eqs.~(\ref{eq:individual_dependence_brahman})
and~(\ref{eq:identity_atman_brahman}), we have:
\begin{align*}
    D(a,b) \quad \text{and} \quad \alpha(a)=b.
\end{align*}
Substituting $b$ with $\alpha(a)$ results in:
\begin{align*}
    D(a,\alpha(a)).
\end{align*}
According to Axiom~\ref{axiom:dependence_rank},
we have:
\begin{align*}
    \rho(a) < \rho(\alpha(a)) = \rho(b) = n.
\end{align*}
\end{proof}

\begin{remark}
\label{remark:empirical_true_identity}
It is important to distinguish between the following
two statements:
\begin{align*}
    a &= b, \\
    \alpha(a) &= b.
\end{align*}
According to Eq.~(\ref{eq:rank_individual_true_self}),
the first statement is false, whereas according to
Theorem~\ref{thm:identity_atman_brahman}, the second
statement is true.

For example, the body and mind of an individual
have a lower ontological rank than Brahman.
However, the true Self of that individual is
identical to Brahman.
\end{remark}

Therefore, the multiplicity of empirical individuals
is mathematically compatible with the unity of their
true Self.

\subsection{Characterization of Non-Duality}
\label{sec:characterization_non_duality}

So far, we have proved the uniqueness of ultimate
reality and the identity of \={A}tman and Brahman.
We now combine these two results to provide a
mathematical definition of non-duality
(\textit{Advaita}).

\begin{definition}[Non-Duality]
\label{def:non_duality}
An ontology equipped with a true Self function
$\alpha$ is called \textit{non-dual (or Advaita)} if and only if:
\begin{align}
    |\mathcal{X}_J| = 1
    \quad \land \quad
    \alpha(\mathcal{A}) = \mathcal{X}_J.
    \label{eq:non_duality}
\end{align}
\end{definition}

The first condition in Eq.~(\ref{eq:non_duality})
states that there exists exactly one ontologically
independent entity. The second condition states
that the true Self of every empirical individual
is identical to that entity.

An interesting question is whether the axioms
introduced for limiting qualifications are also
necessary for non-duality. In other words, given
a non-dual ontology, can we always construct a
limiting qualification function satisfying these
axioms?

\begin{theorem}[Characterization of Non-Duality]
\label{thm:characterization_non_duality}
Consider an ontology satisfying the ontological
axioms introduced in
Section~\ref{sec:ontological_dependence_independence},
equipped with a true Self function $\alpha$.
Let $\mathcal{Q}$ be a nonempty set of limiting
qualifications.

The following two statements are equivalent:
\begin{enumerate}
    \item The ontology is non-dual.
    \item There exists a limiting qualification
    function $L:\mathcal{X}_1 \rightarrow
    2^{\mathcal{Q}}$ satisfying
    Axioms~\ref{axiom:independence_unlimited},
    \ref{axiom:true_self_unlimited},
    and~\ref{axiom:distinction_limitation}.
\end{enumerate}
\end{theorem}

\begin{proof}
We prove both directions of the equivalence.

$(1 \Rightarrow 2)$:
Suppose that the ontology is non-dual.
According to Definition~\ref{def:non_duality},
there exists an entity $b$ such that:
\begin{align*}
    \mathcal{X}_J = \alpha(\mathcal{A}) = \{b\}.
\end{align*}
As $\mathcal{Q} \neq \varnothing$, we can choose
an arbitrary $q \in \mathcal{Q}$.
We construct the following limiting qualification
function:
\begin{align}
    L(x) :=
    \begin{cases}
        \varnothing, & \text{if } x=b, \\
        \{q\}, & \text{if } x \neq b,
    \end{cases}
    \qquad \forall x \in \mathcal{X}_1.
    \label{eq:construction_limiting_qualification}
\end{align}

We verify that this function satisfies all three
axioms:
\begin{itemize}
    \item As $b$ is the only ontologically
    independent entity and $L(b)=\varnothing$,
    Axiom~\ref{axiom:independence_unlimited}
    is satisfied.

    \item For every $a \in \mathcal{A}$, we have:
    \begin{align*}
        L(\alpha(a)) = L(b) = \varnothing.
    \end{align*}
    Hence, Axiom~\ref{axiom:true_self_unlimited}
    is satisfied.

    \item Consider any two distinct entities
    $x,y \in \mathcal{X}_1$.
    As $x \neq y$, at least one of them is
    different from $b$. Therefore:
    \begin{align*}
        L(x) \cup L(y) = \{q\} \neq \varnothing.
    \end{align*}
    Hence, Axiom~\ref{axiom:distinction_limitation}
    is satisfied.
\end{itemize}

$(2 \Rightarrow 1)$:
Suppose that there exists a limiting qualification
function satisfying the three aforementioned axioms.
According to
Corollary~\ref{corollary:uniqueness_independence},
we have:
\begin{align*}
    \mathcal{X}_J = \{b\}.
\end{align*}
Moreover, according to
Theorem~\ref{thm:identity_atman_brahman}, we have:
\begin{align*}
    \alpha(\mathcal{A}) = \{b\}.
\end{align*}
Therefore:
\begin{align*}
    |\mathcal{X}_J| = 1
    \quad \land \quad
    \alpha(\mathcal{A}) = \mathcal{X}_J.
\end{align*}
According to Definition~\ref{def:non_duality},
the ontology is non-dual.
\end{proof}

\begin{remark}
The limiting qualification function constructed
in Eq.~(\ref{eq:construction_limiting_qualification})
is one possible mathematical construction.
It assigns the same limiting qualification to all
limited entities. In general, different entities
may have different sets of limiting qualifications.
\end{remark}

Theorem~\ref{thm:characterization_non_duality}
provides a necessary and sufficient condition for
non-duality in terms of the existence of a limiting
qualification function satisfying the three axioms.

So far, we have investigated non-duality from an
ontological perspective. However, the fact that an
ontology is non-dual does not necessarily imply that
an individual knows or realizes its non-duality.
This distinction between reality and the cognition
of reality plays a fundamental role in the mathematical
representation of M\={a}y\={a} and liberation,
which we investigate in the next section.

\section{Mathematical Representation of M\={a}y\={a}
and Liberation}
\label{sec:maya_liberation}

In Section~\ref{sec:non_duality}, we established
the non-duality of reality under the proposed
ontological axioms. However, an individual may
perceive a multiplicity of independent entities
and identify themselves with their body and mind.

This raises an important question.
How can an individual experience duality in a
non-dual reality?

In this section, we use the epistemic logic
developed in Section~\ref{sec:epistemic_logic}
to provide a mathematical representation of
M\={a}y\={a} and liberation (\textit{Mok\d{s}a}).

Throughout this section, we assume that the actual
ontology is non-dual.

\subsection{Projection and Concealment}
\label{sec:projection_concealment}

As discussed in
Section~\ref{sec:philosophical_ignorance},
two powers of ignorance are distinguished
in later Advaita Ved\={a}nta
\cite[Paragraphs~51--54]{sadananda1931vedantasara}:
\begin{itemize}
    \item \textit{Projection} (Vik\d{s}epa):
    the appearance of something as different
    from what it actually is.

    \item \textit{Concealment} (\={A}vara\d{n}a):
    the failure to recognize the underlying
    reality.
\end{itemize}

For example, consider the illusion of a snake
in place of a rope. The appearance of the snake
corresponds to projection, whereas the failure
to recognize the rope corresponds to concealment.

These two powers of ignorance motivate our mathematical
representation of M\={a}y\={a}.
We first extend our logical language to represent
the cognition of ontological independence and
the identity of the true Self.

\subsubsection{Extension of the Logical Language}

For simplicity, throughout the remainder of this
work, we assume that $\mathcal{X}$ is finite.
This allows us to express statements about all
entities using finite conjunctions.

According to
Definition~\ref{def:ontological_independence},
the ontological independence of an entity $x$
can be expressed in our logical language as:
\begin{align}
    J(x) :=
    E_1(x) \land
    \bigwedge_{y \in \mathcal{X}} \neg D(x,y).
    \label{eq:logical_independence}
\end{align}

Moreover, we extend the set of atomic propositions
by including propositions of the form
$\alpha(a)=x$, where $a \in \mathcal{A}$ and
$x \in \mathcal{X}$:
\begin{align}
    \mathcal{A}_{\rho,D,\alpha}
    :=
    \mathcal{A}_{\rho,D}
    \cup
    \{\alpha(a)=x \mid
    a \in \mathcal{A},\,
    x \in \mathcal{X}\}.
    \label{eq:extended_atomic_self}
\end{align}
We denote the resulting logical language by
$\mathcal{L}_{\rho,D,\alpha}$.

Accordingly, we extend each possible ontology
to a triple:
\begin{align}
    \omega = (f,d,h),
    \label{eq:extended_possible_ontology}
\end{align}
where $f$ is a possible ontological rank function,
$d$ is a possible ontological dependence relation,
and $h:\mathcal{A}\rightarrow\mathcal{X}$ is a
possible true Self function.

The actual ontology is now represented by:
\begin{align}
    \omega_* = (\rho,D,\alpha).
    \label{eq:extended_actual_ontology}
\end{align}

The truth valuation of the newly introduced
atomic propositions is defined as:
\begin{align}
    v_\omega(\alpha(a)=x)
    := \mathbb{I}\{h(a)=x\}.
    \label{eq:valuation_true_self}
\end{align}
The truth valuations of the previously defined
propositions remain unchanged.

The sets of possible ontologies
$\mathcal{P}_0(s)$ and $\mathcal{P}_1(s)$
are now understood to contain these extended
ontologies. As before, a possible ontology need
not satisfy all the axioms of the actual ontology.
This allows us to represent erroneous cognition
of one's true Self.

\begin{remark}
The characterization of factivity established
in Theorem~\ref{thm:characterization_factivity} also holds for the extended
ontologies when factivity is considered with
respect to the extended logical language
$\mathcal{L}_{\rho,D,\alpha}$.
This is because the truth values of all
atomic propositions in this language uniquely
determine the three components of an ontology
$\omega=(f,d,h)$.
However, this characterization does not
necessarily hold for the restricted language
$\mathcal{L}_{\rho,D}$ over the extended
ontologies, as we will see in
Section~\ref{sec:expressiveness_ontological_knowledge}.
\end{remark}

\subsubsection{Projection}

An individual may consider an ontologically
dependent entity to be independent.
For example, an individual may consider the
empirical world to have an independent existence
of its own.

\begin{definition}[Projection]
\label{def:projection}
We say that an individual is subject to
\textit{projection} at epistemic state $s$,
denoted by $M_P(s)$, if and only if:
\begin{align}
    M_P(s)
    \iff
    \exists x \in \mathcal{X}_1 \setminus
    \mathcal{X}_n
    \quad \text{such that} \quad
    s \models K(J(x);0).
    \label{eq:projection}
\end{align}
\end{definition}

According to
Theorem~\ref{thm:independence_ultimate_reality},
every $x \in \mathcal{X}_1 \setminus \mathcal{X}_n$
satisfies $\neg J(x)$ in the actual ontology.
Therefore, projection occurs when an individual
conceptually accepts the ontological independence
of an entity which is actually dependent.

\subsubsection{Concealment}

To define concealment, we first express the
uniqueness of ontological independence as the
following proposition:
\begin{align}
    U_b :=
    J(b) \land
    \bigwedge_{x \in \mathcal{X}\setminus\{b\}}
    \neg J(x).
    \label{eq:proposition_unique_brahman}
\end{align}
For an empirical individual $a$, we define:
\begin{align}
    U_{a,b} :=
    U_b \land (\alpha(a)=b).
    \label{eq:proposition_non_dual_self}
\end{align}

The proposition $U_{a,b}$ states that Brahman
is the only ontologically independent entity
and that the true Self of individual $a$ is
identical to Brahman.

According to
Corollary~\ref{corollary:uniqueness_independence}
and Theorem~\ref{thm:identity_atman_brahman},
we have:
\begin{align}
    \forall a \in \mathcal{A} \qquad
    v_{\omega_*}(U_{a,b}) = 1.
    \label{eq:truth_non_dual_self}
\end{align}

\begin{definition}[Concealment]
\label{def:concealment}
We say that the true nature of reality is
\textit{concealed} from an individual $a$ at
epistemic state $s$, denoted by $M_C(s,a)$,
if and only if:
\begin{align}
    M_C(s,a)
    \iff
    s \not\models K(U_{a,b};1).
    \label{eq:concealment}
\end{align}
\end{definition}

According to Definition~\ref{def:concealment},
an individual may have conceptual acceptance of
non-duality while the true nature of reality
is still concealed from them. In other words,
the following two statements may hold
simultaneously:
\begin{align*}
    s &\models K(U_{a,b};0), \\
    s &\not\models K(U_{a,b};1).
\end{align*}

For example, an individual may have studied
Advaita Ved\={a}nta and intellectually accepted
the identity of \={A}tman and Brahman without
having directly realized this identity.

This distinction is one of the motivations for
introducing two modes of cognition in our
epistemic logic.

\subsection{Superimposition and Erroneous
Self-Identification}
\label{sec:superimposition}

Consider an individual who identifies themselves
with their body, mind, thoughts, or emotions.
For example, when an individual considers the
limitations of their body to be the limitations
of their true Self, they attribute the properties
of one entity to another entity.
In Advaita Ved\={a}nta, this phenomenon is referred
to as \textit{superimposition} (Adhy\={a}sa) \cite[Section~3.4]{sep-shankara}.
In our framework, we consider a particular form
of superimposition in which an individual identifies
their true Self with their empirical individuality.

\begin{definition}[Erroneous Self-Identification]
\label{def:erroneous_self_identification}
We say that an empirical individual $a$ is subject
to \textit{erroneous self-identification} at
epistemic state $s$, denoted by $M_S(s,a)$,
if and only if:
\begin{align}
    M_S(s,a)
    \iff
    s \models K(\alpha(a)=a;0).
    \label{eq:erroneous_self_identification}
\end{align}
\end{definition}

According to Eq.~(\ref{eq:rank_individual_true_self}),
we have:
\begin{align*}
    \rho(a) < \rho(\alpha(a)).
\end{align*}
Therefore, $a \neq \alpha(a)$ and, consequently:
\begin{align*}
    v_{\omega_*}(\alpha(a)=a) = 0.
\end{align*}
Hence, erroneous self-identification corresponds
to the conceptual acceptance of a false
proposition about one's own identity.

We now investigate the relationship between
projection, erroneous self-identification,
and concealment.

\begin{proposition}[Relationship Between Projection,
Superimposition, and Concealment]
\label{prop:projection_superimposition_concealment}
For every empirical individual $a$ and epistemic
state $s$, we have:
\begin{align}
    M_P(s) &\implies M_C(s,a),
    \label{eq:projection_implies_concealment}\\
    M_S(s,a) &\implies M_C(s,a).
    \label{eq:superimposition_implies_concealment}
\end{align}
\end{proposition}

\begin{proof}
We prove the two implications separately.

\textit{Proof of
Eq.~(\ref{eq:projection_implies_concealment}):}
Suppose, by contradiction, that $M_P(s)$ holds
while $M_C(s,a)$ does not hold.
According to Definition~\ref{def:concealment},
we have:
\begin{align*}
    s \models K(U_{a,b};1).
\end{align*}
According to Eq.~(\ref{eq:cognition_inclusion}),
this implies:
\begin{align*}
    s \models K(U_{a,b};0).
\end{align*}
According to Eqs.~(\ref{eq:proposition_unique_brahman})
and~(\ref{eq:proposition_non_dual_self}), we have:
\begin{align*}
    s \models K(\neg J(x);0),
    \qquad \forall x \neq b.
\end{align*}
On the other hand, according to
Definition~\ref{def:projection}, there exists
an entity $x \in \mathcal{X}_1 \setminus
\mathcal{X}_n$ such that:
\begin{align*}
    s \models K(J(x);0).
\end{align*}
As $x \neq b$, this contradicts the consistency
of cognition established in
Proposition~\ref{prop:properties_cognition}.

\textit{Proof of
Eq.~(\ref{eq:superimposition_implies_concealment}):}
Suppose, by contradiction, that $M_S(s,a)$ holds
while $M_C(s,a)$ does not hold.
Using the same argument as above, we have:
\begin{align*}
    s \models K(U_{a,b};0).
\end{align*}
According to
Eq.~(\ref{eq:proposition_non_dual_self}), we obtain:
\begin{align*}
    s \models K(\alpha(a)=b;0).
\end{align*}
On the other hand, according to
Definition~\ref{def:erroneous_self_identification},
we have:
\begin{align*}
    s \models K(\alpha(a)=a;0).
\end{align*}
Therefore, for every possible ontology
$\omega=(f,d,h) \in \mathcal{P}_0(s)$, we must
have:
\begin{align*}
    h(a)=b \qquad \text{and} \qquad h(a)=a.
\end{align*}
As $h$ is a function and
$\mathcal{P}_0(s) \neq \varnothing$, we obtain
$a=b$. This contradicts the fact that
$\rho(a)<\rho(b)$.
\end{proof}

The converses of
Eqs.~(\ref{eq:projection_implies_concealment})
and~(\ref{eq:superimposition_implies_concealment})
do not necessarily hold, as shown in the following
example.

\begin{example}[Concealment Without Projection
or Erroneous Self-Identification]
\label{ex:concealment_without_projection}
Consider the actual ontology
$\omega_*=(\rho,D,\alpha)$ and another possible
ontology $\omega'=(\rho,D,h)$, where:
\begin{align*}
    h(x) =
    \begin{cases}
        a, & \text{if } x=a, \\
        \alpha(x), & \text{otherwise}.
    \end{cases}
\end{align*}
Suppose that:
\begin{align*}
    \mathcal{P}_0(s)
    = \mathcal{P}_1(s)
    = \{\omega_*,\omega'\}.
\end{align*}

As both ontologies have the same ontological
rank function and dependence relation, the
individual correctly recognizes the ontological
independence of Brahman and the dependence of
all other entities with positive ontological ranks.
Therefore, $M_P(s)$ does not hold.

Moreover, as $\alpha(a)=b$ in $\omega_*$ and
$h(a)=a$ in $\omega'$, we have:
\begin{align*}
    s &\not\models K(\alpha(a)=a;0), \\
    s &\not\models K(\alpha(a)=b;1).
\end{align*}
Therefore:
\begin{align*}
    \neg M_P(s) \land
    \neg M_S(s,a) \land M_C(s,a).
\end{align*}

In this example, the individual is uncertain
about their true identity without accepting
an erroneous identity.
\end{example}

\subsection{Mathematical Representation of M\={a}y\={a}}
\label{sec:mathematical_representation_maya}

Having defined projection, concealment, and
erroneous self-identification, we can now provide
a mathematical representation of M\={a}y\={a}.

\begin{definition}[M\={a}y\={a}]
\label{def:maya}
We say that an empirical individual $a$ is under
the influence of M\={a}y\={a} at epistemic state
$s$, denoted by $M(s,a)$, if and only if:
\begin{align}
    M(s,a) \iff
    M_P(s) \lor M_S(s,a) \lor M_C(s,a).
    \label{eq:maya}
\end{align}
\end{definition}

According to Definition~\ref{def:maya}, the
presence of at least one of the three phenomena
discussed in the previous subsections is sufficient
for an individual to be under the influence of
M\={a}y\={a}.

However, according to
Proposition~\ref{prop:projection_superimposition_concealment},
these three phenomena are logically related.
This allows us to simplify the mathematical
representation of M\={a}y\={a}.

\begin{theorem}[Characterization of M\={a}y\={a}]
\label{thm:characterization_maya}
An empirical individual is under the influence
of M\={a}y\={a} if and only if the true nature
of reality is concealed from them:
\begin{align}
    M(s,a) \iff M_C(s,a).
    \label{eq:maya_concealment}
\end{align}
Equivalently, we have:
\begin{align}
    M(s,a) \iff
    s \not\models K(U_{a,b};1).
    \label{eq:maya_knowledge}
\end{align}
\end{theorem}

\begin{proof}
We prove both directions of the equivalence.

$(\Rightarrow)$:
Suppose that $M(s,a)$ holds.
According to Definition~\ref{def:maya}, at least
one of $M_P(s)$, $M_S(s,a)$, and $M_C(s,a)$
holds.

According to
Proposition~\ref{prop:projection_superimposition_concealment},
we have:
\begin{align*}
    M_P(s) \lor M_S(s,a) \implies M_C(s,a).
\end{align*}
Therefore, in all three cases, $M_C(s,a)$ holds.

$(\Leftarrow)$:
Suppose that $M_C(s,a)$ holds.
According to Definition~\ref{def:maya},
$M(s,a)$ immediately follows.

Finally, substituting
Eq.~(\ref{eq:concealment}) into
Eq.~(\ref{eq:maya_concealment}) completes the proof.
\end{proof}

Theorem~\ref{thm:characterization_maya} shows
that concealment is both necessary and sufficient
for M\={a}y\={a} in our framework.
Projection and erroneous self-identification
are sufficient but not necessary conditions,
as shown in
Example~\ref{ex:concealment_without_projection}.

We can also characterize M\={a}y\={a} in terms
of possible ontologies.

\begin{corollary}[Characterization of M\={a}y\={a}
Using Possible Ontologies]
\label{corollary:maya_possible_ontologies}
An empirical individual is under the influence
of M\={a}y\={a} if and only if there exists at
least one possible ontology in
$\mathcal{P}_1(s)$ in which the proposition
$U_{a,b}$ is false:
\begin{align}
    M(s,a)
    \iff
    \exists \omega \in \mathcal{P}_1(s)
    \quad \text{such that} \quad
    v_\omega(U_{a,b})=0.
    \label{eq:maya_possible_ontologies}
\end{align}
\end{corollary}

\begin{proof}
According to Eq.~(\ref{eq:maya_knowledge}) and
Definition~\ref{def:knowledge_operator}, we have:
\begin{align*}
    M(s,a)
    &\iff s \not\models K(U_{a,b};1) \\
    &\iff \neg \Big(
    \forall \omega \in \mathcal{P}_1(s),\,
    v_\omega(U_{a,b})=1
    \Big) \\
    &\iff \exists \omega \in \mathcal{P}_1(s)
    \quad \text{such that} \quad
    v_\omega(U_{a,b})=0.
\end{align*}
\end{proof}

\begin{remark}
According to Eq.~(\ref{eq:truth_non_dual_self}),
the proposition $U_{a,b}$ is always true in
the actual ontology. However, according to
Eq.~(\ref{eq:maya_possible_ontologies}), it may
be false in some of the ontologies considered
possible by the individual.

Therefore, M\={a}y\={a} does not require any
change in the actual ontological structure of
reality. It can be represented entirely in terms
of the epistemic state of the individual.
\end{remark}

\subsection{Non-Dual Realization and Liberation}
\label{sec:non_dual_realization_liberation}

As discussed in
Section~\ref{sec:philosophical_liberation},
liberation in Advaita Ved\={a}nta is
associated with the elimination of ignorance
and the realization of the identity of
\={A}tman and Brahman
\cite{subramanian2023introduction,sep-shankara}.

According to Theorem~\ref{thm:identity_atman_brahman},
the true Self of every empirical individual is
identical to Brahman, regardless of whether the
individual realizes this identity.

Therefore, in our framework, liberation
(\textit{Mok\d{s}a}) does not require an individual
to become Brahman. It requires the individual to
realize an identity which already holds.

\begin{definition}[Non-Dual Realization]
\label{def:non_dual_realization}
An empirical individual $a$ has attained
\textit{non-dual realization} at epistemic state
$s$ if and only if:
\begin{align}
    s \models K(U_{a,b};1).
    \label{eq:non_dual_realization}
\end{align}
\end{definition}

According to Eq.~(\ref{eq:proposition_non_dual_self})
and the conjunction property of the knowledge
operator, Eq.~(\ref{eq:non_dual_realization})
is equivalent to:
\begin{align}
    s \models K(U_b;1)
    \land K(\alpha(a)=b;1).
    \label{eq:non_dual_realization_components}
\end{align}

In other words, non-dual realization consists
of the realization of two propositions:
\begin{enumerate}
    \item Brahman is the only ontologically
    independent entity.
    \item The true Self of the individual is
    identical to Brahman.
\end{enumerate}

We now define liberation in terms of the
elimination of M\={a}y\={a}.

\begin{definition}[Liberation]
\label{def:liberation}
An empirical individual $a$ is said to be
\textit{liberated} at epistemic state $s$,
denoted by $\operatorname{Lib}(s,a)$, if and
only if:
\begin{align}
    \operatorname{Lib}(s,a)
    \iff \neg M(s,a).
    \label{eq:liberation}
\end{align}
\end{definition}

\begin{theorem}[Characterization of Liberation]
\label{thm:characterization_liberation}
An empirical individual is liberated if and
only if they have attained non-dual realization:
\begin{align}
    \operatorname{Lib}(s,a)
    \iff s \models K(U_{a,b};1).
    \label{eq:liberation_realization}
\end{align}
Equivalently, we have:
\begin{align}
    \operatorname{Lib}(s,a)
    \iff
    \forall \omega \in \mathcal{P}_1(s),
    \quad v_\omega(U_{a,b})=1.
    \label{eq:liberation_possible_ontologies}
\end{align}
\end{theorem}

\begin{proof}
According to Definition~\ref{def:liberation}
and Theorem~\ref{thm:characterization_maya},
we have:
\begin{align*}
    \operatorname{Lib}(s,a)
    &\iff \neg M(s,a) \\
    &\iff \neg M_C(s,a) \\
    &\iff s \models K(U_{a,b};1).
\end{align*}
According to Definition~\ref{def:knowledge_operator},
we obtain:
\begin{align*}
    \operatorname{Lib}(s,a)
    \iff
    \forall \omega \in \mathcal{P}_1(s),
    \quad v_\omega(U_{a,b})=1.
\end{align*}
\end{proof}

An important question is whether the conceptual acceptance of non-duality is sufficient for
liberation.

\begin{proposition}[Insufficiency of Conceptual
Acceptance for Liberation]
\label{prop:conceptual_knowledge_liberation}
Conceptual acceptance of non-duality is necessary
but not sufficient for liberation. In other words:
\begin{align}
    \operatorname{Lib}(s,a)
    &\implies s \models K(U_{a,b};0),
    \label{eq:liberation_implies_conceptual}\\
    s \models K(U_{a,b};0)
    &\centernot\implies \operatorname{Lib}(s,a).
    \label{eq:conceptual_not_imply_liberation}
\end{align}
\end{proposition}

\begin{proof}
According to Theorem~\ref{thm:characterization_liberation}
and Eq.~(\ref{eq:cognition_inclusion}), we have:
\begin{align*}
    \operatorname{Lib}(s,a)
    &\implies s \models K(U_{a,b};1) \\
    &\implies s \models K(U_{a,b};0).
\end{align*}

To show that the converse does not necessarily
hold, consider the actual ontology $\omega_*$
and a possible ontology $\omega'$ such that:
\begin{align*}
    v_{\omega_*}(U_{a,b}) &= 1, \\
    v_{\omega'}(U_{a,b}) &= 0.
\end{align*}
Suppose that:
\begin{align*}
    \mathcal{P}_0(s) &= \{\omega_*\}, \\
    \mathcal{P}_1(s) &= \{\omega_*,\omega'\}.
\end{align*}
These sets satisfy the epistemic axioms.
According to Definition~\ref{def:knowledge_operator},
we have:
\begin{align*}
    s &\models K(U_{a,b};0), \\
    s &\not\models K(U_{a,b};1).
\end{align*}
Therefore, according to
Theorem~\ref{thm:characterization_liberation},
the individual is not liberated despite having
conceptual knowledge of non-duality.
\end{proof}

\begin{remark}
\label{remark:liberation_omniscience}
According to Eq.~(\ref{eq:liberation_possible_ontologies}),
liberation does not require:
\begin{align*}
    \mathcal{P}_1(s) = \{\omega_*\}.
\end{align*}
There may exist several possible ontologies in
$\mathcal{P}_1(s)$ which differ in some ontological
ranks or dependence relations while agreeing on
the truth of $U_{a,b}$.

Therefore, liberation in our framework does not
require omniscience, i.e., knowledge of every
true proposition. An individual may realize
non-duality while remaining uncertain about
other aspects of reality.
\end{remark}

\subsection{The Ontological Status of M\={a}y\={a}}
\label{sec:ontological_status_maya}

An important philosophical question is whether
M\={a}y\={a} itself has an ultimate reality.

To investigate this question mathematically,
we should first distinguish between an ontological
entity and an epistemic condition.
The ontological rank function $\rho$ assigns
a rank to an entity $x \in \mathcal{X}$.
However, according to Definition~\ref{def:maya},
$M(s,a)$ is a proposition whose truth depends
upon the epistemic state of an individual.
Therefore, an expression such as $\rho(M(s,a))$
is not defined in our framework.

We can, however, investigate whether the presence
of M\={a}y\={a} can be characterized solely in
terms of the actual ontology.

\begin{proposition}[Epistemic Dependence of
M\={a}y\={a}]
\label{prop:epistemic_dependence_maya}
For a fixed actual ontology $\omega_*$ and an
empirical individual $a$, there can exist two
epistemic states $s_1,s_2 \in \mathcal{S}$ such
that:
\begin{align}
    M(s_1,a) \land \neg M(s_2,a),
    \label{eq:epistemic_dependence_maya}
\end{align}
while the actual ontological rank function,
dependence relation, and true Self function
remain unchanged.
\end{proposition}

\begin{proof}
Consider the actual ontology $\omega_*$ and
a possible ontology $\omega'$ such that:
\begin{align*}
    v_{\omega_*}(U_{a,b}) &= 1, \\
    v_{\omega'}(U_{a,b}) &= 0.
\end{align*}
Consider two epistemic states $s_1$ and $s_2$
with the following sets of possible ontologies:
\begin{align*}
    \mathcal{P}_0(s_1)
    &= \mathcal{P}_0(s_2)
    = \{\omega_*\}, \\
    \mathcal{P}_1(s_1)
    &= \{\omega_*,\omega'\}, \\
    \mathcal{P}_1(s_2)
    &= \{\omega_*\}.
\end{align*}
Both epistemic states satisfy the epistemic
axioms.

According to
Corollary~\ref{corollary:maya_possible_ontologies},
as $\omega' \in \mathcal{P}_1(s_1)$, we have:
\begin{align*}
    M(s_1,a).
\end{align*}
On the other hand, as $\omega_*$ is the only
possible ontology in $\mathcal{P}_1(s_2)$, we have:
\begin{align*}
    \neg M(s_2,a).
\end{align*}
The actual ontology $\omega_*=(\rho,D,\alpha)$
is identical in both epistemic states.
\end{proof}

\begin{corollary}
\label{corollary:maya_ontological_existence}
In general, there does not exist a fixed entity
$m \in \mathcal{X}$ and an ontological level
$i \in \{1,\ldots,n\}$ such that:
\begin{align}
    \forall s \in \mathcal{S} \qquad
    M(s,a) \iff E_i(m).
    \label{eq:maya_ontological_existence}
\end{align}
\end{corollary}

\begin{proof}
Suppose, by contradiction, that such an entity
$m$ and an ontological level $i$ exist for the
model constructed in
Proposition~\ref{prop:epistemic_dependence_maya}.

As $M(s_1,a)$ holds, according to
Eq.~(\ref{eq:maya_ontological_existence}), we have:
\begin{align*}
    E_i(m) \iff \rho(m) \geq i.
\end{align*}
Hence, $\rho(m) \geq i$.

On the other hand, as $\neg M(s_2,a)$ holds,
we obtain:
\begin{align*}
    \neg E_i(m) \iff \rho(m) < i.
\end{align*}
Hence, $\rho(m)<i$.

Therefore, we obtain the contradiction:
\begin{align*}
    \rho(m) \geq i \quad \land \quad \rho(m)<i.
\end{align*}
\end{proof}

In particular, by taking $i=n$, we conclude that
the presence of M\={a}y\={a} cannot, in general,
be characterized by the ultimate existence of
a fixed entity.

\begin{remark}
The above result does not prove that
M\={a}y\={a} is absolutely nonexistent.
It shows that the presence and elimination of
M\={a}y\={a}, as defined in our framework, cannot
be explained solely by the ontological rank of
a fixed entity.

An individual may attain liberation while the
actual ontology remains unchanged. In particular,
the elimination of M\={a}y\={a} does not require
the elimination of the empirical world or a
change in the ontological rank of any entity.
\end{remark}

\begin{example}[Elimination of M\={a}y\={a} Without
a Change in the Actual Ontology]
\label{ex:elimination_maya_ontology}
Consider a simple ontology with $n=3$ and:
\begin{align*}
    \mathcal{X} &= \{a,b\}, \\
    \mathcal{A} &= \{a\}, \\
    \rho(a) &= 2, \qquad \rho(b)=3, \\
    D &= \{(a,b)\}, \\
    \alpha(a) &= b.
\end{align*}
Therefore, $a$ is an empirical individual whose
true Self is Brahman.

Consider the following two possible ontologies:
\begin{align*}
    \omega_* &= (\rho,D,\alpha), \\
    \omega' &= (\rho,D,h),
\end{align*}
where $\alpha(a)=b$ and $h(a)=a$.
The only difference between these two ontologies
is the identity of the true Self of the individual.

Suppose that, before liberation, the individual
is at epistemic state $s_1$, where:
\begin{align*}
    \mathcal{P}_0(s_1) &= \{\omega_*\}, \\
    \mathcal{P}_1(s_1) &= \{\omega_*,\omega'\}.
\end{align*}
In this state, the individual has intellectually
accepted the identity of \={A}tman and Brahman
but has not directly realized it.
As $v_{\omega'}(U_{a,b})=0$, we have:
\begin{align*}
    M(s_1,a).
\end{align*}

Now, suppose that the individual attains
non-dual realization and reaches epistemic
state $s_2$, where:
\begin{align*}
    \mathcal{P}_0(s_2)
    = \mathcal{P}_1(s_2)
    = \{\omega_*\}.
\end{align*}
In this state, we have:
\begin{align*}
    \neg M(s_2,a).
\end{align*}

Interestingly, both before and after liberation,
we have:
\begin{align*}
    \rho(a) &= 2, \\
    \rho(b) &= 3, \\
    D(a,b) &= \mathrm{True}, \\
    \alpha(a) &= b.
\end{align*}

Now, suppose that the presence of M\={a}y\={a}
is equivalent to the existence of some fixed
entity $m \in \mathcal{X}$ at the empirical
level of reality, i.e.:
\begin{align*}
    M(s,a) \iff E_2(m).
\end{align*}
Before liberation, we must have $\rho(m)\geq 2$,
whereas after liberation, we must have
$\rho(m)<2$. This is impossible because the
ontological rank function $\rho$ has remained
unchanged.

Therefore, in this example, M\={a}y\={a} is
eliminated without any entity coming into
existence, ceasing to exist, or changing its
ontological rank. The only change is in the
epistemic state of the individual.
\end{example}

\section{Epistemic Revision and Attainability of Liberation}
\label{sec:epistemic_revision_liberation}

In Section~\ref{sec:maya_liberation}, we provided
a mathematical characterization of liberation.
However, we have not yet investigated how an
individual can attain liberation.

So far, we have studied epistemic states separately.
In this section, we investigate transitions between
epistemic states and address the following questions:
\begin{enumerate}
    \item How can an individual revise their
    cognition upon acquiring new knowledge?
    \item Is previously established knowledge
    preserved during epistemic revision?
    \item Can an individual lose their liberation
    after attaining it?
    \item Under what conditions is liberation
    attainable?
\end{enumerate}

\subsection{Epistemic Revision and Sublation}
\label{sec:epistemic_revision_sublation}

Consider the example of a rope mistaken for a
snake. Upon acquiring further information,
such as observing the object under sufficient
light, the individual recognizes the rope and
revises their previous cognition.

In Advaita Ved\={a}nta, the invalidation of a
previous cognition by a subsequent cognition
is referred to as \textit{sublation}
(\textit{B\={a}dha}) \cite[Section~3]{menonAdvaita}.

We model epistemic revision by eliminating
possible ontologies that are inconsistent with
newly established knowledge.

\begin{definition}[Truth Set of a Proposition]
\label{def:truth_set}
Let $\varphi \in \mathcal{L}_{\rho,D,\alpha}$
be a proposition. We define the \textit{truth set}
of $\varphi$ as:
\begin{align}
    \mathcal{T}(\varphi)
    := \{\omega \in \Omega \mid
    v_\omega(\varphi)=1\},
    \label{eq:truth_set}
\end{align}
where $\Omega$ denotes the set of all possible
ontologies of the form $\omega=(f,d,h)$.
\end{definition}

In other words, $\mathcal{T}(\varphi)$ contains
all the possible ontologies in which $\varphi$
is true.

Suppose that an individual at epistemic state
$s$ establishes the truth of a proposition
$\varphi$. As we are considering the acquisition
of true knowledge, we require:
\begin{align}
    v_{\omega_*}(\varphi)=1.
    \label{eq:truthful_evidence}
\end{align}
Therefore, the actual ontology belongs to the
truth set of $\varphi$, i.e.,
$\omega_* \in \mathcal{T}(\varphi)$.

In the following, we assume that the epistemic
state space $\mathcal{S}$ is closed under the
epistemic revision rule introduced below,
i.e., every revision produces an epistemic
state belonging to $\mathcal{S}$.

\begin{definition}[Epistemic Revision]
\label{def:epistemic_revision}
Let $s$ denote the current epistemic state of
an individual and let $\varphi$ be a proposition
satisfying Eq.~(\ref{eq:truthful_evidence}).
We denote the transition from epistemic state
$s$ to the revised epistemic state $s'$ by:
\begin{align}
    s \xrightarrow{\varphi} s'.
    \label{eq:epistemic_transition}
\end{align}
We define the sets of possible ontologies at
the revised epistemic state as:
\begin{align}
    \mathcal{P}_1(s')
    &:=
    \mathcal{P}_1(s) \cap \mathcal{T}(\varphi),
    \label{eq:revision_level_1}\\
    \mathcal{P}_0(s')
    &:=
    \begin{cases}
        \mathcal{P}_0(s) \cap \mathcal{T}(\varphi),
        & \text{if }
        \mathcal{P}_0(s) \cap \mathcal{T}(\varphi)
        \neq \varnothing, \\[5pt]
        \mathcal{P}_1(s'),
        & \text{otherwise}.
    \end{cases}
    \label{eq:revision_level_0}
\end{align}
\end{definition}

Equation~(\ref{eq:revision_level_1}) eliminates
all possible ontologies in $\mathcal{P}_1(s)$
in which the newly established proposition
$\varphi$ is false.

The revision of $\mathcal{P}_0(s)$ requires
more attention because conceptual cognition
may be erroneous. We consider two cases:
\begin{itemize}
    \item If at least one ontology in
    $\mathcal{P}_0(s)$ is consistent with
    $\varphi$, we retain all such ontologies.

    \item If every ontology in $\mathcal{P}_0(s)$
    contradicts $\varphi$, the previous conceptual
    cognition must be revised. In this case,
    we replace $\mathcal{P}_0(s)$ with the
    revised set $\mathcal{P}_1(s')$.
\end{itemize}

The second case provides a mathematical
representation of sublation. The replacement
rule in this case is a modeling choice which
allows the individual to abandon an erroneous
conceptual belief.

\begin{example}[Revision of Erroneous
Self-Identification]
\label{ex:revision_erroneous_self_identification}
Consider the two possible ontologies introduced
in Example~\ref{ex:elimination_maya_ontology}:
\begin{align*}
    \omega_* &= (\rho,D,\alpha),
    \qquad \alpha(a)=b, \\
    \omega' &= (\rho,D,h),
    \qquad h(a)=a.
\end{align*}
Suppose that the individual is initially at
epistemic state $s$, where:
\begin{align*}
    \mathcal{P}_0(s) &= \{\omega'\}, \\
    \mathcal{P}_1(s) &= \{\omega_*,\omega'\}.
\end{align*}
Therefore, the individual erroneously identifies
their true Self with their empirical individuality:
\begin{align*}
    s \models K(\alpha(a)=a;0).
\end{align*}

Now, suppose that the individual establishes
the following proposition:
\begin{align*}
    \varphi := \neg(\alpha(a)=a).
\end{align*}
As $\varphi$ is true in $\omega_*$ and false
in $\omega'$, we have:
\begin{align*}
    \mathcal{P}_1(s) \cap \mathcal{T}(\varphi)
    &= \{\omega_*\}, \\
    \mathcal{P}_0(s) \cap \mathcal{T}(\varphi)
    &= \varnothing.
\end{align*}
According to
Eqs.~(\ref{eq:revision_level_1}) and
(\ref{eq:revision_level_0}), the revised
epistemic state $s'$ satisfies:
\begin{align*}
    \mathcal{P}_0(s')
    = \mathcal{P}_1(s')
    = \{\omega_*\}.
\end{align*}
Consequently, we have:
\begin{align*}
    s' &\models K(\neg(\alpha(a)=a);1), \\
    s' &\models K(\alpha(a)=b;1).
\end{align*}

In this example, the previous erroneous
self-identification is sublated by the newly
established knowledge.
\end{example}

\begin{remark}
In Example~\ref{ex:revision_erroneous_self_identification},
the elimination of erroneous self-identification
results in liberation because only two possible
ontologies were initially considered.
In general, eliminating one erroneous cognition
may leave several other possible ontologies
in which $U_{a,b}$ is false. Therefore, a single
epistemic revision may not be sufficient for
liberation.
\end{remark}

\begin{figure}[htbp]
\centering
\begingroup
\definecolor{lfink}{HTML}{203952}
\definecolor{lfteal}{HTML}{116862}
\definecolor{lfrusset}{HTML}{86451D}
\begin{tikzpicture}[
  x=1cm,y=1cm,font=\small,
  box/.style={draw=lfink,fill=lfink!4,rounded corners=2pt,
    line width=.65pt,inner sep=4pt,align=center,text=lfink},
  ask/.style={box,fill=white,minimum height=1.28cm,text width=5.53cm},
  lfout/.style={box,minimum height=1.59cm,text width=3.88cm},
  veil/.style={lfout,draw=lfrusset,text=lfrusset,fill=lfrusset!5},
  arrow/.style={->,>=stealth,draw=lfink,line width=.75pt},
  answer/.style={font=\footnotesize\bfseries,text=lfink,fill=white,inner sep=1.5pt}]
\node[box,minimum height=1.33cm,text width=5.53cm] (state) at (-3.37,0)
  {\textbf{Current epistemic state $s$}\\[3pt]
   $\varnothing\ne\mathcal P_0(s)\subseteq\mathcal P_1(s),\quad
    \omega_*\in\mathcal P_1(s)$};
\node[align=center,minimum height=1.33cm,text width=5.75cm,text=lfink] (actual) at (3.37,0)
  {\textbf{Actual ontology (fixed)}\\[3pt]$\omega_*=(\rho,D,\alpha),\quad 
   v_{\omega_*}(U_{a,b})=1$};
\node[ask] (accept) at (-3.37,-2.08)
  {\textbf{Conceptual acceptance}\\[3pt]
   Is $U_{a,b}$ true in every $\omega\in\mathcal P_0(s)$?};
\node[ask] (realize) at (3.37,-2.08)
  {\textbf{Direct realization}\\[3pt]
   Is $U_{a,b}$ true in every $\omega\in\mathcal P_1(s)$?};
\draw[arrow] (state.south) -- (accept.north);

\draw[arrow] (accept.east) -- node[answer,above=1pt]{Yes} (realize.west);
\node[veil] (unaccepted) at (-4.5,-4.43)
  {\textbf{M\={a}y\={a}}\\[2pt]Neither accepted\\nor realized};
\node[veil] (only) at (0,-4.43)
  {\textbf{M\={a}y\={a}}\\[2pt]Accepted but\\not realized};
\node[lfout,draw=lfteal,text=lfteal,fill=lfteal!7] (lib) at (4.5,-4.43)
  {\textbf{Liberation}\\[2pt]Accepted and\\realized};
\draw[arrow] (unaccepted.north |- accept.south) -- node[answer]{No} (unaccepted.north);
\draw[arrow,rounded corners=2pt] (realize.south) -- (3.37,-3.23)
  -- node[answer]{No} (0,-3.23) -- (only.north);
\draw[arrow] (lib.north |- realize.south) -- node[answer]{Yes} (lib.north);
\node[box,minimum height=1.25cm,text width=8.36cm] (update) at (-2.25,-6.65)
  {\textbf{Revision by new evidence $\varphi$}\quad $s\xrightarrow{\varphi}s'$\\[3pt]
   $\mathcal P_1(s')=\mathcal P_1(s)\cap\mathcal T(\varphi)$};
\draw[arrow,dashed] (unaccepted.south) -- (unaccepted.south |- update.north);
\draw[arrow,dashed] (only.south) -- (only.south |- update.north);
\draw[arrow,dashed,rounded corners=3pt] (update.west) -- (-7.05,-6.65)
   |- (state.west);
\node[text=lfteal,align=center,text width=3.9cm] at (4.5,-6.65)
  {Truthful revisions preserve liberation.};
\draw[arrow,dashed] (lib.south) -- (4.5,-6.1);
\end{tikzpicture}
\endgroup
\caption{Conceptual acceptance, direct realization, and liberation.
The solid arrows classify the individual's epistemic state with
respect to $U_{a,b}$. The dashed arrows show how new evidence can
change this state while the actual ontology remains fixed.
For simplicity, only the revision of $\mathcal P_1$ is shown.}
\label{fig:logic_framework}
\end{figure}
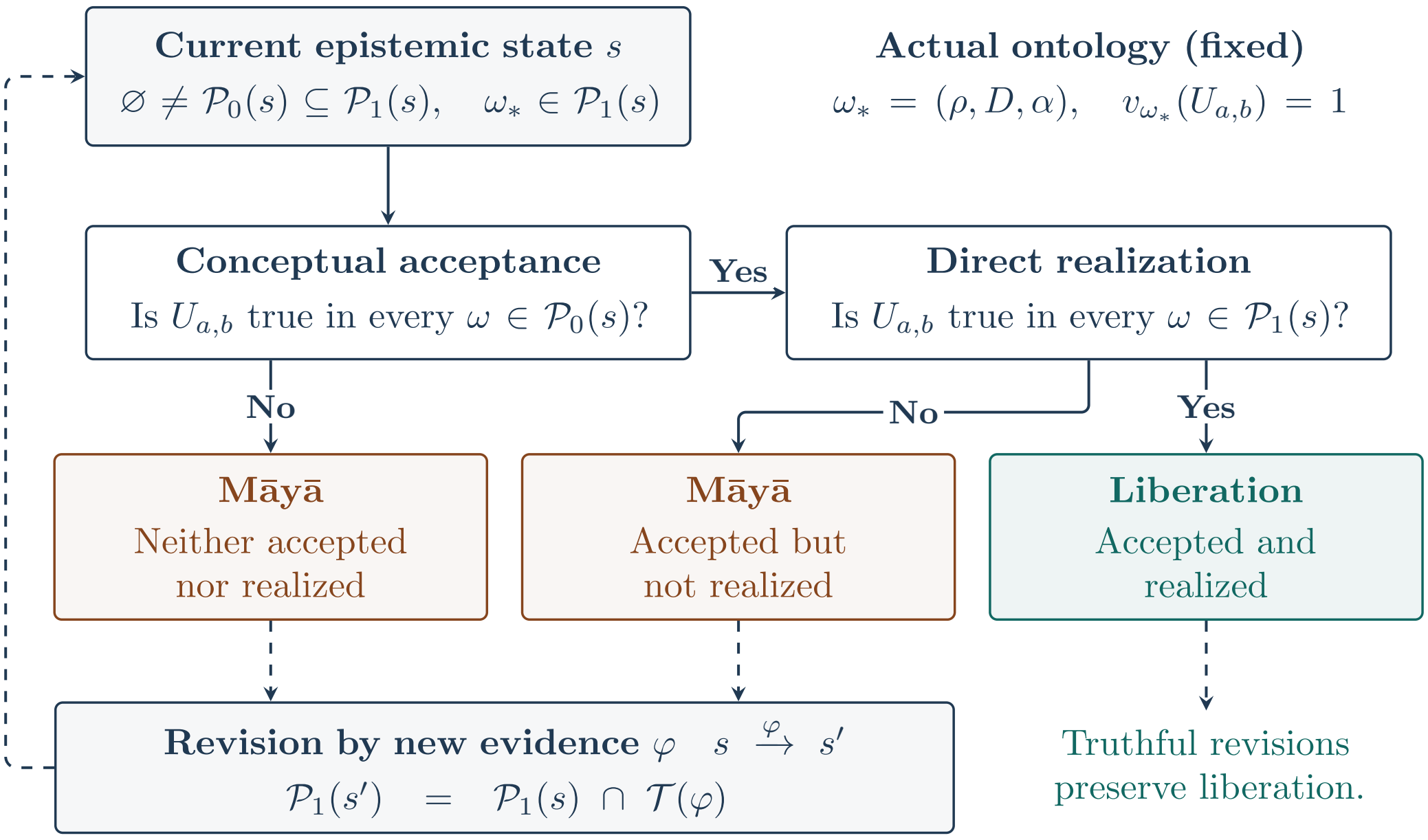

Figure~\ref{fig:logic_framework} summarizes
the relationship between conceptual
acceptance, direct realization, M\={a}y\={a},
liberation, and epistemic revision in our
proposed logical framework.

As can be seen, an individual may either
fail to conceptually accept non-duality
or conceptually accept it without directly
realizing it. In both cases, the individual
remains under the influence of M\={a}y\={a}.
Moreover, according to Axiom~\ref{axiom:inclusion_possibility_sets}, direct
realization without conceptual acceptance
is impossible.

Upon acquiring new evidence, the individual
may revise their epistemic state while the
actual ontology remains unchanged.
As we will prove in Section~\ref{sec:stability_liberation}, once
liberation is attained, it is preserved
under subsequent truthful epistemic revisions.

\subsection{Preservation of Established Knowledge}
\label{sec:preservation_knowledge}

Before investigating the attainability of
liberation, we should verify that our epistemic
revision preserves the epistemic axioms.
Moreover, we would like to investigate whether
an individual can lose previously established
knowledge upon acquiring new knowledge.

\begin{proposition}[Preservation of Epistemic Axioms]
\label{prop:preservation_epistemic_axioms}
Suppose that $s \xrightarrow{\varphi} s'$,
where $s$ satisfies the epistemic axioms and
$v_{\omega_*}(\varphi)=1$.
Then, the revised epistemic state $s'$ also
satisfies the epistemic axioms, i.e.:
\begin{align}
    \varnothing \neq \mathcal{P}_0(s')
    \subseteq \mathcal{P}_1(s'),
    \label{eq:preservation_epistemic_inclusion}\\
    \omega_* \in \mathcal{P}_1(s').
    \label{eq:preservation_actual_ontology}
\end{align}
\end{proposition}

\begin{proof}
As $\omega_* \in \mathcal{P}_1(s)$ and
$v_{\omega_*}(\varphi)=1$, we have:
\begin{align*}
    \omega_* \in
    \mathcal{P}_1(s) \cap \mathcal{T}(\varphi)
    = \mathcal{P}_1(s').
\end{align*}
Therefore, $\mathcal{P}_1(s')$ is nonempty.

To verify Eq.~(\ref{eq:preservation_epistemic_inclusion}),
we consider two cases.

\textit{Case 1:}
If $\mathcal{P}_0(s) \cap \mathcal{T}(\varphi)
\neq \varnothing$, as
$\mathcal{P}_0(s) \subseteq \mathcal{P}_1(s)$,
we have:
\begin{align*}
    \varnothing \neq \mathcal{P}_0(s')
    &= \mathcal{P}_0(s) \cap \mathcal{T}(\varphi) \\
    &\subseteq \mathcal{P}_1(s) \cap
    \mathcal{T}(\varphi) \\
    &= \mathcal{P}_1(s').
\end{align*}

\textit{Case 2:}
If $\mathcal{P}_0(s) \cap \mathcal{T}(\varphi)
= \varnothing$, according to
Eq.~(\ref{eq:revision_level_0}), we have:
\begin{align*}
    \mathcal{P}_0(s') = \mathcal{P}_1(s')
    \neq \varnothing.
\end{align*}
Hence, both epistemic axioms are preserved.
\end{proof}

We now investigate the effect of epistemic
revision on previously established knowledge.

\begin{theorem}[Preservation of Established Knowledge]
\label{thm:preservation_knowledge}
Suppose that $s \xrightarrow{\varphi} s'$.
For every proposition
$\psi \in \mathcal{L}_{\rho,D,\alpha}$, we have:
\begin{align}
    s \models K(\psi;1)
    \implies
    s' \models K(\psi;1).
    \label{eq:preservation_knowledge}
\end{align}
Moreover, the newly established proposition
$\varphi$ is known at the revised epistemic state:
\begin{align}
    s' \models K(\varphi;1).
    \label{eq:acquisition_knowledge}
\end{align}
\end{theorem}

\begin{proof}
Suppose that $s \models K(\psi;1)$.
According to Definition~\ref{def:knowledge_operator},
we have:
\begin{align*}
    \forall \omega \in \mathcal{P}_1(s)
    \qquad v_\omega(\psi)=1.
\end{align*}
According to Eq.~(\ref{eq:revision_level_1}),
we have:
\begin{align*}
    \mathcal{P}_1(s')
    = \mathcal{P}_1(s) \cap \mathcal{T}(\varphi)
    \subseteq \mathcal{P}_1(s).
\end{align*}
Therefore:
\begin{align*}
    \forall \omega \in \mathcal{P}_1(s')
    \qquad v_\omega(\psi)=1.
\end{align*}
Hence, $s' \models K(\psi;1)$.

Moreover, as
$\mathcal{P}_1(s') \subseteq \mathcal{T}(\varphi)$,
we have:
\begin{align*}
    \forall \omega \in \mathcal{P}_1(s')
    \qquad v_\omega(\varphi)=1.
\end{align*}
Hence, $s' \models K(\varphi;1)$.
\end{proof}

An interesting question is whether the same
property holds for conceptual cognition.
In general, the answer is negative.

\begin{example}[Loss of Conceptual Belief]
\label{ex:loss_conceptual_belief}
Consider
Example~\ref{ex:revision_erroneous_self_identification}
and let:
\begin{align*}
    \psi := (\alpha(a)=a).
\end{align*}
Before epistemic revision, we have:
\begin{align*}
    s \models K(\psi;0).
\end{align*}
However, after establishing $\neg\psi$, we have:
\begin{align*}
    s' &\models K(\neg\psi;0), \\
    s' &\not\models K(\psi;0).
\end{align*}
Therefore, in general:
\begin{align}
    s \models K(\psi;0)
    \centernot\implies
    s' \models K(\psi;0).
    \label{eq:non_preservation_conceptual}
\end{align}
\end{example}

According to Theorem~\ref{thm:preservation_knowledge}
and Example~\ref{ex:loss_conceptual_belief},
epistemic revision allows an individual to
correct erroneous conceptual beliefs while
preserving previously established knowledge.
This provides another mathematical distinction
between the two modes of cognition introduced
in our framework.

\subsection{Stability of Liberation}
\label{sec:stability_liberation}

Suppose that an individual has attained liberation.
An important question is whether the individual
can come under the influence of M\={a}y\={a}
again upon acquiring further knowledge.

We investigate this question using the property
of preservation of established knowledge.

\begin{theorem}[Stability of Liberation]
\label{thm:stability_liberation}
Suppose that an empirical individual $a$ has
attained liberation at epistemic state $s$.
For every epistemic revision
$s \xrightarrow{\varphi} s'$, we have:
\begin{align}
    \operatorname{Lib}(s,a)
    \implies
    \operatorname{Lib}(s',a).
    \label{eq:stability_liberation}
\end{align}
\end{theorem}

\begin{proof}
Suppose that $\operatorname{Lib}(s,a)$ holds.
According to
Theorem~\ref{thm:characterization_liberation},
we have:
\begin{align*}
    s \models K(U_{a,b};1).
\end{align*}
According to
Theorem~\ref{thm:preservation_knowledge},
this knowledge is preserved after epistemic
revision:
\begin{align*}
    s' \models K(U_{a,b};1).
\end{align*}
Applying Theorem~\ref{thm:characterization_liberation}
again, we obtain:
\begin{align*}
    \operatorname{Lib}(s',a).
\end{align*}
\end{proof}

We can generalize Theorem~\ref{thm:stability_liberation}
to an arbitrary finite sequence of epistemic
revisions.

\begin{corollary}[Irreversibility of Liberation
Under Epistemic Revision]
\label{corollary:irreversibility_liberation}
Consider a sequence of epistemic revisions:
\begin{align}
    s_0 \xrightarrow{\varphi_1} s_1
    \xrightarrow{\varphi_2} s_2
    \xrightarrow{\varphi_3} \cdots
    \xrightarrow{\varphi_k} s_k.
    \label{eq:sequence_epistemic_revisions}
\end{align}
If an individual attains liberation at some
epistemic state $s_i$, they remain liberated
at every subsequent epistemic state, i.e.:
\begin{align}
    \operatorname{Lib}(s_i,a)
    \implies
    \operatorname{Lib}(s_j,a),
    \qquad \forall\, 0 \leq i \leq j \leq k.
    \label{eq:irreversibility_liberation}
\end{align}
\end{corollary}

\begin{proof}
Repeated application of
Theorem~\ref{thm:stability_liberation} results in:
\begin{align*}
    \operatorname{Lib}(s_i,a)
    &\implies \operatorname{Lib}(s_{i+1},a) \\
    &\implies \cdots \\
    &\implies \operatorname{Lib}(s_j,a).
\end{align*}
\end{proof}

The mathematical intuition behind this result
is that epistemic revision can only reduce or
preserve the set of possible ontologies at
epistemic level $\ell=1$:
\begin{align}
    \mathcal{P}_1(s_0)
    \supseteq \mathcal{P}_1(s_1)
    \supseteq \cdots
    \supseteq \mathcal{P}_1(s_k).
    \label{eq:nested_epistemic_sets}
\end{align}
Once all possible ontologies in which $U_{a,b}$
is false have been eliminated, none of them
can be reintroduced by subsequent epistemic
revisions.

\begin{remark}
The irreversibility of liberation is a consequence
of the epistemic revision rule introduced in
Definition~\ref{def:epistemic_revision}.
Our framework does not currently model the loss
of established knowledge, forgetting, or the
introduction of erroneous information at
epistemic level $\ell=1$.
Therefore, the stability result holds under
the specified assumptions of our framework.
\end{remark}

\subsection{Necessary and Sufficient Conditions for
the Attainability of Liberation}
\label{sec:attainability_liberation}

So far, we have proved that liberation is preserved
under subsequent epistemic revisions. However,
we have not yet investigated whether an individual
can attain liberation starting from an arbitrary
epistemic state.

Suppose that an individual has access to a set
of true propositions which can be established
through epistemic revision. An important question
is whether these propositions provide sufficient
information for attaining liberation.

\begin{definition}[Available Evidence]
\label{def:available_evidence}
Let $\mathcal{E} \subseteq \mathcal{L}_{\rho,D,\alpha}$
denote the set of propositions available to an
individual for epistemic revision, where:
\begin{align}
    \forall \varphi \in \mathcal{E} \qquad
    v_{\omega_*}(\varphi)=1.
    \label{eq:available_evidence}
\end{align}
We refer to $\mathcal{E}$ as the set of
\textit{available evidence}.
\end{definition}

We assume that the propositions in $\mathcal{E}$
can be established in any order.

\begin{definition}[Attainability of Liberation]
\label{def:attainability_liberation}
Liberation is said to be \textit{attainable}
from an epistemic state $s_0$ using the available
evidence $\mathcal{E}$ if there exists a finite
sequence of epistemic revisions:
\begin{align}
    s_0 \xrightarrow{\varphi_1} s_1
    \xrightarrow{\varphi_2} \cdots
    \xrightarrow{\varphi_k} s_k,
    \label{eq:attainability_liberation}
\end{align}
where $\varphi_i \in \mathcal{E}$ for every
$i \in \{1,\ldots,k\}$, such that
$\operatorname{Lib}(s_k,a)$ holds.
We allow $k=0$ if the individual is already
liberated at $s_0$.
\end{definition}

According to
Corollary~\ref{corollary:maya_possible_ontologies},
M\={a}y\={a} persists as long as there exists
at least one possible ontology in
$\mathcal{P}_1(s)$ in which $U_{a,b}$ is false.
Therefore, we define the following set:
\begin{align}
    \mathcal{B}(s,a)
    := \{\omega \in \mathcal{P}_1(s)
    \mid v_\omega(U_{a,b})=0\}.
    \label{eq:ontologies_inconsistent_non_duality}
\end{align}
The set $\mathcal{B}(s,a)$ contains all the
possible ontologies which are inconsistent
with the non-dual identity of individual $a$
as expressed by $U_{a,b}$.

According to
Theorem~\ref{thm:characterization_liberation},
we have:
\begin{align}
    \operatorname{Lib}(s,a)
    \iff \mathcal{B}(s,a)=\varnothing.
    \label{eq:liberation_empty_set}
\end{align}

\begin{theorem}[Attainability of Liberation]
\label{thm:attainability_liberation}
Liberation is attainable from an epistemic
state $s_0$ using the available evidence
$\mathcal{E}$ if and only if:
\begin{align}
    \forall \omega \in \mathcal{B}(s_0,a),
    \quad \exists \varphi \in \mathcal{E}
    \quad \text{such that} \quad
    v_\omega(\varphi)=0.
    \label{eq:condition_attainability_liberation}
\end{align}
\end{theorem}

\begin{proof}
We prove both directions of the equivalence.

$(\Rightarrow)$:
Suppose that liberation is attainable through
a finite sequence of epistemic revisions using
propositions $\varphi_1,\ldots,\varphi_k$
from $\mathcal{E}$.

Repeated application of
Eq.~(\ref{eq:revision_level_1}) results in:
\begin{align}
    \mathcal{P}_1(s_k)
    = \mathcal{P}_1(s_0)
    \cap \bigcap_{i=1}^{k}
    \mathcal{T}(\varphi_i).
    \label{eq:intersection_epistemic_revisions}
\end{align}

Suppose, by contradiction, that there exists
an ontology $\omega \in \mathcal{B}(s_0,a)$
such that:
\begin{align*}
    \forall \varphi \in \mathcal{E}
    \qquad v_\omega(\varphi)=1.
\end{align*}
Therefore, $\omega$ belongs to the truth set
of every proposition used in the sequence of
epistemic revisions. According to
Eq.~(\ref{eq:intersection_epistemic_revisions}),
we have:
\begin{align*}
    \omega \in \mathcal{P}_1(s_k).
\end{align*}
As $v_\omega(U_{a,b})=0$, we obtain:
\begin{align*}
    \mathcal{B}(s_k,a) \neq \varnothing.
\end{align*}
This contradicts the assumption that the
individual is liberated at $s_k$.

$(\Leftarrow)$:
Suppose that
Eq.~(\ref{eq:condition_attainability_liberation})
holds.

As $\mathcal{X}$ and the set of ontological
ranks are finite, the set of possible ontologies
$\Omega$ is also finite. Therefore,
$\mathcal{B}(s_0,a)$ is finite.

Let:
\begin{align*}
    \mathcal{B}(s_0,a)
    = \{\omega_1,\ldots,\omega_m\}.
\end{align*}
For every $\omega_i$, according to our assumption,
there exists a proposition
$\varphi_i \in \mathcal{E}$ such that:
\begin{align*}
    v_{\omega_i}(\varphi_i)=0.
\end{align*}
Consider the following sequence of epistemic
revisions:
\begin{align*}
    s_0 \xrightarrow{\varphi_1} s_1
    \xrightarrow{\varphi_2} \cdots
    \xrightarrow{\varphi_m} s_m.
\end{align*}
Every ontology $\omega_i$ is eliminated by
the corresponding proposition $\varphi_i$,
unless it has already been eliminated by a
previous revision.
Consequently:
\begin{align*}
    \mathcal{B}(s_m,a)=\varnothing.
\end{align*}
According to Eq.~(\ref{eq:liberation_empty_set}),
the individual is liberated at $s_m$.
\end{proof}

Theorem~\ref{thm:attainability_liberation} has
a simple interpretation. For every possible
ontology in which $U_{a,b}$ is false, the
individual should have access to at least one
true proposition that rules out that ontology.

\begin{corollary}[Upper Bound on the Number of
Epistemic Revisions]
\label{corollary:upper_bound_revisions}
If liberation is attainable from $s_0$, it can
be attained through at most
$|\mathcal{B}(s_0,a)|$ epistemic revisions.
\end{corollary}

\begin{proof}
The construction in the proof of
Theorem~\ref{thm:attainability_liberation}
requires at most one epistemic revision for
every ontology in $\mathcal{B}(s_0,a)$.
\end{proof}

\begin{remark}
A single proposition may eliminate several
possible ontologies simultaneously. Therefore,
the minimum number of epistemic revisions
required for liberation may be considerably
smaller than $|\mathcal{B}(s_0,a)|$.
\end{remark}

\subsection{Minimum Number of Epistemic Revisions for Liberation}
\label{sec:minimum_epistemic_revisions}

According to
Corollary~\ref{corollary:upper_bound_revisions},
if liberation is attainable, at most
$|\mathcal{B}(s_0,a)|$ epistemic revisions are
required. However, a single proposition may
eliminate several possible ontologies simultaneously.
What is the minimum number of epistemic
revisions required for liberation?

For every proposition $\varphi \in \mathcal{E}$,
we define the set of ontologies in
$\mathcal{B}(s_0,a)$ eliminated by $\varphi$ as:
\begin{align}
    \mathcal{C}_{\varphi}
    &:= \{\omega \in \mathcal{B}(s_0,a)
    \mid v_\omega(\varphi)=0\}
    \nonumber \\
    &= \mathcal{B}(s_0,a)
    \setminus \mathcal{T}(\varphi).
    \label{eq:eliminated_ontologies}
\end{align}

\begin{theorem}[Minimum Number of Epistemic Revisions for Liberation]
\label{thm:minimum_epistemic_revisions}
Suppose that liberation is attainable from
epistemic state $s_0$ using the available
evidence $\mathcal{E}$.
The minimum number of epistemic revisions
required for liberation, denoted by $k^*$,
is the solution to the following optimization
problem:
\begin{align}
    k^* = \min_{\mathcal{F} \subseteq \mathcal{E}}
    &\quad |\mathcal{F}|
    \nonumber \\
    \text{subject to}
    &\quad \bigcup_{\varphi \in \mathcal{F}}
    \mathcal{C}_{\varphi}
    = \mathcal{B}(s_0,a).
    \label{eq:minimum_epistemic_revisions}
\end{align}
\end{theorem}

\begin{proof}
Consider a finite subset
$\mathcal{F} \subseteq \mathcal{E}$ of propositions
used for epistemic revision.

According to Eq.~(\ref{eq:eliminated_ontologies}),
the set of all ontologies in $\mathcal{B}(s_0,a)$
eliminated by these propositions is:
\begin{align*}
    \bigcup_{\varphi \in \mathcal{F}}
    \mathcal{C}_{\varphi}.
\end{align*}
Therefore, the set of remaining ontologies
inconsistent with $U_{a,b}$ is:
\begin{align*}
    \mathcal{B}(s_k,a)
    = \mathcal{B}(s_0,a)
    \setminus
    \bigcup_{\varphi \in \mathcal{F}}
    \mathcal{C}_{\varphi},
\end{align*}
where $k=|\mathcal{F}|$ and $s_k$ is the
resulting epistemic state.

According to Eq.~(\ref{eq:liberation_empty_set}),
liberation is attained if and only if:
\begin{align*}
    \bigcup_{\varphi \in \mathcal{F}}
    \mathcal{C}_{\varphi}
    = \mathcal{B}(s_0,a).
\end{align*}
As repeating a proposition does not eliminate
any additional ontology at epistemic level
$\ell=1$, minimizing the number of epistemic
revisions is equivalent to minimizing
$|\mathcal{F}|$ subject to this constraint.
\end{proof}

The optimization problem in
Eq.~(\ref{eq:minimum_epistemic_revisions})
is an instance of the \textit{minimum set cover
problem}. In this problem, we have a set of
elements and a collection of its subsets.
The objective is to select the minimum number
of subsets whose union covers all the elements.

\begin{example}[Minimum Number of Epistemic Revisions for Liberation]
\label{ex:minimum_epistemic_revisions}
Suppose that:
\begin{align*}
    \mathcal{B}(s_0,a)
    &= \{\omega_1,\omega_2,\omega_3,
    \omega_4,\omega_5,\omega_6\}, \\
    \mathcal{E}
    &= \{\varphi_1,\varphi_2,\varphi_3\}.
\end{align*}
Assume that the three available propositions
eliminate the following sets of ontologies:
\begin{align*}
    \mathcal{C}_{\varphi_1}
    &= \{\omega_1,\omega_2,\omega_3,\omega_4\}, \\
    \mathcal{C}_{\varphi_2}
    &= \{\omega_1,\omega_2,\omega_5\}, \\
    \mathcal{C}_{\varphi_3}
    &= \{\omega_3,\omega_4,\omega_6\}.
\end{align*}

At first glance, one may prefer to establish
$\varphi_1$ first because it eliminates the
largest number of ontologies.
However, after this revision, we have:
\begin{align*}
    \mathcal{B}(s_1,a) = \{\omega_5,\omega_6\}.
\end{align*}
As $\omega_5$ and $\omega_6$ can only be
eliminated by $\varphi_2$ and $\varphi_3$,
respectively, two additional revisions are
required. Therefore, this approach requires
three epistemic revisions.

On the other hand, we have:
\begin{align*}
    \mathcal{C}_{\varphi_2}
    \cup \mathcal{C}_{\varphi_3}
    = \mathcal{B}(s_0,a).
\end{align*}
Hence, establishing $\varphi_2$ and $\varphi_3$
is sufficient for liberation:
\begin{align*}
    s_0 \xrightarrow{\varphi_2} s_1
    \xrightarrow{\varphi_3} s_2.
\end{align*}
As none of the available propositions can
eliminate all six ontologies individually,
the optimal solution is:
\begin{align*}
    \mathcal{F}^* = \{\varphi_2,\varphi_3\},
    \qquad k^*=2.
\end{align*}
\end{example}

\begin{remark}
The minimum number of epistemic revisions
depends upon the available evidence
$\mathcal{E}$ and what is considered a single
revision. For example, if the conjunction
$\varphi_2 \land \varphi_3$ were itself available
as a single piece of evidence in
Example~\ref{ex:minimum_epistemic_revisions},
liberation could be attained through only one
revision.
\end{remark}

\section{Expressiveness and Limitations of Ontological Knowledge}
\label{sec:expressiveness_ontological_knowledge}

Suppose that an individual knows the exact
ontological rank of every entity and all the
ontological dependence relations between entities.
Moreover, suppose that the individual knows
that Brahman is the only ontologically independent
entity.

Is this knowledge sufficient for the individual
to attain liberation?

In this section, we investigate this question
by studying the expressive power of the logical
languages introduced in our framework.
In particular, we investigate whether knowledge
of the ontological structure of reality is
sufficient for establishing the identity of
\={A}tman and Brahman.

\subsection{Expressiveness of the Ontological Language}
\label{sec:expressiveness_ontological_language}

Recall that the logical language
$\mathcal{L}_{\rho,D}$ contains atomic propositions
of the forms $E_i(x)$ and $D(x,y)$.
The extended logical language
$\mathcal{L}_{\rho,D,\alpha}$ additionally
contains atomic propositions of the form
$\alpha(a)=x$.

An important question is whether the extension
of the logical language was necessary.
In other words, can a proposition of the form
$\alpha(a)=x$ already be expressed using
propositions of the forms $E_i(x)$ and $D(x,y)$
and logical connectives?

To answer this question, we first define what
we mean by the expressiveness of a logical
language.

\begin{definition}[Expressibility of a Proposition]
\label{def:expressibility}
Let $\mathcal{L}_1$ and $\mathcal{L}_2$ be two
logical languages interpreted over the same
set of possible ontologies $\Omega$.
A proposition $\varphi \in \mathcal{L}_2$ is
said to be \textit{expressible} in
$\mathcal{L}_1$ if there exists a proposition
$\psi \in \mathcal{L}_1$ such that:
\begin{align}
    \forall \omega \in \Omega \qquad
    v_\omega(\varphi) = v_\omega(\psi).
    \label{eq:expressibility}
\end{align}
\end{definition}

In other words, even if a proposition is not
explicitly included in a logical language, it
may be possible to express it using other
propositions in that language.

\begin{example}[Expressibility of Exact
Ontological Ranks]
\label{ex:expressibility_exact_ranks}
Although the atomic propositions $E_i(x)$
specify lower bounds on ontological ranks,
we can also express the exact ontological
rank of an entity using these propositions.

For example, suppose that $n=3$. We have:
\begin{align*}
    \rho(x)=0
    &\iff \neg E_1(x), \\
    \rho(x)=1
    &\iff E_1(x) \land \neg E_2(x), \\
    \rho(x)=2
    &\iff E_2(x) \land \neg E_3(x), \\
    \rho(x)=3
    &\iff E_3(x).
\end{align*}
More generally, for a possible ontology
$\omega=(f,d,h)$, the condition $f(x)=i$
is expressed by the following proposition:
\begin{align}
    R_i(x) :=
    \begin{cases}
        \neg E_1(x), & i=0, \\
        E_i(x) \land \neg E_{i+1}(x),
        & 0<i<n, \\
        E_n(x), & i=n.
    \end{cases}
    \label{eq:exact_rank_proposition}
\end{align}
Therefore, for every $i \in \mathcal{R}_n$,
we have:
\begin{align*}
    v_\omega(R_i(x))=1 \iff f(x)=i.
\end{align*}
Hence, the exact ontological rank of every
entity is expressible in $\mathcal{L}_{\rho,D}$.
\end{example}

\begin{example}[Expressibility of Ontological
Independence]
\label{ex:expressibility_independence}
Although $J(x)$ is not an atomic proposition
of $\mathcal{L}_{\rho,D}$, according to
Eq.~(\ref{eq:logical_independence}), we have:
\begin{align*}
    J(x) :=
    E_1(x) \land
    \bigwedge_{y \in \mathcal{X}} \neg D(x,y).
\end{align*}
Therefore, ontological independence is
expressible in $\mathcal{L}_{\rho,D}$.

Similarly, according to
Eq.~(\ref{eq:proposition_unique_brahman}),
the uniqueness of the ontological independence
of Brahman is expressible in this language:
\begin{align*}
    U_b :=
    J(b) \land
    \bigwedge_{x \in \mathcal{X}\setminus\{b\}}
    \neg J(x).
\end{align*}
\end{example}

The above examples show that
$\mathcal{L}_{\rho,D}$ is sufficiently expressive
to describe exact ontological ranks, ontological
dependence, ontological independence, and the
uniqueness of ultimate reality under our
ontological axioms.

It remains to investigate whether the identity
of the true Self can also be expressed in this
language.

\subsection{Inexpressibility of the Identity of the True Self}
\label{sec:inexpressibility_true_self}

Before investigating the expressibility of the
identity of \={A}tman and Brahman, we establish
the following lemma.

\begin{lemma}[Invariance of Ontological Propositions]
\label{lemma:invariance_ontological_propositions}
Consider two possible ontologies:
\begin{equation}\label{eq:ontologies_different_self}
\begin{aligned}
\omega_1 &= (f,d,h_1), \\
    \omega_2 &= (f,d,h_2),
\end{aligned}
\end{equation}
which have identical ontological rank functions
and dependence relations but possibly different
true Self functions.
For every proposition
$\varphi \in \mathcal{L}_{\rho,D}$, we have:
\begin{align}
    v_{\omega_1}(\varphi)
    = v_{\omega_2}(\varphi).
    \label{eq:invariance_ontological_propositions}
\end{align}
\end{lemma}

\begin{proof}
We prove the lemma by \textit{structural induction}.
In this method of proof, we first establish
the desired property for atomic propositions.
We then show that the property is preserved
when constructing more complex propositions
using logical connectives.

\textit{Base Case:}
Consider an atomic proposition $E_i(x)$.
As both ontologies have the same ontological
rank function $f$, we have:
\begin{align*}
    v_{\omega_1}(E_i(x))
    &= \mathbb{I}\{f(x) \geq i\} \\
    &= v_{\omega_2}(E_i(x)).
\end{align*}
Similarly, as both ontologies have the same
dependence relation $d$, we have:
\begin{align*}
    v_{\omega_1}(D(x,y))
    &= \mathbb{I}\{(x,y) \in d\} \\
    &= v_{\omega_2}(D(x,y)).
\end{align*}
Therefore, the desired property holds for
every atomic proposition in
$\mathcal{L}_{\rho,D}$.

\textit{Induction Step:}
Suppose that the desired property holds for
two propositions $\varphi$ and $\psi$, i.e.:
\begin{align*}
    v_{\omega_1}(\varphi)
    &= v_{\omega_2}(\varphi), \\
    v_{\omega_1}(\psi)
    &= v_{\omega_2}(\psi).
\end{align*}
For negation, we have:
\begin{align*}
    v_{\omega_1}(\neg\varphi)
    &= 1-v_{\omega_1}(\varphi) \\
    &= 1-v_{\omega_2}(\varphi) \\
    &= v_{\omega_2}(\neg\varphi).
\end{align*}
For conjunction, we have:
\begin{align*}
    v_{\omega_1}(\varphi \land \psi)
    &= v_{\omega_1}(\varphi)
    v_{\omega_1}(\psi) \\
    &= v_{\omega_2}(\varphi)
    v_{\omega_2}(\psi) \\
    &= v_{\omega_2}(\varphi \land \psi).
\end{align*}
As every proposition in $\mathcal{L}_{\rho,D}$
can be constructed from atomic propositions
using negation and conjunction, the result
follows by structural induction.
\end{proof}

According to
Lemma~\ref{lemma:invariance_ontological_propositions},
changing the true Self function while keeping
the ontological rank function and dependence
relation fixed does not change the truth value
of any proposition in $\mathcal{L}_{\rho,D}$,
regardless of how complex the proposition is.

We now use this lemma to establish the following
theorem.

\begin{theorem}[Inexpressibility of the Identity
of \={A}tman and Brahman]
\label{thm:inexpressibility_true_self}
For every empirical individual $a \in \mathcal{A}$,
the proposition $\alpha(a)=b$ is not expressible
in $\mathcal{L}_{\rho,D}$ over the set of possible
ontologies $\Omega$. In other words:
\begin{align}
    \nexists \varphi \in \mathcal{L}_{\rho,D}
    \quad \text{such that} \quad
    \forall \omega \in \Omega,
    \quad
    v_\omega(\varphi)
    = v_\omega(\alpha(a)=b).
    \label{eq:inexpressibility_true_self}
\end{align}
\end{theorem}

\begin{proof}
Suppose, by contradiction, that there exists
a proposition $\varphi \in \mathcal{L}_{\rho,D}$
such that:
\begin{align*}
    \forall \omega \in \Omega \qquad
    v_\omega(\varphi)
    = v_\omega(\alpha(a)=b).
\end{align*}
Consider two possible ontologies:
\begin{align*}
    \omega_1 &= (\rho,D,h_1), \\
    \omega_2 &= (\rho,D,h_2),
\end{align*}
where:
\begin{align*}
    h_1(a)=b, \qquad h_2(a)=a.
\end{align*}
As $a \neq b$, we have:
\begin{align*}
    v_{\omega_1}(\alpha(a)=b) &= 1, \\
    v_{\omega_2}(\alpha(a)=b) &= 0.
\end{align*}
Therefore, according to our assumption:
\begin{align*}
    v_{\omega_1}(\varphi) &= 1, \\
    v_{\omega_2}(\varphi) &= 0.
\end{align*}
However, according to
Lemma~\ref{lemma:invariance_ontological_propositions},
as the two ontologies have identical ontological
rank functions and dependence relations, we
must have:
\begin{align*}
    v_{\omega_1}(\varphi)
    = v_{\omega_2}(\varphi).
\end{align*}
This is a contradiction, completing the proof.
\end{proof}

\begin{corollary}[Strict Increase in Expressive Power]
\label{corollary:strict_expressive_power}
The logical language
$\mathcal{L}_{\rho,D,\alpha}$ is strictly more
expressive than $\mathcal{L}_{\rho,D}$ over
$\Omega$.
\end{corollary}

\begin{proof}
Every proposition in $\mathcal{L}_{\rho,D}$
also belongs to $\mathcal{L}_{\rho,D,\alpha}$.
However, according to
Theorem~\ref{thm:inexpressibility_true_self},
the proposition $\alpha(a)=b$ belongs to
$\mathcal{L}_{\rho,D,\alpha}$ and is not
expressible in $\mathcal{L}_{\rho,D}$.
\end{proof}

\begin{remark}
Theorem~\ref{thm:inexpressibility_true_self}
does not contradict
Theorem~\ref{thm:identity_atman_brahman}.

In Theorem~\ref{thm:identity_atman_brahman},
we proved the identity of \={A}tman and Brahman
under the proposed ontological axioms, including
the axioms of limiting qualifications.

In Theorem~\ref{thm:inexpressibility_true_self},
we investigated expressibility over all possible
ontologies, including those which may violate
some of these axioms. Such ontologies are
included in our framework to allow the
representation of erroneous cognition.
\end{remark}

\subsection{Epistemic Indistinguishability}
\label{sec:epistemic_indistinguishability}

Suppose that an individual has access to a
logical language $\mathcal{L}$ for acquiring
knowledge about reality.
If two possible ontologies agree on the truth
value of every proposition in $\mathcal{L}$,
the individual cannot distinguish between them
using propositions from this language.

\begin{definition}[Epistemic Indistinguishability]
\label{def:epistemic_indistinguishability}
Two possible ontologies $\omega_1$ and $\omega_2$
are said to be \textit{epistemically indistinguishable}
with respect to a logical language $\mathcal{L}$,
denoted by $\omega_1 \equiv_{\mathcal{L}} \omega_2$,
if and only if:
\begin{align}
    \omega_1 \equiv_{\mathcal{L}} \omega_2
    \iff
    \forall \varphi \in \mathcal{L},
    \quad v_{\omega_1}(\varphi)
    = v_{\omega_2}(\varphi).
    \label{eq:epistemic_indistinguishability}
\end{align}
\end{definition}

The following theorem provides a necessary
and sufficient condition for the epistemic
indistinguishability of two possible ontologies
with respect to $\mathcal{L}_{\rho,D}$.

\begin{theorem}[Characterization of Epistemic
Indistinguishability]
\label{thm:epistemic_indistinguishability}
Consider two possible ontologies
$\omega_1=(f_1,d_1,h_1)$ and
$\omega_2=(f_2,d_2,h_2)$.
We have:
\begin{align}
    \omega_1 \equiv_{\mathcal{L}_{\rho,D}} \omega_2
    \iff
    (f_1=f_2) \land (d_1=d_2).
    \label{eq:characterization_indistinguishability}
\end{align}
\end{theorem}

\begin{proof}
We prove both directions of the equivalence.

$(\Rightarrow)$:
Suppose that
$\omega_1 \equiv_{\mathcal{L}_{\rho,D}} \omega_2$.
For an arbitrary entity $x \in \mathcal{X}$,
let $i=f_1(x)$.
According to Eq.~(\ref{eq:exact_rank_proposition}),
we have:
\begin{align*}
    v_{\omega_1}(R_i(x))=1.
\end{align*}
As $R_i(x) \in \mathcal{L}_{\rho,D}$, according
to Definition~\ref{def:epistemic_indistinguishability},
we obtain:
\begin{align*}
    v_{\omega_2}(R_i(x))=1.
\end{align*}
Therefore, $f_2(x)=i=f_1(x)$.
As $x$ was chosen arbitrarily, we have $f_1=f_2$.

Similarly, for every $x,y \in \mathcal{X}$,
we have:
\begin{align*}
    (x,y) \in d_1
    &\iff v_{\omega_1}(D(x,y))=1 \\
    &\iff v_{\omega_2}(D(x,y))=1 \\
    &\iff (x,y) \in d_2.
\end{align*}
Therefore, $d_1=d_2$.

$(\Leftarrow)$:
Suppose that $f_1=f_2$ and $d_1=d_2$.
According to
Lemma~\ref{lemma:invariance_ontological_propositions},
we have:
\begin{align*}
    \forall \varphi \in \mathcal{L}_{\rho,D}
    \qquad
    v_{\omega_1}(\varphi)
    = v_{\omega_2}(\varphi).
\end{align*}
Hence, $\omega_1 \equiv_{\mathcal{L}_{\rho,D}}
\omega_2$.
\end{proof}

An interesting consequence of
Theorem~\ref{thm:epistemic_indistinguishability}
is that two distinct possible ontologies can
be epistemically indistinguishable.

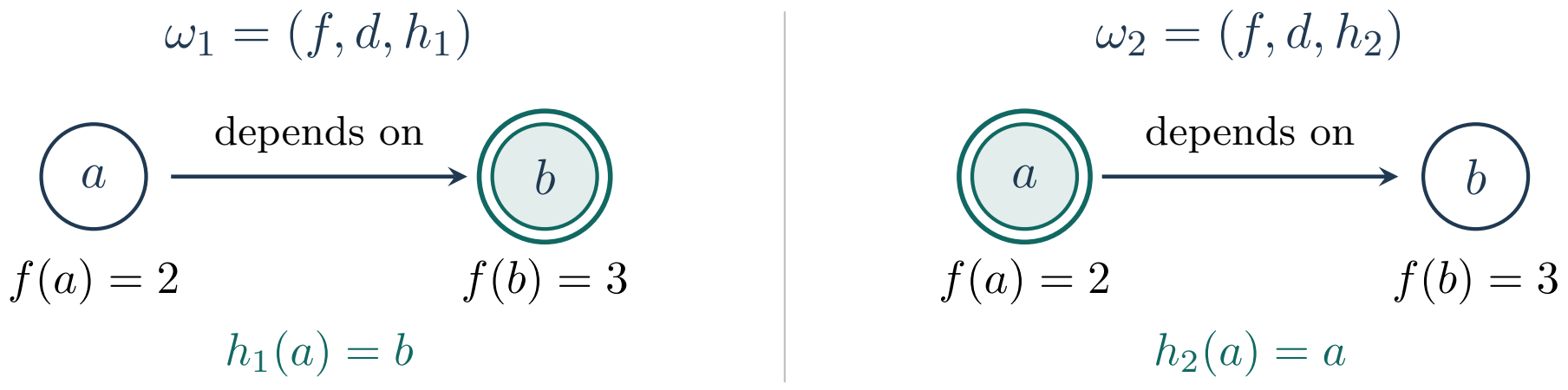
\begin{figure}[htbp]
\centering
\begingroup
\definecolor{selfink}{HTML}{203952}
\definecolor{selfteal}{HTML}{116862}
\begin{tikzpicture}[x=1cm,y=1cm,font=\small,
  entity/.style={circle,draw=selfink,line width=.8pt,minimum size=8mm,
    text=selfink,inner sep=0pt,font=\normalsize},
  marked/.style={entity,fill=selfteal!12,draw=selfteal},
  ground/.style={->,>=stealth,draw=selfink,line width=.85pt},
  ring/.style={draw=selfteal,line width=1.05pt}]
  \foreach \m/\x in {1/-3.55,2/3.55}{
    \begin{scope}[shift={(\x,0)}]
      \node[font=\normalsize,text=selfink] at (0,1.08) {$\omega_{\m}=(f,d,h_{\m})$};
      \ifnum\m=1
        \node[entity] at (-1.72,0) {$a$};
        \node[marked] at (1.72,0) {$b$};
        \draw[ring] (1.72,0) circle (.5);
        \node[text=selfteal] at (0,-1.35) {$h_1(a)=b$};
      \else
        \node[marked] at (-1.72,0) {$a$};
        \node[entity] at (1.72,0) {$b$};
        \draw[ring] (-1.72,0) circle (.5);
        \node[text=selfteal] at (0,-1.35) {$h_2(a)=a$};
      \fi
      \draw[ground] (-1.13,0) -- (1.13,0)
         node[midway,above=1pt,font=\footnotesize] {depends on};
      \node at (-1.72,-.8) {$f(a)=2$};
      \node at (1.72,-.8) {$f(b)=3$};
    \end{scope}
  }
  \draw[black!25] (0,-1.57) -- (0,1.26);
\end{tikzpicture}
\endgroup
\caption{The double circle denotes the true Self of $a$ in each possible
ontology. The ranks and the dependence relation are the same in both
ontologies. Hence, no proposition in $\mathcal L_{\rho,D}$ can
distinguish them.}
\label{fig:true_self}
\end{figure}

\begin{example}
\label{ex:epistemic_indistinguishability}
Consider two possible ontologies
$\omega_1$ and $\omega_2$ with:
\begin{align*}
    \mathcal{X}=\{a,b\}, \qquad
    \mathcal{A}=\{a\}, \qquad n=3.
\end{align*}


The two possible ontologies are illustrated
in Figure~\ref{fig:true_self}.
In this figure, an arrow from entity $a$
to entity $b$ represents the ontological
dependence of $a$ upon $b$. Moreover,
the double circle denotes the true Self
of individual $a$.

As can be seen, the two ontologies have
identical ontological rank functions and
dependence relations, i.e.:
\begin{align*}
    f_1 = f_2, \qquad d_1 = d_2.
\end{align*}
However, they differ in their true Self
functions:
\begin{align*}
    h_1(a) = b, \qquad h_2(a) = a.
\end{align*}

According to
Theorem~\ref{thm:epistemic_indistinguishability},
we have:
\begin{align*}
    \omega_1 \equiv_{\mathcal{L}_{\rho,D}} \omega_2.
\end{align*}
However, as:
\begin{align*}
    v_{\omega_1}(\alpha(a)=b) &= 1, \\
    v_{\omega_2}(\alpha(a)=b) &= 0,
\end{align*}
we have:
\begin{align*}
    \omega_1 \not\equiv_{\mathcal{L}_{\rho,D,\alpha}}
    \omega_2.
\end{align*}
Therefore, the two ontologies become distinguishable
upon extending the logical language to include
propositions about the true Self.
\end{example}

We now investigate the relationship between
epistemic indistinguishability and epistemic
revision.

\begin{proposition}[Preservation of Indistinguishable
Ontologies Under Epistemic Revision]
\label{prop:preservation_indistinguishable_ontologies}
Suppose that $\omega \in \mathcal{P}_1(s_0)$
and:
\begin{align*}
    \omega \equiv_{\mathcal{L}} \omega_*.
\end{align*}
Then, for every finite sequence of epistemic
revisions using true propositions from
$\mathcal{L}$, we have:
\begin{align}
    \omega \in \mathcal{P}_1(s_k).
    \label{eq:preservation_indistinguishable_ontologies}
\end{align}
\end{proposition}

\begin{proof}
Consider an arbitrary sequence of epistemic
revisions:
\begin{align*}
    s_0 \xrightarrow{\varphi_1} s_1
    \xrightarrow{\varphi_2} \cdots
    \xrightarrow{\varphi_k} s_k,
\end{align*}
where $\varphi_i \in \mathcal{L}$ and
$v_{\omega_*}(\varphi_i)=1$ for every $i$.

As $\omega \equiv_{\mathcal{L}} \omega_*$, we have:
\begin{align*}
    v_\omega(\varphi_i)
    = v_{\omega_*}(\varphi_i)=1,
    \qquad \forall i \in \{1,\ldots,k\}.
\end{align*}
Therefore, according to
Eq.~(\ref{eq:intersection_epistemic_revisions}):
\begin{align*}
    \omega \in \mathcal{P}_1(s_0)
    \cap \bigcap_{i=1}^{k}\mathcal{T}(\varphi_i)
    = \mathcal{P}_1(s_k).
\end{align*}
\end{proof}

In other words, if a possible ontology is
epistemically indistinguishable from the actual
ontology with respect to a logical language,
no amount of truthful epistemic revision using
that language can eliminate it.

\subsection{Impossibility of Self-Realization Through
Ontological Knowledge Alone}
\label{sec:impossibility_ontological_knowledge}

We are now ready to address the question raised
at the beginning of this section.
Can an individual possess complete knowledge
of the ontological structure of reality and
still be under the influence of M\={a}y\={a}?

We first define what we mean by complete
ontological knowledge.

\begin{definition}[Complete Ontological Knowledge]
\label{def:complete_ontological_knowledge}
An individual possesses \textit{complete ontological
knowledge} at epistemic state $s$ if they know
every true proposition in $\mathcal{L}_{\rho,D}$,
i.e.:
\begin{align}
    \forall \varphi \in \mathcal{L}_{\rho,D}
    \qquad
    v_{\omega_*}(\varphi)=1
    \implies s \models K(\varphi;1).
    \label{eq:complete_ontological_knowledge}
\end{align}
\end{definition}

According to this definition, an individual
with complete ontological knowledge knows the
exact ontological rank of every entity, every
ontological dependence relation, and the
uniqueness of ultimate reality.

\begin{theorem}[Impossibility of Self-Realization
Through Ontological Knowledge Alone]
\label{thm:impossibility_ontological_knowledge}
Let $\omega_*=(\rho,D,\alpha)$ be the actual
ontology. Suppose that the initial epistemic
state $s_0$ of an individual $a$ satisfies:
\begin{align}
    \exists \omega'=(\rho,D,h)
    \in \mathcal{P}_1(s_0)
    \qquad \text{such that} \qquad
    h(a) \neq b.
    \label{eq:condition_impossibility_liberation}
\end{align}
Then, liberation is unattainable through any
finite sequence of epistemic revisions using
only true propositions from
$\mathcal{L}_{\rho,D}$.
\end{theorem}

\begin{proof}
As $\omega_*$ and $\omega'$ have identical
ontological rank functions and dependence
relations, according to
Theorem~\ref{thm:epistemic_indistinguishability},
we have:
\begin{align*}
    \omega' \equiv_{\mathcal{L}_{\rho,D}} \omega_*.
\end{align*}
Consider an arbitrary sequence of epistemic
revisions:
\begin{align*}
    s_0 \xrightarrow{\varphi_1} s_1
    \xrightarrow{\varphi_2} \cdots
    \xrightarrow{\varphi_k} s_k,
\end{align*}
where $\varphi_i \in \mathcal{L}_{\rho,D}$
and $v_{\omega_*}(\varphi_i)=1$ for every $i$.

According to
Proposition~\ref{prop:preservation_indistinguishable_ontologies},
we have:
\begin{align*}
    \omega' \in \mathcal{P}_1(s_k).
\end{align*}
However, as $h(a) \neq b$, we have:
\begin{align*}
    v_{\omega'}(\alpha(a)=b)=0.
\end{align*}
Consequently, according to
Eq.~(\ref{eq:proposition_non_dual_self}):
\begin{align*}
    v_{\omega'}(U_{a,b})=0.
\end{align*}
Therefore:
\begin{align*}
    s_k \not\models K(U_{a,b};1).
\end{align*}
According to
Theorem~\ref{thm:characterization_liberation},
we obtain:
\begin{align*}
    \neg \operatorname{Lib}(s_k,a).
\end{align*}
As the sequence of epistemic revisions was
chosen arbitrarily, the result follows.
\end{proof}

\begin{corollary}[Insufficiency of Complete
Ontological Knowledge]
\label{corollary:insufficiency_complete_knowledge}
Complete ontological knowledge is not sufficient
for liberation.
\end{corollary}

\begin{proof}
Consider an epistemic state $s$ such that:
\begin{align*}
    \mathcal{P}_0(s)
    = \mathcal{P}_1(s)
    = \{\omega_*,\omega'\},
\end{align*}
where $\omega'$ satisfies
Eq.~(\ref{eq:condition_impossibility_liberation}).

According to
Lemma~\ref{lemma:invariance_ontological_propositions},
we have:
\begin{align*}
    \forall \varphi \in \mathcal{L}_{\rho,D}
    \qquad
    v_{\omega_*}(\varphi)=v_{\omega'}(\varphi).
\end{align*}
Therefore, every true proposition in
$\mathcal{L}_{\rho,D}$ is known by the individual,
satisfying
Definition~\ref{def:complete_ontological_knowledge}.

However, as $v_{\omega'}(U_{a,b})=0$, we have:
\begin{align*}
    \neg \operatorname{Lib}(s,a).
\end{align*}
Hence, the individual possesses complete
ontological knowledge while remaining under
the influence of M\={a}y\={a}.
\end{proof}

\begin{remark}
The above result has an interesting philosophical
interpretation. An individual may know that
Brahman is the only ontologically independent
entity and that every empirical individual
depends upon Brahman. They may even know their
own exact ontological rank and all their
ontological dependence relations.
Nevertheless, they may fail to realize that
their own true Self is Brahman. Mathematically,
the following situation is possible:
\begin{equation}\label{eq:knowledge_without_self_realization}
\begin{aligned}
s &\models K(U_b;1), \\
    s &\not\models K(\alpha(a)=b;1).
\end{aligned}
\end{equation}
This establishes a distinction between knowledge
of the structure of reality and knowledge of
one's own true identity.
\end{remark}

\subsection{Characterization of Attainability Through
Epistemic Distinguishability}
\label{sec:attainability_distinguishability}

In the previous subsection, we investigated the
limitations of the logical language
$\mathcal{L}_{\rho,D}$ for attaining liberation.
We now generalize our result to an arbitrary
logical language $\mathcal{L}$ interpreted
over $\Omega$.

Suppose that $\mathcal{L}$ is closed under
negation, i.e.:
\begin{align}
    \varphi \in \mathcal{L}
    \implies \neg\varphi \in \mathcal{L}.
    \label{eq:closure_negation}
\end{align}
Moreover, suppose that every true proposition
in $\mathcal{L}$ is available to the individual
for epistemic revision.
Therefore, the set of available evidence is:
\begin{align}
    \mathcal{E}_{\mathcal{L}}
    := \{\varphi \in \mathcal{L}
    \mid v_{\omega_*}(\varphi)=1\}.
    \label{eq:available_evidence_language}
\end{align}

For an arbitrary logical language
$\mathcal{L}$ interpreted over $\Omega$,
we extend the definitions of truth sets,
available evidence, and epistemic revision
introduced in Section~\ref{sec:epistemic_revision_liberation} to the propositions
of $\mathcal{L}$ in the same manner.

\begin{theorem}[Characterization of Attainability
Through Epistemic Distinguishability]
\label{thm:attainability_distinguishability}
Liberation is attainable from an epistemic
state $s_0$ using $\mathcal{E}_{\mathcal{L}}$
if and only if every ontology in
$\mathcal{B}(s_0,a)$ is epistemically
distinguishable from the actual ontology
with respect to $\mathcal{L}$, i.e.:
\begin{align}
    \forall \omega \in \mathcal{B}(s_0,a)
    \qquad
    \omega \not\equiv_{\mathcal{L}} \omega_*.
    \label{eq:attainability_distinguishability}
\end{align}
\end{theorem}

\begin{proof}
We prove both directions of the equivalence.

$(\Rightarrow)$:
Suppose that liberation is attainable using
$\mathcal{E}_{\mathcal{L}}$.
According to
Theorem~\ref{thm:attainability_liberation},
for every $\omega \in \mathcal{B}(s_0,a)$,
there exists a proposition
$\varphi \in \mathcal{E}_{\mathcal{L}}$
such that:
\begin{align*}
    v_\omega(\varphi)=0.
\end{align*}
On the other hand, according to
Eq.~(\ref{eq:available_evidence_language}),
we have:
\begin{align*}
    v_{\omega_*}(\varphi)=1.
\end{align*}
Therefore, there exists a proposition in
$\mathcal{L}$ whose truth values differ in
$\omega$ and $\omega_*$.
Hence:
\begin{align*}
    \omega \not\equiv_{\mathcal{L}} \omega_*.
\end{align*}

$(\Leftarrow)$:
Suppose that
Eq.~(\ref{eq:attainability_distinguishability})
holds.
Consider an arbitrary ontology
$\omega \in \mathcal{B}(s_0,a)$.
According to
Definition~\ref{def:epistemic_indistinguishability},
there exists a proposition $\varphi \in \mathcal{L}$
such that:
\begin{align*}
    v_\omega(\varphi)
    \neq v_{\omega_*}(\varphi).
\end{align*}
We consider two cases.

\textit{Case 1:}
If $v_{\omega_*}(\varphi)=1$ and
$v_\omega(\varphi)=0$, then $\varphi$ is an
available proposition which eliminates $\omega$.

\textit{Case 2:}
If $v_{\omega_*}(\varphi)=0$ and
$v_\omega(\varphi)=1$, we consider the negation
of $\varphi$.
As $\mathcal{L}$ is closed under negation,
$\neg\varphi \in \mathcal{L}$ and:
\begin{align*}
    v_{\omega_*}(\neg\varphi) &= 1, \\
    v_\omega(\neg\varphi) &= 0.
\end{align*}
Therefore, $\neg\varphi$ is an available
proposition which eliminates $\omega$.

Hence, in both cases, for every ontology in
$\mathcal{B}(s_0,a)$, there exists an available
proposition which eliminates it.
According to
Theorem~\ref{thm:attainability_liberation},
liberation is attainable.
\end{proof}

We can provide an equivalent characterization
of the above theorem using the concept of an
equivalence class.

\begin{definition}[Epistemic Equivalence Class]
\label{def:epistemic_equivalence_class}
The epistemic equivalence class of an ontology
$\omega$ with respect to a logical language
$\mathcal{L}$ is defined as:
\begin{align}
    [\omega]_{\mathcal{L}}
    := \{\omega' \in \Omega \mid
    \omega' \equiv_{\mathcal{L}} \omega\}.
    \label{eq:epistemic_equivalence_class}
\end{align}
\end{definition}

In other words, $[\omega]_{\mathcal{L}}$ contains
all the ontologies which cannot be distinguished
from $\omega$ using propositions in
$\mathcal{L}$.

\begin{corollary}
\label{corollary:attainability_equivalence_class}
Liberation is attainable from $s_0$ using
$\mathcal{E}_{\mathcal{L}}$ if and only if:
\begin{align}
    \mathcal{P}_1(s_0)
    \cap [\omega_*]_{\mathcal{L}}
    \subseteq \mathcal{T}(U_{a,b}).
    \label{eq:attainability_equivalence_class}
\end{align}
\end{corollary}

\begin{proof}
According to
Theorem~\ref{thm:attainability_distinguishability},
liberation is attainable if and only if:
\begin{align*}
    \mathcal{B}(s_0,a)
    \cap [\omega_*]_{\mathcal{L}}
    = \varnothing.
\end{align*}
According to
Eq.~(\ref{eq:ontologies_inconsistent_non_duality}),
we have:
\begin{align*}
    \mathcal{B}(s_0,a)
    = \mathcal{P}_1(s_0)
    \setminus \mathcal{T}(U_{a,b}).
\end{align*}
Substituting this expression into the previous
equation results in:
\begin{align*}
    \mathcal{P}_1(s_0)
    \cap [\omega_*]_{\mathcal{L}}
    \subseteq \mathcal{T}(U_{a,b}).
\end{align*}
\end{proof}

\begin{remark}
According to
Eq.~(\ref{eq:attainability_equivalence_class}),
the logical language does not need to distinguish
the actual ontology from every other possible
ontology for liberation to be attainable.

It is sufficient to distinguish the actual
ontology from those initially possible ontologies
in which $U_{a,b}$ is false.
The remaining indistinguishable ontologies
may differ in other aspects of reality as long
as they agree on the truth of $U_{a,b}$.

This result also explains mathematically why
omniscience is not necessary for liberation,
as discussed in
Remark~\ref{remark:liberation_omniscience}.
\end{remark}

\subsection{Ontological Independence as a Bridge
to Self-Realization}
\label{sec:independence_self_realization}

In Theorem~\ref{thm:impossibility_ontological_knowledge},
we established that, under certain initial
epistemic conditions, complete ontological
knowledge is insufficient for liberation.
A natural question is what additional knowledge
about the true Self is sufficient for an
individual to attain liberation.

Suppose that an individual knows that their
true Self is ontologically independent but
does not yet know the identity of their true
Self. We investigate whether this knowledge,
together with the knowledge of the uniqueness
of ontological independence, is sufficient
for self-realization.

\begin{definition}[Ontological Independence of
the True Self]
\label{def:independence_true_self}
For an empirical individual $a \in \mathcal{A}$,
we define the following proposition:
\begin{align}
    H_a :=
    \bigvee_{x \in \mathcal{X}}
    \big((\alpha(a)=x) \land J(x)\big).
    \label{eq:independence_true_self}
\end{align}
\end{definition}

In other words, $H_a$ states that there exists
an ontologically independent entity which is
identical to the true Self of individual $a$.

The proposition $H_a$ specifies a property of
the true Self without explicitly specifying
its identity.

\begin{theorem}[Characterization of Non-Dual
Identity Through Ontological Independence]
\label{thm:identity_through_independence}
The proposition $U_{a,b}$ is logically equivalent
to the conjunction of $U_b$ and $H_a$:
\begin{align}
    U_{a,b} \equiv U_b \land H_a,
    \label{eq:identity_through_independence}
\end{align}
where logical equivalence means that the two
sides have identical truth values in every
possible ontology $\omega \in \Omega$.
\end{theorem}

\begin{proof}
Consider an arbitrary possible ontology
$\omega=(f,d,h)$.
We prove both directions of the equivalence.

$(\Rightarrow)$:
Suppose that $v_\omega(U_{a,b})=1$.
According to
Eq.~(\ref{eq:proposition_non_dual_self}), we have:
\begin{align*}
    v_\omega(U_b)=1
    \qquad \text{and} \qquad h(a)=b.
\end{align*}
As $v_\omega(U_b)=1$, Brahman is ontologically
independent in $\omega$, i.e.:
\begin{align*}
    v_\omega(J(b))=1.
\end{align*}
Therefore, the term corresponding to $x=b$
in Eq.~(\ref{eq:independence_true_self}) is true.
Hence:
\begin{align*}
    v_\omega(U_b \land H_a)=1.
\end{align*}

$(\Leftarrow)$:
Suppose that $v_\omega(U_b \land H_a)=1$.
As $v_\omega(H_a)=1$, there exists an entity
$x \in \mathcal{X}$ such that:
\begin{align*}
    h(a)=x
    \qquad \text{and} \qquad
    v_\omega(J(x))=1.
\end{align*}
On the other hand, as $v_\omega(U_b)=1$,
Brahman is the only ontologically independent
entity in $\omega$.
Therefore, $x=b$ and, consequently:
\begin{align*}
    h(a)=b.
\end{align*}
According to
Eq.~(\ref{eq:proposition_non_dual_self}),
we obtain $v_\omega(U_{a,b})=1$.

As $\omega$ was chosen arbitrarily, the
equivalence holds over $\Omega$.
\end{proof}

We can now provide an alternative characterization
of liberation in terms of ontological independence.

\begin{corollary}[Liberation Through Knowledge
of Ontological Independence]
\label{corollary:liberation_independence}
An empirical individual $a$ is liberated at
epistemic state $s$ if and only if:
\begin{align}
    \operatorname{Lib}(s,a)
    \iff
    \big(s \models K(U_b;1)\big)
    \land
    \big(s \models K(H_a;1)\big).
    \label{eq:liberation_independence}
\end{align}
\end{corollary}

\begin{proof}
According to
Theorems~\ref{thm:characterization_liberation}
and~\ref{thm:identity_through_independence},
and the conjunction property of the knowledge
operator, we have:
\begin{align*}
    \operatorname{Lib}(s,a)
    &\iff s \models K(U_{a,b};1) \\
    &\iff s \models K(U_b \land H_a;1) \\
    &\iff \big(s \models K(U_b;1)\big)
    \land \big(s \models K(H_a;1)\big).
\end{align*}
\end{proof}

\begin{example}[Self-Realization Through
Ontological Independence]
\label{ex:self_realization_independence}
Consider an epistemic state $s$ such that:
\begin{align*}
    \mathcal{P}_1(s)=\{\omega_1,\omega_2\},
\end{align*}
where $\omega_1=\omega_*$ is the actual ontology.
Suppose that $\mathcal{X}=\{a,b,c\}$ and the
two possible ontologies have the properties
given in Table~\ref{table:self_realization_independence}.

\begin{table}[ht]
    \centering
    \caption{Two possible ontologies in which
    the true Self is ontologically independent.}
    \label{table:self_realization_independence}
    \begin{tabular}{c|cc}
        \hline
        & $\omega_1$ & $\omega_2$ \\
        \hline
        Ontological rank of $a$ & $2$ & $2$ \\
        Ontological rank of $b$ & $3$ & $2$ \\
        Ontological rank of $c$ & $2$ & $3$ \\
        Dependence relation
        & $\{(a,b),(c,b)\}$
        & $\{(a,c),(b,c)\}$ \\
        True Self of $a$ & $b$ & $c$ \\
        \hline
    \end{tabular}
\end{table}

In both possible ontologies, the true Self
of individual $a$ is ontologically independent.
However, the two ontologies disagree on its
identity. Therefore:
\begin{align*}
    s &\models K(H_a;1), \\
    s &\not\models K(\alpha(a)=b;1).
\end{align*}

Now, suppose that the individual establishes
the proposition $\varphi=E_3(b)$.
As this proposition is true in $\omega_1$
and false in $\omega_2$, epistemic revision
results in:
\begin{align*}
    \mathcal{P}_1(s')
    = \mathcal{P}_1(s) \cap \mathcal{T}(E_3(b))
    = \{\omega_1\}.
\end{align*}
Consequently:
\begin{align*}
    s' &\models K(U_b;1), \\
    s' &\models K(H_a;1).
\end{align*}
According to
Corollary~\ref{corollary:liberation_independence},
we conclude that:
\begin{align*}
    \operatorname{Lib}(s',a).
\end{align*}

Interestingly, the newly established proposition
$E_3(b)$ belongs to $\mathcal{L}_{\rho,D}$ and
contains no explicit reference to the true Self.
\end{example}

Example~\ref{ex:self_realization_independence}
does not contradict
Theorem~\ref{thm:impossibility_ontological_knowledge}.
In this example, the individual already has
some knowledge about their true Self, namely,
its ontological independence.
Therefore, ontological knowledge can lead to
self-realization when accompanied by appropriate
prior knowledge of the true Self.

\begin{corollary}[Sufficiency of Ontological Knowledge
Under the Independence of the True Self]
\label{corollary:sufficiency_ontological_knowledge}
Suppose that the true Self of an individual
$a$ is ontologically independent in every
ontology considered possible at epistemic
level $\ell=1$, i.e.:
\begin{align}
    \forall \omega \in \mathcal{P}_1(s)
    \qquad v_\omega(H_a)=1.
    \label{eq:independence_all_possible_ontologies}
\end{align}
Then, the individual is liberated if and only
if they know at epistemic level $\ell=1$ that
Brahman is the only ontologically independent
entity:
\begin{align}
    \operatorname{Lib}(s,a)
    \iff s \models K(U_b;1).
    \label{eq:sufficiency_ontological_knowledge}
\end{align}
\end{corollary}

\begin{proof}
According to
Definition~\ref{def:knowledge_operator},
Eq.~(\ref{eq:independence_all_possible_ontologies})
implies:
\begin{align*}
    s \models K(H_a;1).
\end{align*}
On the other hand, according to
Corollary~\ref{corollary:liberation_independence},
we have:
\begin{align*}
    \operatorname{Lib}(s,a)
    \iff
    \big(s \models K(U_b;1)\big)
    \land
    \big(s \models K(H_a;1)\big).
\end{align*}
As the second condition on the right-hand side
is satisfied by assumption, we obtain:
\begin{align*}
    \operatorname{Lib}(s,a)
    \iff s \models K(U_b;1).
\end{align*}
\end{proof}

\begin{remark}
A special case of
Corollary~\ref{corollary:sufficiency_ontological_knowledge}
occurs when the set of possible ontologies
$\Omega$ is restricted such that:
\begin{align*}
    \forall \omega \in \Omega,\,
    \forall a \in \mathcal{A}
    \qquad v_\omega(H_a)=1,
\end{align*}
meaning that in every possible ontology, the true Self of every empirical individual is ontologically independent.

In this case, as $\mathcal{P}_1(s) \subseteq \Omega$,
Eq.~(\ref{eq:independence_all_possible_ontologies})
is automatically satisfied for every epistemic
state and every empirical individual.

Therefore, under this restriction, knowledge
at epistemic level $\ell=1$ that Brahman is
the only ontologically independent entity
is both necessary and sufficient for liberation.
\end{remark}

It is interesting to compare the results of
Theorem~\ref{thm:impossibility_ontological_knowledge}
and
Corollary~\ref{corollary:sufficiency_ontological_knowledge},
as summarized in
Table~\ref{table:comparison_ontological_knowledge}.

\begin{table}[ht]
    \centering
    \caption{Comparison of the conditions under
    which ontological knowledge is insufficient
    or sufficient for liberation.}
    \label{table:comparison_ontological_knowledge}
    \renewcommand{\arraystretch}{1.4}
    \begin{tabular}{p{0.12\linewidth}|
                    p{0.38\linewidth}|
                    p{0.38\linewidth}}
        \hline
        \textbf{Section} &
        \textbf{Assumption} &
        \textbf{Result} \\
        \hline
        \ref{sec:impossibility_ontological_knowledge}
        &
        An ontology which agrees with the actual
        ontology on all ontological ranks and
        dependence relations but assigns a
        different identity to the true Self
        remains possible.
        &
        Even complete ontological knowledge
        is insufficient for liberation.
        \\
        \hline
        \ref{sec:independence_self_realization}
        &
        The true Self is ontologically independent
        in every ontology considered possible
        at epistemic level $\ell=1$.
        &
        Knowledge at epistemic level $\ell=1$
        that Brahman is the only ontologically
        independent entity is necessary and
        sufficient for liberation.
        \\
        \hline
    \end{tabular}
\end{table}

As shown in
Table~\ref{table:comparison_ontological_knowledge},
whether ontological knowledge is sufficient
for liberation depends on what the individual
already knows about their true Self.
In particular, prior knowledge of the ontological
independence of the true Self can make
ontological knowledge sufficient for
self-realization.

Therefore, the answer to the question ``can an individual possess complete knowledge of the ontological structure of reality and still be under the influence of M\={a}y\={a}?" is as follows.
The answer is yes, depending on what the individual already knows about their true Self.

\section{Discussion and Limitations}
\label{sec:discussion_limitations}

In the previous sections, we developed a
mathematical framework inspired by Advaita
Ved\={a}nta and investigated its ontological
and epistemic properties. In this section, we
discuss the philosophical interpretation of
our mathematical results, their relationship
with existing logical frameworks, and the
limitations of our work.

\subsection{Philosophical Interpretation of the
Mathematical Results}
\label{sec:philosophical_interpretation}

\subsubsection{Multiplicity and Non-Duality}

One of the fundamental questions in Advaita
Ved\={a}nta is how the multiplicity of the
empirical world can be consistent with the
non-duality of ultimate reality.

In our framework, these two concepts are
mathematically compatible. For example, for
two distinct empirical individuals, we can have:
\begin{align*}
    a_1 \neq a_2
    \qquad \text{while} \qquad
    \alpha(a_1)=\alpha(a_2)=b.
\end{align*}
More generally, regardless of the number of
empirical individuals, we have:
\begin{align*}
    |\alpha(\mathcal{A})|=1.
\end{align*}

Therefore, the existence of multiple empirical
individuals does not imply the existence of
multiple independent realities. This distinction
allows us to represent empirical multiplicity
and ultimate non-duality within the same
mathematical framework.

\subsubsection{Ontological and Epistemic Aspects
of Liberation}

An important distinction in our framework is
between the truth of a proposition and the
realization of its truth.

According to Theorem~\ref{thm:identity_atman_brahman},
the identity of \={A}tman and Brahman holds
regardless of the epistemic state of an
individual. Therefore, before liberation,
the following situation is possible:
\begin{align*}
    \alpha(a)=b
    \qquad \text{and} \qquad
    s \not\models K(\alpha(a)=b;1).
\end{align*}
After liberation, we have:
\begin{align*}
    \alpha(a)=b
    \qquad \text{and} \qquad
    s' \models K(\alpha(a)=b;1).
\end{align*}

In both cases, the identity of the true Self
remains unchanged. Therefore, liberation is
represented as an epistemic transformation
which does not require an ontological
transformation.
This also explains why the elimination of
M\={a}y\={a} does not require the disappearance
of the empirical world in our framework.

\subsubsection{Knowledge of Reality and
Self-Knowledge}

Perhaps one of the most interesting consequences
of our framework is the distinction between
knowledge of reality and self-knowledge.

Consider the following two statements:
\begin{enumerate}
    \item Brahman is the only ontologically
    independent entity.
    \item My true Self is Brahman.
\end{enumerate}
The first statement concerns the ontological
structure of reality, whereas the second
statement concerns the identity of the
individual's true Self.

According to
Theorem~\ref{thm:inexpressibility_true_self},
the second statement cannot be expressed
solely in terms of ontological ranks and
dependence relations over the set of possible
ontologies considered in our framework.

Moreover, according to
Corollary~\ref{corollary:insufficiency_complete_knowledge},
an individual may have complete ontological
knowledge while remaining under the influence
of M\={a}y\={a}.

However, as shown in
Corollary~\ref{corollary:liberation_independence},
knowledge of the ontological independence of
one's true Self, together with knowledge of
the uniqueness of ontological independence,
is sufficient for liberation.

These results provide a mathematical explanation
for the significance of self-knowledge in our
representation of Advaita Ved\={a}nta.

\subsubsection{Liberation and Omniscience}

Another consequence of our framework is that
liberation does not require omniscience.
According to
Corollary~\ref{corollary:attainability_equivalence_class},
an individual does not need to distinguish
the actual ontology from every other possible
ontology to attain liberation.

For example, an individual may remain uncertain
about the ontological rank of a particular
appearance while knowing that Brahman is the
only independent reality and that their true
Self is identical to Brahman.

Therefore, some epistemic uncertainty may
remain after liberation. What matters for
liberation is whether this uncertainty concerns
the propositions required for non-dual
realization.

\subsection{Relationship with Existing Logical Frameworks}
\label{sec:relationship_existing_frameworks}

Our proposed framework has connections with
several existing areas of mathematical and
philosophical logic. In this subsection, we
discuss some of these connections.

\subsubsection{Epistemic Logic}

Epistemic logic studies the mathematical
properties of knowledge and belief
\cite{hintikka1962knowledge}.
In the possible-world semantics of epistemic
logic, an individual knows a proposition if
the proposition is true in every world considered
possible by that individual
\cite{vanditmarsch2008dynamic}.

Our definition of the knowledge operator follows
a similar approach. In our framework, each
possible world is represented by a possible
ontology:
\begin{align*}
    \omega=(f,d,h).
\end{align*}
Moreover, we consider two sets of possible
ontologies, namely, $\mathcal{P}_0(s)$ and
$\mathcal{P}_1(s)$, corresponding to two
different modes of cognition.

From the perspective of epistemic logic,
$K(\varphi;0)$ behaves as a belief operator
because the accepted proposition may be false.
On the other hand, $K(\varphi;1)$ is a factive
knowledge operator because:
\begin{align*}
    s \models K(\varphi;1)
    \implies v_{\omega_*}(\varphi)=1.
\end{align*}

The inclusion
$\mathcal{P}_0(s) \subseteq \mathcal{P}_1(s)$
ensures that every proposition established
at epistemic level $\ell=1$ is also conceptually
accepted at epistemic level $\ell=0$.

\subsubsection{Dynamic Epistemic Logic}

Dynamic epistemic logic studies how the
knowledge and beliefs of individuals change
upon acquiring new information
\cite{vanditmarsch2008dynamic}.
One of its branches is \textit{public announcement
logic}, in which a truthful announcement of
a proposition eliminates the possible worlds
in which that proposition is false.

Our epistemic revision rule at level $\ell=1$
follows the same principle:
\begin{align*}
    \mathcal{P}_1(s')
    = \mathcal{P}_1(s) \cap \mathcal{T}(\varphi).
\end{align*}
In our framework, the proposition $\varphi$
represents newly established knowledge,
irrespective of whether it is acquired through
an announcement, observation, or another
means of cognition.

We use this revision rule to investigate
the attainability and stability of liberation.
In particular, we study whether a sequence
of truthful epistemic revisions can eliminate
all the possible ontologies inconsistent
with non-dual realization.

\subsubsection{Belief Revision}

Belief revision studies how an individual
can incorporate new information which may
contradict their existing beliefs.
One of the fundamental frameworks in this
area is the Alchourr\'{o}n--G\"{a}rdenfors--Makinson
(AGM) theory of belief revision
\cite{alchourron1985logic}.

In our framework, the possibility of erroneous
conceptual cognition requires a mechanism for
revising previously accepted beliefs.

For example, suppose that:
\begin{align*}
    s \models K(\neg\varphi;0),
\end{align*}
while the individual subsequently establishes
the truth of $\varphi$.
In this case, we have:
\begin{align*}
    \mathcal{P}_0(s) \cap
    \mathcal{T}(\varphi) = \varnothing.
\end{align*}
Therefore, simply eliminating the inconsistent
ontologies from $\mathcal{P}_0(s)$ would result
in an empty set.

According to Eq.~(\ref{eq:revision_level_0}),
we resolve this inconsistency by setting:
\begin{align*}
    \mathcal{P}_0(s') = \mathcal{P}_1(s').
\end{align*}

This rule is related to \textit{full meet
revision} in belief revision theory
\cite{alchourron1985logic}. In our framework,
the revision of conceptual beliefs is additionally
restricted by the knowledge already established
at epistemic level $\ell=1$.

We use this mechanism to provide a mathematical
representation of the concept of sublation
(\textit{B\={a}dha}) in Advaita Ved\={a}nta.

\subsubsection{Expressiveness of Logical Languages}

An important question in mathematical logic
is whether a proposition expressed in one
logical language can also be expressed in
another logical language.

In Section~\ref{sec:expressiveness_ontological_knowledge},
we investigated this question for the two
languages $\mathcal{L}_{\rho,D}$ and
$\mathcal{L}_{\rho,D,\alpha}$.
We showed that extending the ontological
language with propositions about the true
Self strictly increases its expressive power
over the proposed set of possible ontologies.

Furthermore, we established a connection between
the expressive power of a logical language
and the attainability of liberation.
According to
Theorem~\ref{thm:attainability_distinguishability},
the ability of a language to distinguish certain
possible ontologies determines whether liberation
is attainable using the true propositions
available in that language.

\subsection{Limitations and Future Directions}
\label{sec:limitations_future_directions}

Although the proposed framework provides a
mathematical representation of several concepts
in Advaita Ved\={a}nta, it has some limitations
which we discuss in this subsection.

\subsubsection{Philosophical Assumptions of the Framework}

The mathematical results of this work depend
upon the proposed axioms. In particular, our
proofs of the uniqueness of ultimate reality
and the identity of \={A}tman and Brahman
depend upon the axioms of limiting qualifications.

For example,
Axiom~\ref{axiom:distinction_limitation}
implies that there exists at most one unlimited
entity. This is a philosophical assumption
motivated by Advaita Ved\={a}nta.

Therefore, our results establish the logical
consequences of the proposed philosophical
assumptions. They do not establish the truth
of these assumptions independently.

An interesting direction for future research
is to investigate whether some of these axioms
can be weakened while preserving the main
results of this work.

\subsubsection{Mathematical Representation of Realization}

In our framework, we distinguish between
conceptual cognition and realization using
two epistemic levels.
However, the mathematical representation of
realization in terms of possible ontologies
may not capture all the experiential aspects
of self-realization in Advaita Ved\={a}nta.

For example, the factivity of a knowledge
operator alone does not distinguish between
a true proposition established through logical
reasoning and one established through direct
experience.

In this work, the interpretation of epistemic
level $\ell=1$ as direct realization is a
modeling assumption. Developing a mathematical
representation of different means of acquiring
knowledge is an interesting direction for
future research.

\subsubsection{Finiteness of the Ontological Domain}

In some of our mathematical results, we assumed
that the set of entities $\mathcal{X}$ is finite.
This assumption allowed us to express universal
statements using finite conjunctions and to
establish the attainability of liberation
through a finite sequence of epistemic revisions
under the conditions of
Theorem~\ref{thm:attainability_liberation}.

If $\mathcal{X}$ is infinite, the set of possible
ontologies may also be infinite. In this case,
the existence of a proposition eliminating each
individual ontology in $\mathcal{B}(s_0,a)$
does not necessarily guarantee that finitely
many propositions can eliminate all of them.

Extending our framework to infinite ontological
domains and investigating the conditions under
which a finite number of epistemic revisions
is sufficient for liberation are possible
directions for future research.

\subsubsection{Restrictions on Possible Ontologies}

In our framework, we allow a possible ontology
to violate some of the axioms satisfied by
the actual ontology. Moreover, the possible
true Self function can vary independently of
the ontological rank function and dependence
relation.

This assumption allows us to represent erroneous
cognition and plays an important role in the
inexpressibility and impossibility results
of Section~\ref{sec:expressiveness_ontological_knowledge}.

If additional restrictions are imposed on the
set of possible ontologies, some of these results
may change. For example, if the true Self is
ontologically independent in every possible
ontology, knowledge at epistemic level $\ell=1$
that Brahman is the only ontologically independent
entity becomes both necessary and sufficient
for liberation, as shown in
Corollary~\ref{corollary:sufficiency_ontological_knowledge}.

Future research can investigate how different
restrictions on possible ontologies affect
the expressive power of the logical language
and the attainability of liberation.

\subsubsection{Assumptions of Epistemic Revision}

Our epistemic revision rule assumes that newly
established knowledge is true and previously
established knowledge is preserved.
Consequently, the set $\mathcal{P}_1(s)$ can
only shrink or remain unchanged during epistemic
revision.

These assumptions play an important role in
the stability of liberation established in
Theorem~\ref{thm:stability_liberation}.
Other models of epistemic revision may allow
forgetting, uncertainty in the acquired
information, or the reintroduction of previously
eliminated ontologies.

Moreover, in calculating the minimum number
of epistemic revisions, we assumed that every
available proposition has the same acquisition
cost. In practice, establishing some propositions
may require considerably more effort than
establishing others.
An interesting extension is to assign a cost
to each available proposition and investigate
the minimum total cost of attaining liberation.

\subsubsection{Extension to Other Philosophical Systems}

Although our framework is motivated by Advaita
Ved\={a}nta, several of its mathematical
components, including ontological ranks,
ontological dependence, and epistemic revision,
can be applied to other philosophical systems.

For example, by modifying the axioms of limiting
qualifications and the relationship between
the empirical individual and the true Self,
one may investigate philosophical systems
which allow multiple independent realities
or maintain a distinction between the true
Self and the ultimate reality.

Such extensions may provide a mathematical
framework for comparing the logical consequences
of different philosophical assumptions.

\section{Conclusion}
\label{sec:conclusion}

In this work, we made a contribution to
philomatics by developing a mathematical
framework for studying reality, illusion,
and self-knowledge inspired by Advaita
Ved\={a}nta in Hindu philosophy.
We represented the hierarchical structure of
reality using ontological ranks and introduced
a relation for modeling ontological dependence.

Under the proposed axioms, we proved the existence
and uniqueness of ultimate reality (Brahman)
and the identity of the true Self (\={A}tman)
of every empirical individual with Brahman.
We also established necessary and sufficient
conditions for non-duality in terms of limiting
qualifications.

By introducing two modes of cognition, we
distinguished between conceptual acceptance
and realization. We provided a mathematical
representation of M\={a}y\={a} in terms of
projection, concealment, and erroneous
self-identification. We showed that the
elimination of M\={a}y\={a} can occur without
any change in the actual ontological structure
of reality.

Furthermore, we proposed an epistemic revision
rule and established the stability of liberation
under truthful epistemic revisions.
We derived necessary and sufficient conditions
for the attainability of liberation and showed
that finding the minimum number of epistemic
revisions required for liberation is an instance
of the minimum set cover problem.

Finally, we investigated the expressive power
of the proposed logical languages and its
relationship with the attainability of liberation.
One of the main results of this work is that
an individual may possess complete knowledge
of all ontological ranks and dependence relations
while remaining under the influence of
M\={a}y\={a}. However, if the individual already
knows that their true Self is ontologically
independent, realizing that Brahman is the
only ontologically independent entity is
necessary and sufficient for liberation.

These results provide a mathematical distinction
between knowledge of the structure of reality
and knowledge of one's own true identity.

\section*{Acknowledgment}

I thank my friend Sriram Ganapathi Subramanian
for introducing me to Hindu philosophy and
Advaita Ved\={a}nta when we were both PhD
students at the University of Waterloo.

\bibliographystyle{plain}
\setlength{\bibsep}{6pt}
\bibliography{references}

\end{document}